\documentclass[11pt]{amsart}
\usepackage[a4paper,margin=28mm]{geometry}
\usepackage{extpfeil}

\usepackage{graphicx}
\usepackage{amssymb}
\usepackage{amssymb, comment, color}
\usepackage[toc,page]{appendix}
\usepackage{epsf,overpic,amssymb,amscd,times,euscript}

\usepackage[utf8]{inputenc}
\usepackage[english]{babel}
\usepackage{amsmath}
\usepackage{amsthm}
\usepackage{amsfonts}
\usepackage{amssymb}
\usepackage{amscd}
\usepackage{bezier}
\usepackage{enumerate}

\usepackage{graphicx}
\usepackage{hyperref}
\usepackage{upgreek}
\usepackage{tikz-cd}

\usepackage{upquote}

\usepackage{parskip}

\usepackage{bbm}

\newcommand{\Z}{\mathbbm{Z}}                     %
\newcommand{\R}{\mathbbm{R}}                     %

\newcommand{\D}{\mathbb{D}}

\newcommand{\CH}{\mathrm{CH}} %
\newcommand{\CC}{\mathrm{CC}} %

\newtheorem{thm}{Theorem}[section]               %
\newtheorem*{thm*}{Theorem}               %
\newtheorem{cor}[thm]{Corollary}        %
\newtheorem*{cor*}{Corollary}        %
\newtheorem{lem}[thm]{Lemma}  
\newtheorem*{lem*}{Lemma}
\newtheorem{prop}[thm]{Proposition}     %
\theoremstyle{definition}
\newtheorem{defn}[thm]{Definition}      %
\newtheorem{rem}[thm]{Remark}           %
\newtheorem{ex}[thm]{Example}           %
 \newtheorem*{acknowledgement*}{\protect\acknowledgementname}
\newcounter{claim}
\newenvironment{claim}[1][]{\refstepcounter{claim}\par\noindent\underline{Claim~\theclaim:}\space#1}{}

 \providecommand{\acknowledgementname}{Acknowledgement}

\author[Alves]{Marcelo R. R. Alves}
\thanks{M.R.R. Alves was supported by the ERC consolidator grant 646649
``SymplecticEinstein'', by the SFB/TRR 191 ``Symplectic Structures in
Geometry, Algebra and Dynamics'', by the Senior Postdoctoral fellowship
1286921N of the Research Foundation -- Flanders (FWO) in fundamental
research, and by the Deutsche Forschungsgemeinschaft (DFG, German Research
Foundation) via the grant ``Himmelsmechanik, Hydrodynamik und
Turing-Maschinen'' -- 541525489. M.R.R. Alves also thanks the Shenzhen
International Center for Mathematics -- SUSTech for its hospitality and
support during visits in which crucial parts of this work were carried out.}
\address{Marcelo R.R. Alves, 
    Institute of Mathematics ,\\
	University of Augsburg,
	Chair Analysis and Geometry ,
	Universitätsstraße 14,
    DE-86159 Augsburg
	Germany.}
\email{\texttt{marcelorralves@gmail.com}}

\author[Meiwes]{Matthias Meiwes}
\thanks{M. Meiwes was supported by the Chair for Geometry and Analysis of the RWTH Aachen, by the ERC Starting Grant 757585 and by the ISF Grant 938/22.}
\email{\texttt{meiwes@mathga.rwth-aachen.de}}

\author[Pirnapasov]{Abror Pirnapasov}
\thanks{A. Pirnapasov was supported by the SFB/TRR 191 ``Symplectic Structures in Geometry, Algebra and Dynamics'' and by the National Science Foundation under Grant No. DMS-2424441.}
\address{Abror Pirnapasov, New Uzbekistan University, Movarounnahr street 1, 100007 Tashkent, Uzbekistan}
\email{\texttt{a.pirnapasov@newuu.uz }}

\author[Salom\~ao]{Pedro A. S. Salom\~ao}
\thanks{P.A.S. Salom\~ao is partially supported by the National Natural Science Foundation
of China (Grant No.~W2431007). P.A.S. Salom\~ao thanks the Shenzhen International
Center for Mathematics--SUSTech for its support.}
\address{Pedro A. S. Salom\~ao,
Shenzhen International Center for Mathematics, Southern University of Science and Technology, Shenzhen, China}
\email{\texttt{psalomao@sustech.edu.cn}}

\title[A Denvir-MacKay Theorem for Reeb flows]{A Denvir-MacKay Theorem for Reeb flows}
\begin{document}
\begin{abstract}
In this article, we generalize to the category of Reeb flows a beautiful result due to Denvir and MacKay, which says that if a Riemannian metric on the two-dimensional torus has a contractible closed geodesic then its geodesic flow has positive topological entropy. In order to achieve this, we introduce linking invariants of transverse lifts of flat knots on surfaces, following a strategy introduced by Arnold \cite{arnold1994topological}. These invariants allow us to calculate Momin's cylindrical contact homology in the complement of certain transverse links in the unit cotangent bundle of the 2-dimensional sphere and torus. Combined with the results of \cite{alves_reeb} relating the growth rate of cylindrical contact homology in the complement of transverse links to the topological entropy of Reeb flows, we obtain the main results of the paper.
\end{abstract}

\maketitle
\tableofcontents
\section{Introduction and main results}

This article generalizes to the class of Reeb flows the following beautiful result of Denvir and MacKay.

\begin{thm}[Denvir--MacKay \cite{Denvir-Mackay}] \label{chap:theoremDMA} The following statements hold:
\begin{itemize}
\item[(i)] If a Riemannian metric on the two-torus $\mathbb{T}^2$ has a contractible closed geodesic, then its geodesic flow has positive topological entropy. 
\item[(ii)] If a Riemannian metric on the two-sphere $S^{2}$ has three disjoint closed geodesics so that any two of them can be connected by a path that does not intersect the third one, then its geodesic flow has positive topological entropy.
\end{itemize}
\end{thm}

We first wish to put Theorem \ref{chap:theoremDMA} into proper context. It is a well-established fact in the theory of dynamical systems that certain periodic motions force the existence of a complicated orbit structure of a dynamical system. The most famous example of this phenomenon is the fact that a periodic orbit with prime period $3$ of a continuous map $f:\R \to \R$ forces the dynamics to have a chaotic behavior as shown in the celebrated papers by Li and Yorke~\cite{LY} and Sharkovskii \cite{Sharkovskii}. 
 
Inspired by these results and developments in surface dynamics, Boyland developed a forcing theory for surface diffeomorphisms. He showed that a periodic orbit $\mathcal{O}$ of an orientation preserving homeomorphism $f$ of a closed oriented surface forces infinitely many periodic orbits and positivity of topological entropy if $f$ is isotopic to a pseudo-Anosov homeomorphism relative to $\mathcal{O}$ through an isotopy that fixes $\mathcal{O}.$ Moreover, a partial order organizes the braid types of periodic orbits of surface diffeomorphisms, as in the pioneering work of Sharkovskii \cite{Sharkovskii} for one-dimensional dynamical systems. See the survey~\cite{Boyland} for an exposition of this theory.

The results of Denvir and MacKay in \cite{Denvir-Mackay} can be seen as the start of a forcing theory for geodesic flows on surfaces. For immersed geodesics one uses the criterion in \cite[Remark~6]{Denvir-Mackay} concerning a complementary region of negative Euler characteristic. On the torus, a lift of the contractible geodesic lies in a disk in a sufficiently large finite cover, where the exterior region is a torus with one end. Finite covers preserve topological entropy. On the sphere the nonseparation assumption gives an exterior region homeomorphic to the interior of a pair of pants.

Using curve shortening, Angenent showed that a transverse self-intersection of a lift of a closed geodesic on the torus to the universal cover forces positive topological entropy \cite{Angenent}. Glasmachers and Knieper \cite{GlasmachersKnieper2011} extended this obstruction to arbitrary geodesics and proved that in the zero-entropy case the asymptotic direction defines a nonconstant continuous first integral.

These developments motivated the first and third authors to develop in \cite{alves_reeb} a forcing theory for the topological entropy of Reeb flows. More precisely, it is shown in \cite{alves_reeb} that on any closed contact $3$-manifold $(Y,\xi)$ admitting a Reeb flow of zero topological entropy there exists a transverse link $L$ which forces positivity of topological entropy in the sense that every Reeb flow on $(Y,\xi)$ which has $L$ as a set of periodic orbits has positive topological entropy; see section \ref{sec:preliminaries} for precise definitions. This is done by studying the cylindrical contact homology on the complement of $L$, a contact topological invariant of transverse links in the spirit of symplectic field theory introduced by Momin in \cite{Momin}; see \cite{HMS} for more applications of Momin's theory to subtle questions in Reeb dynamics. 

The forcing theory of \cite{alves_reeb} was recently used by the second author in \cite{Meiwes-link} to show that for a $C^\infty$-generic contact form of positive topological entropy on a closed contact $3$-manifold, the entropy can be recovered from the growth rates of cylindrical contact homology in the complements of links of periodic orbits. Moreover, the results in \cite{alves_reeb,Meiwes-link} were used to prove the $C^\infty$-generic lower semicontinuity of $h_{\rm top}$ of $3$-dimensional Reeb flows in the space of contact forms of a closed contact $3$-manifold endowed with the $C^0$-distance; see \cite{ADMP}.

In this paper, we show that the methods developed in \cite{alves_reeb} allow us to generalize Theorem~\ref{chap:theoremDMA} to the category of Reeb flows. 
To explain this more precisely, we recall some notions.

Recall that a \textit{flat knot} on a surface is an immersed closed curve with only transverse self-intersections.
Let $\gamma(t):S^{1}\rightarrow \Sigma$ be a parametrized flat knot on the surface $\Sigma$, and let $g$ be an auxiliary Riemannian metric on $\Sigma$. 
Then we have two knots $$ \gamma_{g}^{+}(t)=\left(\gamma(t),\frac{\dot{\gamma}(t)}{||\dot{\gamma}(t)||_{g}}\right) \qquad \gamma_{g}^{-}(t)=\left(\gamma(-t),-\frac{\dot{\gamma}(-t)}{||\dot{\gamma}(-t)||_{g}}\right) $$ in $T_1\Sigma$. 
The union $\mathcal{L}_{\gamma}$ of $\gamma_{g}^{+}$ and $\gamma_{g}^{-}$ is called the transverse lift of $\gamma$ and is a transverse link in the contact manifold $(T_1 \Sigma,\xi_{\rm geo})$.
Here, $\xi_{\text {geo}}$ denotes the standard contact structure on $T_1\Sigma$ induced by the Hilbert form of a Riemannian metric (see \cite{GeigesBook}). %
A \emph{flat link} is the union of finitely many distinct flat knots that intersect each other transversely.
For a flat link $\Gamma=\{\gamma_1,...,\gamma_k\}$ we let $\mathcal{L}_\Gamma= \mathcal{L}_{\gamma_1} \cup ... \cup \mathcal{L}_{\gamma_k}$ be the corresponding disjoint union of  transverse links in $(T_1\Sigma,\xi_{\text {geo}})$.

Motivated by Theorem \ref{chap:theoremDMA}, we investigate if the transverse lift of a flat link forces positivity of topological entropy for the more general class of Reeb flows on $(T_{1}\mathbb{T}^{2},\xi_{\rm geo})$. 

Before stating the results, recall that up to contactomorphisms,  $(T_1\Sigma,\xi_{\text{geo}})$ does not depend on the auxiliary metric $g$. We use the contactomorphisms obtained from the Legendre transforms and radial identification of the unit cotangent bundles. Under these identifications, a smooth change of metric induces a transverse isotopy of the lifts of any fixed flat link. Indeed, the corresponding covectors evaluate positively on the oriented tangent vectors. Transverse isotopies extend to contact isotopies, so the forcing property depends only on the transverse isotopy class. Hence, we once and for all fix any Riemannian metric $g_{\rm ref}$ on $\Sigma$ and consider Reeb flows on the corresponding contact manifold $(T_1\Sigma,\xi_{\text{geo}}=\ker \lambda_{\rm ref})$. The contact forms are then given by $\lambda = f\lambda_{\rm ref},$ where $f: T_1\Sigma \to (0,+\infty)$ is smooth, and all transverse knots on $(T_1\Sigma,\xi_{\text{geo}})$ are oriented by $\lambda_{\rm ref}>0$.

The following theorem is a generalization of Theorem \ref{chap:theoremDMA}-(i) for Reeb flows on \linebreak $(T_1\mathbb{T}^2,\xi_{\text{geo}}=\ker \lambda_{\rm ref})$. 

\begin{thm}\label{theorem:torus}
 Let $\gamma\subset \mathbb{T}^2$ be a contractible flat knot and let $\mathcal{L}_\gamma$ be the corresponding oriented transverse link in $(T_1\mathbb{T}^2,\xi_{\text{geo}}=\ker \lambda_0)$.  If the contact form $\lambda = f \lambda_0$ on $(T_1\mathbb{T}^2,\xi_{\text{geo}})$ admits a link of periodic orbits that is transversely isotopic to $\mathcal{L}_\gamma$, then the Reeb flow of $\lambda$ has positive topological entropy.
\end{thm}

We also generalize Theorem \ref{chap:theoremDMA}-(ii) for Reeb flows on $(T_1S^2,\xi_{\text{geo}}=\ker \lambda_0)$. 

\begin{thm} \label{theorem:sphere}
Let $\gamma_{1}, \gamma_{2},\gamma_{3}\subset S^2$ be mutually disjoint flat knots such that for every choice of distinct $i,j,k\in \{1,2,3\}$, the flat knots $\gamma_{i}$ and $\gamma_{j}$ lie in the same connected component of $S^{2}\setminus \gamma_{k}$. Let $\mathcal{L}_\Gamma=\mathcal{L}_{\gamma_1} \cup \mathcal{L}_{\gamma_2}\cup \mathcal{L}_{\gamma_3}$ be the corresponding oriented transverse link in $(T_1S^2,\xi_{\text{geo}}=\ker \lambda_0)$.  If the contact form $\lambda = f \lambda_0$ on $(T_1S^2,\xi_{\text{geo}})$ admits a link of periodic orbits that is transversely isotopic to $\mathcal{L}_\Gamma$, then the Reeb flow of $\lambda$ has positive topological entropy. 
\end{thm}

\subsection{Context}

The relationship between contact and symplectic topology and $h_{\rm top}$ of Reeb flows and symplectomorphisms has been studied extensively and fruitfully in recent years by various methods. Some directions which have been pursued are the following:
\begin{itemize}
    \item Examples of contact manifolds for which the topological entropy or the exponential orbit growth rate is positive for all Reeb flows and topological conditions which imply this behaviour \cite{Alves-Cylindrical,Alves-Anosov,A2,AlvesColinHonda2017,AlvesMeiwes2018,Dahinden2,Dahinden,FrauenfelderSchlenk2006,MacariniSchlenk2011,Meiwes-thesis}.
    \item Lower bounds for the topological entropy of symplectomorphisms coming from
  the growth of Floer homology, of volumes of Lagrangian submanifolds, and from the
  categorical entropy of the induced autoequivalence of the Fukaya category
  \cite{FrauenfelderSchlenk-Dehn-Seidel,BaeLee,BCJKL,KimKwon-Floer-entropy}.

 \item Barcode entropy: the exponential growth of not-too-short bars in Floer or
  symplectic homology persistence modules, its relation to $h_{\rm top}$ of
  Hamiltonian diffeomorphisms, geodesic flows and Reeb flows, and its relative
  (Lagrangian) versions \cite{CGG-barcode,GGM-geodesic,FLS,CGGM-Reeb,Meiwes-Lagrangian}.

\item Stability and robustness of $h_{\rm top}$ with respect to metrics that are
  natural from the symplectic and contact point of view: the Hofer metric on
  Hamiltonian diffeomorphisms of surfaces, and the $C^0$-distance on contact forms
  and Riemannian metrics \cite{AlvesMeiwes-braid,ADMM,ADMP,AMS-area,ChorMeiwes,
  Dahinden-C0,Grunder,Hutchings-braid}.
    \item Forcing: Reeb orbits, closed geodesics, braids and links of periodic orbits whose presence forces the existence of other orbits or positive
  topological entropy, lower bounds on $h_{\rm top}$ from them, and the
  approximation of $h_{\rm top}$ by orbit growth in link complements
  \cite{AlvesMazzucchelli,alves_reeb,ChorMeiwes,HMS,Meiwes-link,Momin,Grunder}.  
\end{itemize}

This article is a contribution to the forcing theory for $h_{\rm top}$ started in \cite{alves_reeb}
and further developed in \cite{ADMP,Meiwes-link}.

\medskip

\subsection*{Acknowledgments}
We thank Umberto Hryniewicz for helpful discussions. A.P. is deeply grateful to his advisors, Barney Bramham and Gerhard Knieper, for their unwavering support, guidance and patience throughout his Ph.D. A.P. also extends his heartfelt thanks to the first author for teaching him so much, for his collaboration, and for everything else. M.R.R.A. is grateful to the Shenzhen International Center for Mathematics
-- SUSTech, and in particular to P.A.S.~Salom\~ao, for the invitations,
the warm hospitality and the excellent working conditions during his visits.

\medskip

\paragraph{\bf Declaration on the use of AI}
A complete version of this manuscript, containing all the arguments, was
written entirely without the use of AI. The present version was obtained
from it in a final revision in which AI tools were used for proofreading,
language editing and checking the arguments, and assisted in rewriting
some proofs for clarity. All mathematical ideas, results and arguments are
due to the authors.

\section{Preliminaries} \label{sec:preliminaries}

\subsection{Basics of contact geometry}
We recall some basic notions from contact geometry; we refer the reader to \cite{GeigesBook} for a thorough presentation.
Let $(Y,\xi)$ be a co-orientable contact $3$-manifold.  The 1-form $\lambda$ is a contact form on $(Y,\xi)$ if $\xi=\ker \lambda$ (the condition that $\lambda\wedge d\lambda$ is a volume form follows from $\xi$ being a contact plane field). Any other contact form on $(Y,\xi)$ with the same co-orientation is of the form~$f\lambda$, where $f$ is a positive function. Equations
$\lambda (X_\lambda)=1$ and $d\lambda (X_\lambda,\cdot)=0$    
define the Reeb vector field $X_\lambda$ of $\lambda$. The flow $\phi_\lambda^t$ of $X_\lambda$ is called the Reeb flow of $\lambda$.
A periodic orbit $\gamma$ of $\phi_\lambda^t$ is called a Reeb orbit of $\lambda$. Its action $A(\gamma):=\int_{\gamma} \lambda$ coincides with its period $T$ since $\lambda(\dot \gamma)=\lambda(X_\lambda)=1.$

A transverse link in $(Y,\xi)$ is an oriented embedded link $L \hookrightarrow Y$ that is everywhere positively transverse to $\xi$.
The following definition is taken from \cite{alves_reeb}.
\begin{defn}\label{force}
Let $(Y,\xi)$ be a closed contact $3$-manifold admitting a Reeb flow of zero topological entropy. 
A transverse link $L$ in $(Y,\xi)$ is said to {\it force topological entropy} if every Reeb flow on $(Y,\xi)$ which has $L$ as a set of Reeb orbits has positive topological entropy. 
\end{defn}

Let $\sigma: S^1 \to M$ be a parametrized closed curve in an oriented closed $3$-manifold $M$ and let $k>0$ be an integer. The $k$-cover $\sigma^k :  S^1 \to M$  of $\sigma$ is defined by $\sigma^k (z) := \sigma(z^k)$; here, $S^1 := \{ z \in \mathbb{C} | \ |z|=1 \}$.  Sometimes, we identify $\R / \Z$ with $S^1$ through $t\mapsto e^{2\pi i t}.$

\begin{defn} \label{def:filling}
Let $\sigma:S^1\to M$ be a parametrized closed curve in an oriented $3$-manifold $M$ and let $k>0$ be an integer. A filling disk for $\sigma^k$ is a continuous map $u:\D\to M$, where $\D=\{z\in\mathbb C:|z|\leq1\}$, with the following properties.
\begin{itemize}
    \item $u$ is smooth in $\D\setminus \partial \D$ and $u|_{S^1}= \sigma^k$,
    \item for some neighbourhood $U$ of $S^1$ in $\D$ we have $u^{-1}(\operatorname{im}\sigma) \cap U = S^1 $.  
\end{itemize}

We also denote its image by $\mathcal D$. An interior intersection with a set $L$ means that $u(z)\in L$ for some $z\in\operatorname{int}\D$, even if $u(z)$ also lies on the boundary curve.
\end{defn}
\subsection{Link diagram and linking number}\label{A}
In this section, we introduce link diagrams and linking numbers. The notation and definitions are taken from \cite{kawauchi2012survey}.

Let $(x,y,z)$ be coordinates in $\R^3$, and let $p:\mathbb{R}^3 \to \mathbb{R}^2$ be the projection along the $z$-coordinate.
We choose the projection so that $p|_L$ is an immersion with only transverse double points. This can be achieved by an arbitrarily small generic rotation of the link in $\mathbb R^3$.

\begin{defn}
 Each double point $c$ of the regular projection image
$p(L)$ is called a \emph{crossing}. For the points $p^{-1}(c)\cap L=\{c+,c-\}\subset L$, we say that $c+$ is
an \emph{overcrossing} and $c-$ is an \emph{undercrossing} if the $z-$coordinate of $c+$ is greater
than that of $c-.$ The line segment of $L$ that contains the {overcrossing} or {undercrossing} of $c$ is called \emph{overpass} or \emph{underpass} of $c$, respectively.
\end{defn} 

We now introduce the notion of a link diagram.

\begin{defn}
 A \emph{regular presentation} or \emph{diagram} of a link $L$ is a regular projection image $p(L)$ such that the overcrossing and the undercrossing at each crossing of $p(L)$ are distinguished. Usually, we denote the diagram by erasing a small neighborhood of each undercrossing to distinguish between over and under. %
\end{defn} 

If the link $L$ has an orientation, then a regular projection $p(L)$ has the induced orientation. In this paper, we always consider oriented links.

\begin{figure}[htbp]
\includegraphics[scale=0.08]{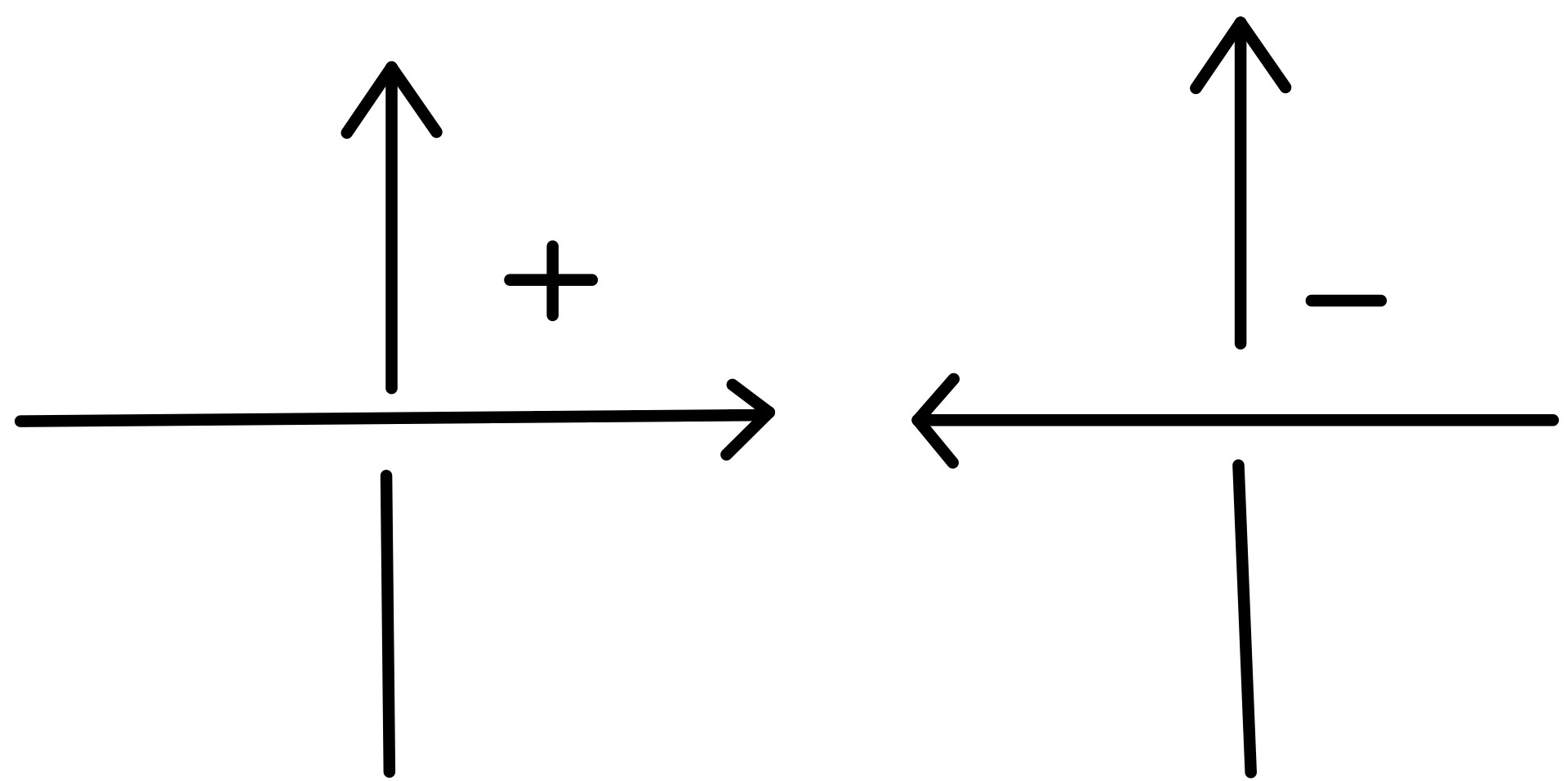}
\centering
\caption{The positive and negative crossings}
\label{fig:sign}
\end{figure}
\begin{defn}
  
For a crossing $c$ of an oriented link diagram $p(L),$ we define the sign of $c,$ which we denote by $\mathrm{sign}( c)$ as follows:
if the underpass of $c$ goes through from the right side to the left side of the overpass
of $c,$ then $\mathrm{sign}(c) = +1$; otherwise, $\mathrm{sign}(c) = -1.$ See Figure \ref{fig:sign}.
\end{defn}

\begin{defn}
Let $L=K_{1}\cup K_{2}$ be a 2-component link. Let $\mathrm{D} = \mathrm{D}_{1}\cup \mathrm{D}_{2}$ be a diagram of $L$ with 
$p(K_{i}) = \mathrm{D}_{i}$, $i = 1,2.$ We define the \emph{linking number} of $L$ to be 
 \begin{equation}\label{def_linking_number}
 \mathrm{lk}(L):=\frac{1}{2}\sum_{c\in \mathrm{D}_{1}\cap \mathrm{D}_{2}}\mathrm{sign}(c).
 \end{equation}
\end{defn}

 \begin{ex}
For a Hopf link, the linking number is $-1$ or $1$, depending on the orientations. 
 \end{ex}

\begin{rem} \label{rem:intersectionnumber}
Let $L=K_1\cup K_2$ be an oriented link in $\mathbb R^3$. For a smooth filling map $u:\D\to\mathbb R^3$ of $K_2$ transverse to $K_1$, orient the domain by its prescribed boundary orientation. The linking number $\mathrm{lk}(L)$ equals the signed count of the points of $u^{-1}(K_1)$, see \cite{kawauchi2012survey}.
It follows immediately from this observation that if $\mathrm{lk}(L) \neq 0$, then the interior of any filling disk for $K_2$ (not necessarily smooth or transverse to $K_1$) must intersect $K_1$.
\end{rem}

We extend $\mathrm{lk}$ to pairs of multiply covered curves. If $K_1$ and $K_2$ are oriented knots and $j_1$ and $j_2$ are positive integers, we denote by $K_i^{j_i}$ the $j_i$-cover of $K_i$. Then we let
$\mathrm{lk}(K_1^{j_1},K_2^{j_2}):= j_1 j_2 \mathrm{lk}(K_1,K_2)$.
For a filling map of $K_2^{j_2}$ transverse to $K_1$, the signed count of the preimages of $K_1$ multiplied by $j_1$ equals $\mathrm{lk}(K_1^{j_1},K_2^{j_2})$.

If we denote by $-K_1$ the knot $K_1$ with its opposite orientation, then it is clear from our definition, or from Remark \ref{rem:intersectionnumber}, that $\mathrm{lk}(-K_1, K_2)= -\mathrm{lk}(K_1, K_2).$

Lastly, we remark that $\mathrm{lk}$ can be defined for an arbitrary pair of oriented disjoint loops in $\mathbb{R}^3$. It suffices to perturb the two curves to a pair of oriented knots and use the definition above: the resulting linking number is independent of the perturbations and is thus well-defined. Moreover, the linking number $\mathrm{lk}$ is invariant under homotopies of pairs of disjoint loops.

\subsection{Cylindrical contact homology in the complement of a link}

In this section, we review some results about the cylindrical contact homology in the complement of a transverse link. Our references for this section are \cite{HMS,Momin} and \cite[Section~7]{alves_reeb}. 
We begin with a definition.
\begin{defn}\label{hyper}
Let $(Y,\xi)$ be a closed contact $3$-manifold, $L$  a transverse link in $(Y,\xi)$ and $\lambda_0$ a contact form on $(Y,\xi)$. Assume that $L$ is a collection of Reeb orbits of $\lambda_0$.
We say that $\lambda_0$ is \textit{hypertight in the complement of $L$} if
\begin{itemize}
    \item[(i)] Any disk in $Y$ that fills a (possibly simple) cover of a component of $L$ must have an interior intersection point with $L$,
    \item[(ii)] Every Reeb orbit of $\lambda_0$ contained in $Y\setminus L$ is non-contractible in $Y\setminus L$.
\end{itemize}
\end{defn}

We use the formulation of Momin's proper link class condition in \cite[Section~7]{alves_reeb}, explicitly including all positive covers in the disk and homotopy conditions.
\begin{defn}\label{plc}
Let $(Y,\xi)$ be a closed contact $3$-manifold, $L$ a transverse link in $(Y,\xi)$, $\lambda_0$ a contact form on $(Y,\xi)$ and $\rho$ a non-trivial free homotopy class of loops in $Y \setminus L$. Assume that $L$ is a collection of Reeb orbits of $\lambda_0$ and that $\lambda_0$ is hypertight in the complement of $L$. We say that the triple $(\lambda_0,L,\rho)$ satisfies the {\bf Proper Link Class} (PLC) condition if 
\begin{itemize}
    \item[(i)]  No Reeb orbit $\gamma$ in $\rho$ can be homotoped to a (possibly simple) cover $x^k$ of a connected component $x$ of $L$  in $Y\setminus L$, i.e. there  is  no  homotopy $I: [0,1]\times S^1 \to Y$  with $I(0, \cdot)=\gamma$ and $I(1,\cdot)=x^k$ such that $I([0,1) \times S^1)\subset Y\setminus L$,
    
    \item[(ii)] Every Reeb orbit of $\lambda_0$ belonging to the class $\rho$ is nondegenerate and simply covered.
\end{itemize}

\end{defn}

Under these hypotheses we use the cylindrical contact homology $\CH_L^\rho(\lambda_0)$ of Momin \cite{Momin} in the form recalled in \cite[Section~7.1]{alves_reeb}. The nondegeneracy and simplicity requirements concern the Reeb orbits in $\rho$. We do not assume that all the orbits of $\lambda_0$ are nondegenerate.

We briefly recall the construction of $\CH_{L}^{\rho}(\lambda_0)$. The cylindrical contact  complex $\CC_{L}^{\rho}(\lambda_0)$ is the $\Z_2$-vector space generated by the Reeb orbits of $\lambda_0$ that belong to $\rho$. There is a $\Z_2$-grading on $\CC_{L}^{\rho}(\lambda_0)$. If $\gamma \in \rho$ is a Reeb orbit of $\lambda_0$, the degree  $|\gamma|$ of $\gamma$ is defined as the parity of the Conley-Zehnder index for any trivialization of $\xi$ over $\gamma$.

To define a differential on  $\CC_{L}^{\rho}(\lambda_0)$ we endow the symplectization $(\mathbb{R}\times Y,d(e^a\lambda_0))$ of $\lambda_0$, with a cylindrical almost complex structure $J_0$.
The differential $d$ in $\CC_{L}^{\rho}(\lambda_0)$ counts, modulo translation in the symplectization, equivalence classes of Fredholm index one finite energy $J_0$-holomorphic cylinders in the symplectization of $\lambda_0$ with one negative and one positive puncture, both asymptotic to periodic orbits in class $\rho$, and whose image does not intersect $\mathbb{R}\times L$. Two $J_0$-holomorphic cylinders, which differ by a biholomorphic reparametrization of their domain, are considered equivalent here.
In the setting of \cite[Section~7.1]{alves_reeb}, for a $C^\infty$-generic choice of $J_0$, $d$ is indeed a differential and we obtain that $(\CC_{L}^{\rho}(\lambda_0),d)$ is a $\Z_2$-graded chain complex. The resulting homology is the $\Z_2$-graded vector space $\CH_{L}^{\rho}(\lambda_0)$. For the details of the construction, we refer the reader to \cite[Section 4]{Momin} and \cite[Section 3]{HMS}.

We recall \cite[Lemma~7.4]{alves_reeb}.

\begin{lem}\label{chap:contactnon}
Let $(Y,\xi)$ be a closed contact $3$-manifold, $L$ a transverse link in $(Y,\xi)$, $\lambda_0$ a contact form on $(Y,\xi)$ and $\rho$ a non-trivial free homotopy class of loops in $Y \setminus L$. Assume that $L$ is a collection of Reeb orbits of $\lambda_0$, and that $(\lambda_0, L,\rho)$ satisfies the PLC condition. Assume that a finite and positive number of Reeb orbits of $\lambda_0$ belong to the class $\rho$ and that their Conley-Zehnder indices have the same parity. Then $\CH_{L}^{\rho}(\lambda_0)\neq 0$.
\end{lem}

\begin{proof}
All generators have the same parity, so the differential on $\CC_L^\rho(\lambda_0)$ vanishes. Thus the homology is the nonzero vector space generated by these orbits.
\end{proof}

\subsection{\texorpdfstring{Homotopical growth $CH_{{L}}$ and positivity of $h_{\text{top}}$}{Homotopical growth of CH(L) and positivity of topological entropy}} \label{section:homgrowthCH}

This section summarizes some useful results from \cite{alves_reeb}. Let $(Y,\xi)$ be a closed contact three-manifold, $L$ a transverse link in $(Y,\xi)$, and 
$\lambda_0$ a contact form on $(Y,\xi)$ such that $L$ is a collection of periodic orbits of $\lambda_0$. We assume that $\lambda_0$ is hypertight in the complement of $L$.

Let $\Omega(Y\setminus {L})$ be the set of free homotopy classes of loops in $Y\setminus L$.
For every positive real number $T$ we define the set $\Omega^{T}_{L}(\lambda_{0})\subset \Omega(Y\setminus {L})$ of elements $\rho \in \Omega(Y\setminus {L})$ with the following properties:
\begin{itemize}
    \item $(\lambda_0,L,\rho)$ satisfies the PLC condition,
    \item Every Reeb orbit of $\lambda_0$ in $\rho$ has action  $< T$,
    \item $CH_{{L}}^{\rho}(\lambda_{0})\neq 0.$
\end{itemize}

\begin{defn}
The exponential homotopical growth rate of $CH_L(\lambda_0)$ is defined as the number $\limsup_{T \to +\infty} \frac{\log \# \Omega^{T}_{L}(\lambda_{0}) }{T}$. When this number is positive, we say that $CH_L(\lambda_0)$ has exponential homotopical growth.
\end{defn}

We use \cite[Theorem~1.5]{alves_reeb}. The explicit tests for covers in our definitions can only restrict the set of classes counted in \cite[Section~7.2]{alves_reeb}, so the same lower bound holds with our growth rate.

\begin{thm}\label{chap:growth-entropy}
 Let $L$ be a transverse link in a closed contact $3$-manifold $(Y,\xi)$ which admits a Reeb flow of zero topological entropy, and $\lambda_0$ a contact form on $(Y,\xi)$ such that 
\begin{itemize}
    \item $\lambda_0$ has $L$ as a set of Reeb orbits and is hypertight on the complement of $L$,
    \item the cylindrical contact homology $CH_L(\lambda_0)$ has exponential homotopical growth.
\end{itemize}
Then, the transverse link $L$ forces topological entropy.

Moreover, if $a>0$ denotes the exponential homotopical growth rate of $CH_L(\lambda_0)$, then for every contact form $\lambda$ on $(Y,\xi)$ which has $L$ as a set of Reeb orbits we have
\begin{equation}
    h_{top}(\phi_\lambda) \geq \frac{a}{\max f_\lambda},
\end{equation}
where $f_\lambda: Y \to (0, +\infty)$ is the function such that $\lambda=f_\lambda \lambda_0$. 
\end{thm}

\section{Flat knots and loops}\label{sec:flatknots}

This section presents some elementary facts on flat knots and loops. Let $\gamma$ be a flat knot in an embedded closed disk $\mathbb{D}$. The winding number of  $\dot \gamma /|\dot \gamma|$  is called the rotation number of $\gamma$ and is denoted by ${\rm rot}(\gamma)\in \Z.$ 

By the definition of rotation number, the knots $\gamma^{+}$ and $\gamma^{-}$ are contractible in $T_{1} \mathbb{D}$ if and only if ${\rm rot} (\gamma) = 0$. If $\text{rot}(\gamma)\neq0$, the oriented knots $\gamma^+$ and $\gamma^-$ represent respectively $\text{rot}(\gamma)$ and $-\text{rot}(\gamma)$ times the oriented fiber class. 

We call a smooth immersion $\gamma:[0,1]\to \mathbb{R}^{2}$ a {\bf loop} if $\gamma$ has only transverse self-intersections and $\gamma(0)=\gamma(1)$.  The point $\gamma(0)$ is the base point of the loop. A loop $\gamma$ is called simple if the map  \mbox{$\gamma:[0,1)\to \mathbb{R}^{2}$} is injective.

We may see a loop as a continuous curve from $\R / \Z$ to $\mathbb{R}^{2}$, not necessarily smooth at the base point. 
Every simple loop $\gamma$ bounds a topological disk $\mathbb D_\gamma$ in the plane.
To every loop $\gamma$, we assign a rotation number ${\rm rot}(\gamma)\in \R$ given by the variation in the argument of $\dot \gamma$ divided by $2\pi$. 

\begin{figure}[hbt!]
\includegraphics[scale=0.5]{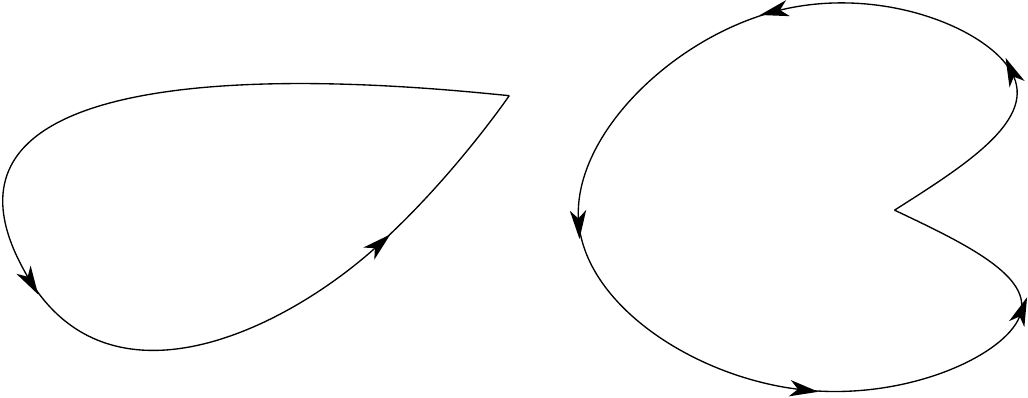}

\centering
\caption{An example of an outward loop (left) and an inwards loop (right).}
\label{out}
\end{figure}

We now define inward and outward loops.
\begin{defn}
We call a simple loop $\gamma:[0,1]\to \mathbb{R}^{2}$ an {\bf outward loop} (respectively, {\bf inward loop}) if the absolute value of ${\rm rot}(\gamma)$ is smaller than $1$ (respectively, larger than $1$). See Figure \ref{out}  \end{defn}

\begin{lem}\label{outwards}
Every nonsimple flat knot $\gamma\subset\mathbb D$ has a subarc which, after reparametrization, is a simple outward loop. %
\end{lem}

\begin{proof}
Choose as initial point a regular point on the boundary of the unbounded complementary region. Let $b$ be the first time the curve returns to a point already visited, say $\gamma(b)=\gamma(a)$ with $0<a<b$. The arc $\gamma|_{[a,b]}$ is a simple loop. The arc preceding $a$ approaches its base point from the exterior, since otherwise it would have met the loop earlier. Thus the corner is convex. By the turning angle formula, the absolute change of tangent angle along the arc, excluding the turn at the corner, lies in $(\pi,2\pi)$. This proves the assertion. \end{proof}

\begin{rem}
For a simple loop with a transverse corner, the turning angle formula identifies our outward loops with the loops with a convex corner of \cite[Section~5.3]{Angenent2005CurveSA}. See also \cite{Evans2020CombinatorialPO}.
\end{rem}

\subsection{Linking invariants} \label{section:examples} 

In this section, we state a topological result for transverse lifts of flat knots. According to our knowledge, such results have not been found in the literature.

The unit tangent bundle $T_1 \mathbb{D}$ is diffeomorphic to $ \mathbb{D} \times S^1$. To make this identification concrete, we choose the diffeomorphism which takes $p\in \mathbb{D}$ and $v \in T_p \mathbb{D}$ to $(p,\theta(v)) \in \mathbb{D} \times S^1$, where $\theta(v)\in \R / 2\pi \Z$ is the counterclockwise Euclidean angle from $\partial_x$ to $v$ in these coordinates. Here, we consider $\mathbb{D}$ as a subset of $\mathbb{R}^2$ with coordinates $(x,y)$, and $S^1$ as the quotient $\mathbb{R}/ 2\pi \mathbb{Z}$.

\begin{thm}\label{teom1}
Let $\gamma\subset \D \setminus \partial \D$ be a flat knot. Then either both components of $\mathcal{L}_{\gamma}$ are non-contractible in $T_1 \mathbb{D}$, or for every disk $F \subset T_1 \mathbb{D}$ that fills a (possibly simple) cover of one of the components of $\mathcal{L}_{\gamma}$ the interior of $F$ intersects $\mathcal{L}_{\gamma}$.
\end{thm}

The next corollary follows by lifting a filling disk to the double cover $T_1\D\to PT_1\D$. Its boundary lifts to a cover of one component of $\mathcal L_\gamma$, and the inverse image of $P\mathcal L_\gamma$ is $\mathcal L_\gamma$.

\begin{cor} \label{corteom1}
   Let $\gamma\subset \D \setminus \partial \D$ be a flat knot and $P\mathcal{L}_{\gamma}$ the transverse lift of $\gamma$ to the projectivization $PT_1\D$ of $T_1\D$. Then, either $P\mathcal{L}_{\gamma}\subset PT_1\D$ is non-contractible or every disk $F \subset PT_1\D$ that fills a cover of $P\mathcal{L}_{\gamma}$ has an interior intersection point with $P\mathcal{L}_{\gamma}$.
   
\end{cor}

To prove Theorem \ref{teom1}, we distinguish two different cases: ${\rm rot}(\gamma)=0$ and ${\rm rot}(\gamma)\neq 0.$ In the second case, the theorem is obvious.

We now introduce the necessary invariants to establish the first case. We thus assume that the rotation number of our flat knot $\gamma:S^1\to\mathbb{D}$ is zero. This assumption implies that both components of $\mathcal{L}_{\gamma}$ are contractible in $T_1 \mathbb{D}$.

For the following computation we use Euclidean arclength as parameter, with period equal to the length of $\gamma$.
We now slightly push $\gamma$ in the normal direction $n_{\gamma}=J\dot{\gamma}$, where 
$$
   J=
  \left[ {\begin{array}{cc}
  0 & 1 \\
  -1 & 0 \\
  \end{array} } \right]
$$ 
is the rotation by $-\pi /2$ in $T\mathbb{D}$. We denote the push-off of $\gamma$ by $\beta$; clearly, $\beta$ is also a flat knot.   We call $\beta$ the framing of $\gamma.$

\begin{rem}
\label{rem1} 
The framing $\beta$ of $\gamma$ as defined above has the following properties:
\begin{enumerate} 
  \item If the self-intersection number of $\gamma$ is $n,$ then the number of intersections between $\gamma$ and $\beta$, counted with multiplicity, is $2n$ for a sufficiently small push-off. Here, the self-intersection number of $\gamma$ is defined as
  $$
  \frac{1}{2}\#\big\{(t_{1},t_{2})\in S^{1}\times S^{1}: \   t_{1}\neq t_{2} \  \mbox{and} \  \gamma(t_{1})=\gamma(t_2)\big\}.
  $$ 
  \item $\gamma$ and $\beta$ have the same rotation number.
  \item $\beta^\pm$  lies in a small tubular neighborhood of $\gamma^\pm$ and is isotopic to $\gamma^\pm$ in $T_1 \mathbb{D}\setminus \gamma^\mp.$
\end{enumerate}
\end{rem}

We lift the knots $\beta^{+},$ $\beta^{-},$ $\gamma^{+}$ and $\gamma^{-}$ to $\mathbb{D}\times \mathbb{R}$ along the natural covering map $\uppi:\mathbb{D} \times \mathbb{R}\to T_1 \D.$

The covering map $\uppi$ has the following properties.
\begin{itemize}
    \item $\uppi(p,\tau+2\pi)=\uppi(p,\tau)$.
    \item $\uppi^{-1}(\operatorname{im}\gamma^-)$ is a disjoint union of closed curves in $\mathbb D\times\mathbb R$.
    \item If $\uppi(p,\tau)=\gamma^-(-t)$, then $\uppi(p,\tau+\pi)=\gamma^+(t)$.
\end{itemize}
We choose a  connected component of $\uppi^{-1}(\gamma^{-})$ and denote it by $\gamma^{-}_{0}(t)$. Let $\beta^{-}_{0}(t)$ be the connected component of  $\uppi^{-1}(\beta^{-}),$ which lies in a tubular neighborhood of  $\gamma^{-}_{0}.$

Given $i\in \Z$, we fix the following notation: 

\begin{itemize}
    \item $\gamma^{+}_{i}(t):=\gamma^{-}_{0}(-t)+(0,(2i+1)\pi)$.
     \item $\gamma^{-}_{i}(t):=\gamma^{-}_{0}(t)+(0,2i\pi)$.
       \item $\beta^{+}_{i}(t):=\beta^{-}_{0}(-t)+(0,(2i+1)\pi)$.
     \item $\beta^{-}_{i}(t):=\beta^{-}_{0}(t)+(0,2i\pi)$.
\end{itemize}

\begin{rem}\label{teom2}
From Remark \ref{rem1}, the following is true for any flat knot $\gamma$ with zero rotation number:
\begin{itemize}
    \item  $\gamma^{+}_{i}$ is isotopic to $\beta^{+}_{i}$ in  $\mathbb{D}\times \mathbb{R} \setminus \gamma^{-}_{0}$ for every $i$.
    \item $\gamma^{-}_{i}$ is isotopic to $\beta^{-}_{i}$ in $\mathbb{D}\times \mathbb{R} \setminus \gamma^{-}_{0}$ for every $i\neq 0$.
    \item $\uppi(\gamma^\pm_{i}(t))=\gamma^\pm(t)$ and $\uppi(\beta^\pm_{i}(t))=\beta^\pm(t)$ for every $i$.
\end{itemize}

\end{rem}

 \begin{defn} \label{def:linkinginvariants}
 Using the notation above, we define the following linking invariants for flat knots with zero rotation number:
\begin{itemize}
\item $\mathrm{lk}^{+}_{i}(\gamma):=\mathrm{lk}(\gamma^{-}_{0},\beta^{+}_{i})$ for every $i$.
\item $\mathrm{lk}^{-}_{i}(\gamma):=\mathrm{lk}(\gamma^{-}_{0},\beta^{-}_{i})$ for every $i\neq 0$.
\item $\mathrm{sl}_{0}(\gamma):=\mathrm{lk}(\gamma^{-}_{0},\beta^{-}_{0})$.
\item $\mathrm{sl}_{+}(\gamma):=\sum_{i\in \Z}\mathrm{lk}^{+}_{i}(\gamma)$.
\item $\mathrm{sl}_{-}(\gamma):=\sum_{i\in \Z \setminus \{0\}}\mathrm{lk}^{-}_{i}(\gamma).$
\end{itemize}
 \end{defn}

See Section \ref{A} for the definition of linking number. The sums are finite, since a sufficiently large vertical translation separates the two compact curves by a horizontal plane.
\begin{rem}
The link invariants are defined only when the rotation number of a flat knot is zero because otherwise, its lifts are not closed in $\mathbb{D}\times \mathbb{R}.$
\end{rem}

For a curve with only double points we record the contribution of each double point $p$ to these linking numbers. Let $\Delta_p>0$ be the absolute difference of the real angular coordinates on the two branches of $\gamma^-_0$ above $p$. Transversality gives $\Delta_p\notin\pi\Z$. For each $i\in\Z$ we have
\begin{equation}\label{eq:local-link-signs}
\begin{aligned}
\mathrm{lk}(\gamma^-_0,\beta^-_i)
 &= -\sum_{p:\,|2i\pi|<\Delta_p}\operatorname{sgn}(\sin\Delta_p),\\
\mathrm{lk}(\gamma^-_0,\beta^+_i)
 &= \phantom{-}\sum_{p:\,|(2i+1)\pi|<\Delta_p}\operatorname{sgn}(\sin\Delta_p).
\end{aligned}
\end{equation}
Indeed, let $h=2i\pi$ or $(2i+1)\pi$, respectively. Near $p$ there are two mixed crossings, one for each choice of the branch that is pushed off. As the size of the push-off tends to zero, the height differences (original minus translated branch) tend to $\Delta_p-h$ and $-\Delta_p-h$. If $|h|>\Delta_p$, the same component passes over at both crossings and their signs cancel. If $|h|<\Delta_p$, the branch with the larger original angle passes over at both crossings. For $\beta^-_i$ each sign is then the sign of the determinant of the two projected tangents, overpass first, namely $-\operatorname{sgn}(\sin\Delta_p)$. Reversing the orientation of the translated curve for $\beta^+_i$ changes both signs. Formula \eqref{def_linking_number} gives \eqref{eq:local-link-signs}.

\begin{ex}\label{k8}
Let $k_8$ be the standard figure eight with one double point $p$ and rotation number zero. By Lemma \ref{outwards} we have $\pi<\Delta_p<2\pi$, so \eqref{eq:local-link-signs} gives $\mathrm{sl}_+(k_8)=-2$, $\mathrm{sl}_-(k_8)=0$ and $\mathrm{sl}_0(k_8)=1$.
\end{ex}

\begin{lem} \label{lem:formulaslinking}
The linking invariants satisfy the following relations:
\begin{itemize}
    \item[(i)] $\mathrm{lk}^{+}_{i}(\gamma)=\mathrm{lk}(\gamma^{-}_{0},\gamma^{+}_{i})=\mathrm{lk}(\gamma^{+}_0,\gamma^{-}_{i+1})$ for every $i$.
    \item[(ii)] $\mathrm{lk}^{-}_{i}(\gamma)=\mathrm{lk}(\gamma^{-}_{0},\gamma^{-}_{i})=\mathrm{lk}(\gamma^{+}_{0},\gamma^{+}_{i})$ for every $i\neq 0$.
   
\end{itemize}
\end{lem}

\begin{proof}
The first equalities in (i) and (ii) follow from Remark \ref{teom2}. Translation by $(0,\pi)$ sends $\gamma^-_0$ to $-\gamma^+_0$, $\gamma^+_i$ to $-\gamma^-_{i+1}$ and $\gamma^-_i$ to $-\gamma^+_i$, where the minus sign denotes reversal of orientation. The other equalities follow since simultaneous reversal of the two orientations preserves linking number.
\end{proof}

\subsection{Arnold moves}

In \cite{arnold1994topological}, Arnold introduced the following moves of flat knots; see also \cite[Section~2.2]{hayano2015new}.

\begin{figure}[b]
\includegraphics[scale=0.3]{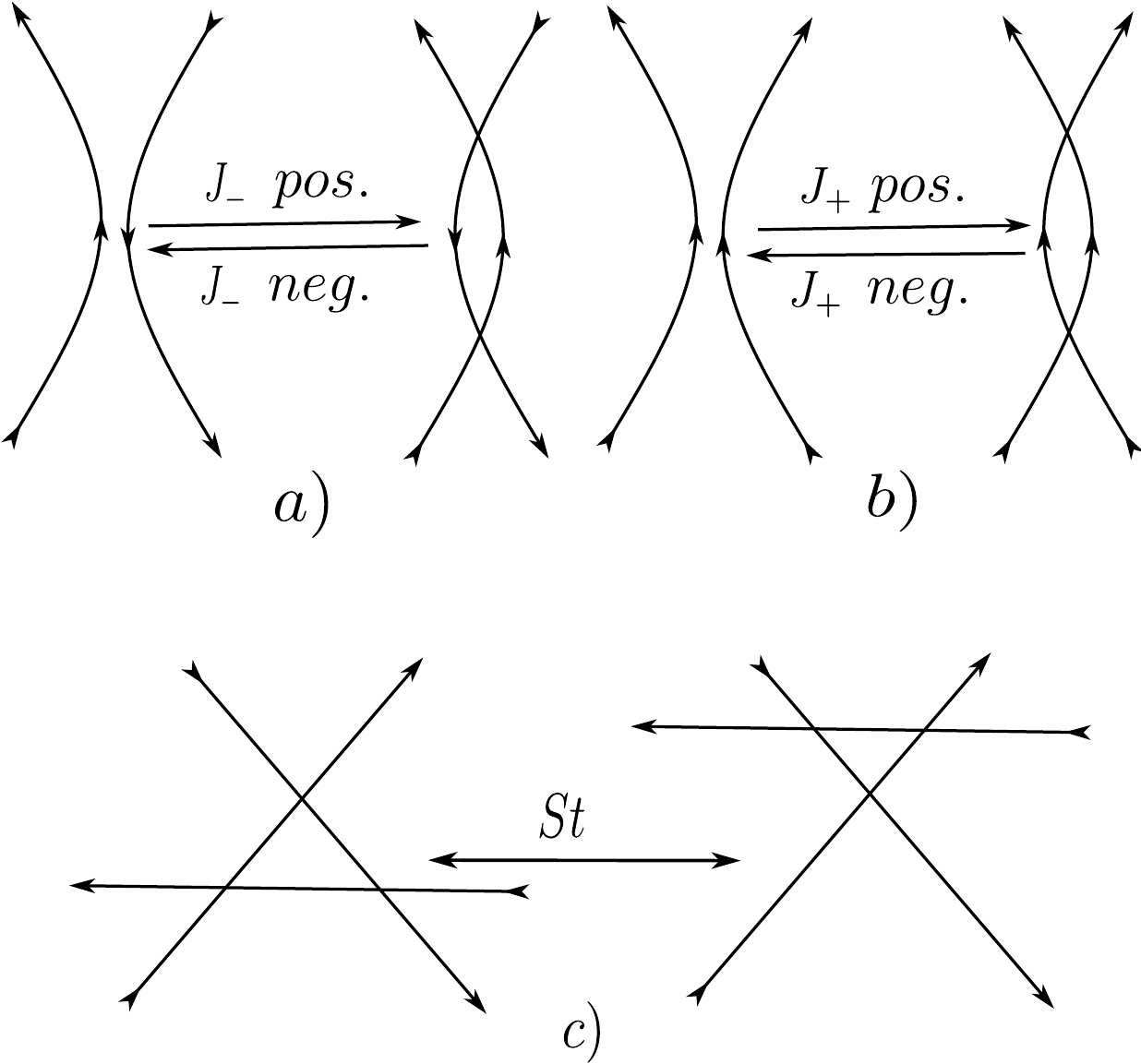}
\centering
\caption{Arnold's $J_{\pm}$ and $St$-moves.}
\label{fig:Jmoves}
\end{figure}

\begin{defn}[Arnold]The following moves are defined for a flat knot.
\begin{itemize}
    \item $J_+$-move:  realized by a regular homotopy with a self-tangency whose tangent directions coincide. 
    \item $J_-$-move: realized by a regular homotopy with a self-tangency whose tangent directions are opposite. 
    \item $St$-move: also called triple point crossing or strange move, it is realized by a regular homotopy that passes through a triple point.
\end{itemize}

   The $J_{\pm}$-moves are said to be positive (negative) if they increase (decrease) the number of double points by 2. See Figure \ref{fig:Jmoves}.

\end{defn}

 In \cite[Theorem~1]{CM_1937__4__276_0}, Whitney showed that any two flat knots with the same rotation number are homotopic under a regular homotopy. Later, Arnold proved that any generic regular homotopy consists of $J_{+}$, $J_{-}$, and $St$-moves. Other properties of these moves are found in \cite{arnold1993plane,arnold1994topological,arnol1995invariants}.

\begin{rem}\label{st}
We only focus on $J_{\pm}$-moves since $St$-moves do not change the transverse isotopy class of $\mathcal{L}_{\gamma}$. 
\end{rem}

The following proposition relates the linking invariants to the $J_{\pm}$-moves. %

\begin{prop}\label{prop1}
The following assertions are valid for a flat knot in $\D$ with zero rotation number.
\begin{itemize}
    \item[(i)] A positive (negative) $J_-$-move changes $\mathrm{sl}_+$ by $-2$ ($+2$) and leaves $\mathrm{sl}_-$ and $\mathrm{sl}_0$ unchanged. %
    \item[(ii)] A positive (negative) $J_+$-move changes either $\mathrm{sl}_-$ or $\mathrm{sl}_0$ by $-2$ ($+2$) and leaves the other two invariants unchanged. %
\end{itemize} 
\end{prop}

We now deduce Theorem \ref{teom1} from Proposition \ref{prop1}. The proof of the proposition is given at the end of this section.

\begin{rem}
    In the proof of Theorem \ref{teom1}, we may assume that $\gamma$ has only double self-intersections. A sufficiently small perturbation separates multiple crossings without introducing a self-tangency. It induces an isotopy of the lifted link, so the filling property is unchanged. The lifted curves and their small framed push-offs vary continuously through disjoint pairs, preserving all the linking numbers above. %
\end{rem}

\begin{proof}[Proof of Theorem \ref{teom1} assuming Proposition \ref{prop1}]
Let $\gamma\subset \D$ be a flat knot. If ${\rm rot}(\gamma) \neq 0$, then both components of $\mathcal{L}_{\gamma}$ are noncontractible in $T_1\mathbb{D}$ since $\gamma^{+}$ and $\gamma^{-}$ are homotopic to a non-trivial cover of the fiber of $T_1\mathbb{D}$. Thus, the conclusions of Theorem \ref{teom1} are immediate. 

Now assume that ${\rm rot}(\gamma) = 0$. In this case, we start with the following claim.

\begin{claim} \label{claim1}
If $\mathrm{sl}_{-}(\gamma)$ or $\mathrm{sl}_{+}(\gamma)$ is nonzero, then every disk $F\subset \D \times S^1$ that fills a (possibly simple) cover of a component of $\mathcal{L}_\gamma$ has an interior intersection point with $\mathcal{L}_{\gamma}$.
\end{claim} 

\begin{proof}[Proof of Claim \ref{claim1}] 
Assume $\mathrm{sl}_{-}(\gamma)\neq 0$. 
If $F\subset \D \times S^1$ is a disk that fills a cover of $\gamma^{-}$,  we denote by $F_0$ the lift of $F$ to $\mathbb{D}\times \mathbb{R}$ which fills a cover of $\gamma^{-}_0$. 
Since $\mathrm{sl}_{-}(\gamma)\neq 0,$ we conclude from  Lemma \ref{lem:formulaslinking}-(ii) that there exists $i\in \Z \setminus \{0\}$ such that $\mathrm{lk}(\gamma^{-}_0,\gamma^{-}_i)\neq 0$. It follows that the interior of the disk $F_0$ intersects $\gamma^{-}_i$, and using $\uppi(\gamma^{-}_i)=\gamma^{-} $ and $\uppi(F_0)=F$ we conclude that the interior of $F$ intersects~$\gamma^-$.  A similar argument using Lemma \ref{lem:formulaslinking}-(ii) shows that for any disk $F'\subset \D \times S^1$ that fills a cover of $\gamma^+$ the interior of $F'$ must intersect $\gamma^+$. The case $\mathrm{sl}_{+}(\gamma)\neq 0$ is analogous. \end{proof}

We now show that at least one of the invariants $\mathrm{sl}_{-}(\gamma)$ or $\mathrm{sl}_{+}(\gamma)$ is nonzero. As mentioned, Whitney's result shows that any flat knot with zero rotation number is regularly homotopic to $k_{8}$.
By a result of Arnold, any generic regular homotopy consists of a finite sequence of $J_{\pm}$- and $St$-moves. We choose such a homotopy $H$ from $k_8$ to $\gamma$.
As mentioned in Remark \ref{st}, a $St$-move does not change the link invariants. We fix the following notation
\begin{itemize}
    \item $n_1$ is the difference between the number of positive and negative $J_-$-moves in the homotopy $H$,
    \item $n_2$ is the difference between the number of positive and negative $J_+$-moves in the homotopy $H$.
\end{itemize}
By Proposition \ref{prop1}, the following identities hold
\begin{equation}\label{self1}
    \mathrm{sl}_{+}(\gamma)=\mathrm{sl}_{+}(k_{8})-2n_{1},
\end{equation}
 and 
 \begin{equation}\label{self2}
   \mathrm{sl}_{-}(\gamma)+\mathrm{sl}_{0}(\gamma)=\mathrm{sl}_{-}(k_{8})+\mathrm{sl}_{0}(k_{8})-2n_{2}.
 \end{equation}

\begin{claim} \label{claim:selfint}
The self-intersection number of $\gamma $ is equal to $2n_{1}+2n_{2}+1.$
\end{claim}

Claim \ref{claim:selfint} follows from a straightforward application of the definitions of $J_{\pm}$-moves.

Equations \eqref{self1}, \eqref{self2} and  Example \ref{k8} imply the following identities
\begin{equation}\label{sl+}
  \mathrm{sl}_{+}(\gamma)=-2n_{1}-2  
\end{equation} and 
\begin{equation}\label{sl-}
\mathrm{sl}_{-}(\gamma)+\mathrm{sl}_{0}(\gamma)=-2n_{2}+1.
\end{equation}

To complete the proof of Theorem \ref{teom1}, we first assume that $n_{1}\neq -1.$  In this case, $\mathrm{sl}_{+}(\gamma)\neq 0$ and thus Claim \ref{claim1} implies that the conclusions of Theorem \ref{teom1} hold.  

We now assume that $n_{1}= -1,$ which implies $\mathrm{sl}_{+}(\gamma)= 0$. If $\mathrm{sl}_{-}(\gamma)\neq 0,$ then Theorem \ref{teom1} follows from Claim \ref{claim1}. We now show that $n_1=-1$ necessarily forces $\mathrm{sl}_{-}(\gamma)\neq 0$. By contradiction,  suppose that $\mathrm{sl}_{-}(\gamma)= 0.$ 
From \eqref{sl-}, we have 

\begin{equation}\label{eq}
  \mathrm{sl}_{0}(\gamma)=\mathrm{sl}_{0}(\gamma)+\mathrm{sl}_{-}(\gamma)= -2n_{2}+1. 
\end{equation}

\begin{figure}[hbt!]
\includegraphics[scale=0.5]{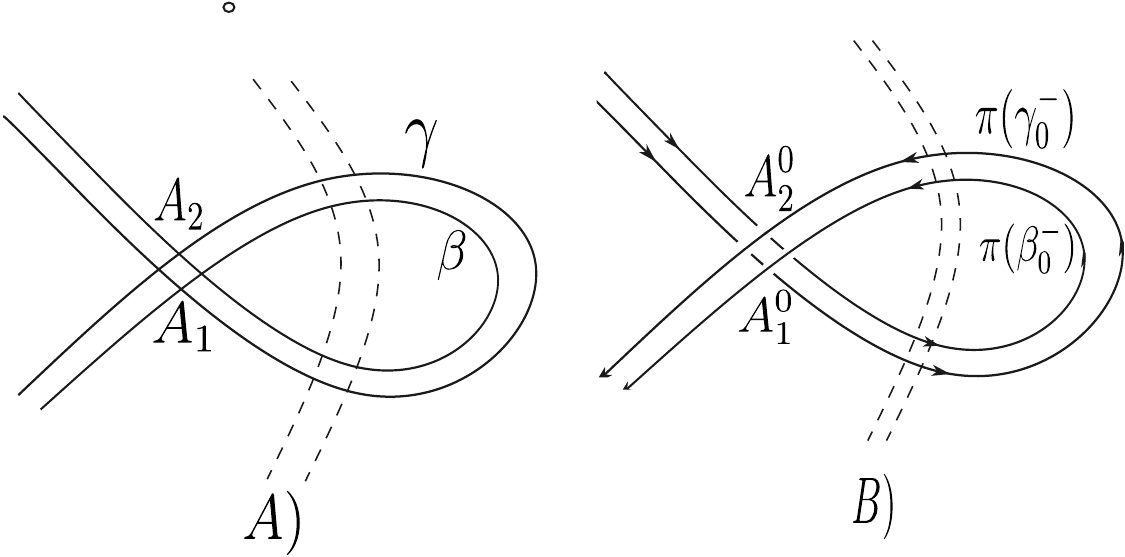}
\caption{Framing of an outward loop in $\mathbb{D}$ and  link diagram of its lift near the intersection}
\centering
\label{fig:J+J}
\end{figure}

By Claim \ref{claim:selfint} and $n_1=-1$, the number of double points of $\gamma$ is $2n_2-1$. Hence the diagram of $\gamma^-_0$ and $\beta^-_0$ has $2(2n_2-1)$ mixed crossings by Remark \ref{rem1}-(1).

Since $\mathrm{rot}(\gamma)=0$, the curve is not simple. By Lemma \ref{outwards}, it contains a simple outward loop. At its base point $p$ we have $\pi<\Delta_p<2\pi$, so both mixed crossings near $p$ are positive by the computation in \eqref{eq:local-link-signs}. See Figure \ref{fig:J+J}. Even if all other mixed crossings were negative, we would have
\[
-2n_2+1=\mathrm{sl}_0(\gamma)
\geq \tfrac12\big(2-(2(2n_2-1)-2)\big)=-2n_2+3,
\]
contradicting \eqref{eq}. This proves Theorem \ref{teom1}.
\end{proof}

Before proving Proposition \ref{prop1}, we show a series of claims.

\begin{claim} \label{claim3}
$\mathrm{lk}^{+}_{i}(\gamma)=\mathrm{lk}^{+}_{-i-1}(\gamma)$ for every $i\in \mathbb{Z}$ and $\mathrm{lk}^{-}_{i}(\gamma)=\mathrm{lk}^{-}_{-i}(\gamma)$ for every $i\in \mathbb{Z}\setminus\{0\}.$
\end{claim}

\begin{proof}[Proof of Claim \ref{claim3}]
We only prove the first part of the claim since the proof of the second part is similar. With the circle written additively, let $q:S^1\to S^1$ be the orientation reversing map $q(t)=-t$. From the definitions of $\gamma^{\pm}$ and $\beta^{\pm},$ and properties given in Remark \ref{teom2}, we obtain 
$$
\begin{aligned} 
\mathrm{lk}^{+}_{i}(\gamma) & =\mathrm{lk}(\gamma^{-}_{0},\beta^{+}_{i})=\mathrm{lk}(\gamma^{-}_{0},\gamma^{+}_{i})=\mathrm{lk}(\gamma^{-}_{0}\circ q,\gamma^{+}_{i}\circ q)\\ 
&=\mathrm{lk}\big(\gamma^-_0\circ q-(0,(2i+1)\pi),\gamma^+_i\circ q-(0,(2i+1)\pi)\big)\\
& = \mathrm{lk}(\gamma^{+}_{-i-1},\gamma_{0}^{-}) = \mathrm{lk}(\gamma_{0}^{-},\gamma^{+}_{-i-1}) 
 = \mathrm{lk}(\gamma^{-}_{0},\beta^{+}_{-i-1})\\ & =\mathrm{lk}^{+}_{-i-1}(\gamma),
\end{aligned}
$$
for every $i\in \Z$, as desired.
\end{proof}

\begin{lem} \label{lem_Jinv}
 $\mathrm{lk}^{+}_{i}(\gamma)$ is invariant under $J_+$-moves for every $i\in \mathbb{Z}.$ Similarly,  $\mathrm{lk}^{-}_{i}(\gamma)$ and $\mathrm{sl}_{0}(\gamma)$ are invariant under  $J_-$-moves for every $i\in \Z\setminus\{0\}$.   
\end{lem}

\begin{proof}
During a $J_+$-move the positive and negative lifts remain mutually disjoint, even if one of them acquires a self-intersection. The first assertion follows from the homotopy invariance in Section \ref{A} and Lemma \ref{lem:formulaslinking}. During a $J_-$-move the negative lift remains embedded, so it and its sufficiently small framed push-off vary by an isotopy. Lifting this isotopy proves the second assertion. See also \cite[Lemma~1.4]{HS}.
\end{proof}

While performing a $J_{+}$-move ($J_-$-move) from $\gamma$ to $\hat \gamma$, we obtain a curve $\gamma_T=\gamma_T(t)$ with a direct (opposite) self-tangency. Let us denote this point of tangency by $\gamma_T(0)$, and let $t_0>0$ be such that $\gamma_T(t_0)=\gamma_T(0)$ and $\gamma_T(t) \neq \gamma_T(0)$ for every $t\in (0,t_0)$. We measure the change of a continuous tangent angle along $\gamma_T|_{[0,t_0]}$, divided by $2\pi$, and denote it by $w$. 

\begin{defn}
We call the move a $J^k_\pm$-move if $k=\lfloor w\rfloor$.
\end{defn}

Notice that different choices of $\gamma_T|_{[0,t_0]}$ give  winding numbers with opposite signs.  This follows from $\mathrm{rot}(\gamma)=0$. For $J_-$-moves, the winding number is a half-integer, and a $J_-^k$-move corresponds to a $J_-^{-k-1}$-move if one replaces the loop $\gamma_T|_{[0,t_0]}$. For $J_+$-moves, the winding number is an integer, and a $J_+^k$-move corresponds to a $J_+^{-k}$-move after replacing $\gamma_T|_{[0,t_0]}.$

\begin{lem}\label{lem_Jk} The following assertions hold.

\begin{itemize}
    \item[(i)] Consider a positive $J_-^{k}$-move from $\gamma$ to $\hat \gamma$.  Then $\mathrm{lk}^{+}_{i}(\hat \gamma)=\mathrm{lk}^{+}_{i}(\gamma)-1$ if $i\in \{k,-k-1\}$, and $\mathrm{lk}^{+}_{i}(\hat \gamma)=\mathrm{lk}^{+}_{i}(\gamma)$ for every $i\not \in  \{k,-k-1\}.$ 
    \item[(ii)]Consider a positive $J^{k}_{+}$-move from $\gamma$ to $\hat \gamma$, where $k\neq 0$. Then 
$\mathrm{lk}^{-}_{\pm k}(\hat{\gamma})=\mathrm{lk}^{-}_{\pm k}(\gamma)-1,$ and $\mathrm{lk}^{-}_{i}(\hat{\gamma})=\mathrm{lk}^{-}_{i}(\gamma)$ for every $i\notin\{0,k,-k\}$. Moreover, $\mathrm{sl}_{0}(\hat \gamma)=\mathrm{sl}_{0}(\gamma).$
    \item[(iii)] Consider a positive $J^{k}_{+}$-move from $\gamma$ to $\hat{\gamma}$, where $k=0$. Then $\mathrm{lk}^{-}_{i}(\hat{\gamma})=\mathrm{lk}^{-}_{i}(\gamma)$ for every $i\neq 0,$ and
$\mathrm{sl}_{0}(\hat \gamma)=\mathrm{sl}_{0}(\gamma)-2$.
\end{itemize}
 \end{lem}

\begin{figure}[htbp]
\includegraphics[scale=0.4]{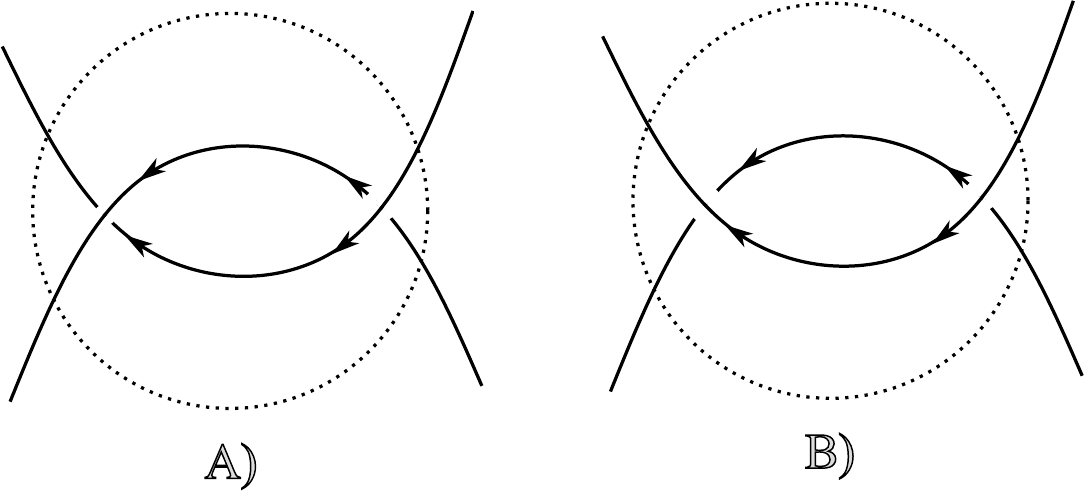}
\centering
\caption{Two possible link diagrams after the positive $J^{k}_{+}$-move.}
\label{fig:Link}
\end{figure}

\begin{proof}
A positive move creates two double points, hence four mixed crossings with the push-off. Choose the push-off sufficiently small after the move. All pre-existing double points have unchanged contributions in \eqref{eq:local-link-signs}. Let $d=2\pi|w|$ be the absolute angular difference at the tangency. For $d>0$ the two new differences lie just below and just above $d$, respectively. Indeed, the two branches are locally graphs over their common tangent line, and the difference of their slopes has opposite signs at the two new intersections. Thus the two sines have opposite signs.

For a $J_-^k$-move, $d=|2k+1|\pi$. In the second sum of \eqref{eq:local-link-signs} the two contributions cancel if $|(2i+1)\pi|<d$, and neither occurs if $|(2i+1)\pi|>d$. At equality, i.e.\ for $i=k,-k-1$, only the larger difference contributes. Its sine is negative, giving a change of $-1$ for each such $i$.

For a $J_+^k$-move with $k\neq0$, $d=2|k|\pi$. The same argument in the first sum gives a change of $-1$ for $i=\pm k$ and zero otherwise, since the sine just above $d$ is positive. If $k=0$, both new angular differences lie in $(0,\pi)$. All four mixed crossings for $i=0$ are negative, so $\mathrm{sl}_0$ decreases by two. The other indices give zero change. See Figure \ref{fig:Link}.
\end{proof}

\begin{proof}[Proof of Proposition \ref{prop1}] 
Performing a positive $J_{-}$-move from $\gamma$ to $\hat \gamma$, we obtain by Lemma \ref{lem_Jinv}, $\mathrm{sl}_{0}(\hat{\gamma})=\mathrm{sl}_{0}(\gamma)$ and
$$
    \mathrm{sl}_{-}(\hat{\gamma})=\sum_{i\neq 0}\mathrm{lk}^{-}_{i}(\hat{\gamma})=\sum_{i\neq 0}\mathrm{lk}^{-}_{i}({\gamma})=\mathrm{sl}_{-}(\gamma).
$$
By Lemma \ref{lem_Jk}-(i), we obtain 
$$
\mathrm{sl}_{+}(\hat{\gamma})=\sum_{i\in \Z}\mathrm{lk}^{+}_{i}(\hat{\gamma})=\sum_{i\in \Z}\mathrm{lk}^{+}_{i}({\gamma})-2=\mathrm{sl}_{+}(\gamma)- 2.
$$ 
This proves (i). Item (ii) follows in the same manner from Lemma \ref{lem_Jinv} and Lemma \ref{lem_Jk}-(ii) and (iii). Reversing the moves gives the assertions for negative moves. 
\end{proof}

\subsection{Topological properties of flat knots} 

Before presenting the topological properties of $T_{1} \mathbb{D}  \setminus \mathcal{L}_{\gamma}$ which we will use, we introduce some terminology.

We denote by $PT_1 \mathbb{D}$ the projectivized unit tangent bundle of $\mathbb{D}$, that is, the union over all points $p \in \mathbb{D}$ of the space of non-oriented lines in $T_p \mathbb{D}$. Clearly $PT_1 \mathbb{D}$ is a solid torus and is doubly covered by $T_1 \mathbb{D}$. 
Using the identification introduced above between $T_1 \mathbb{D}$ and $\mathbb{D} \times S^1 $, we can see this double cover as a map $\Pi:\mathbb{D}  \times S^1\to PT_1 \mathbb{D}$. It is easy to see that the group of deck transformations associated with the cover $\Pi$ is generated by the diffeomorphism $f:\mathbb{D} \times S^1 \to \mathbb{D} \times S^1$ defined by $f(x,y,\theta)= (x,y,\theta + \pi).$
 
Notice that for any flat knot $\gamma\subset \D$  the diffeomorphism $f$ interchanges the two components of the link $\mathcal{L}_\gamma$. It follows that $P\mathcal{L}_\gamma := \Pi(\mathcal{L}_\gamma)$ is an embedded knot in $PT_1 \mathbb{D}$.

More generally, for any surface $\Sigma$ we denote by $PT_1 \Sigma$ the projectivized unit tangent bundle of $\Sigma$, and by $\Pi: T_1 \Sigma \to PT_1 \Sigma $ the canonical double-covering map.

We recall some classical results from three-dimensional topology.
\begin{thm*}[Dehn's Lemma]
Let $M$ be a smooth $3$-manifold with boundary. If a smooth embedded circle $\alpha\subset\partial M$ is nullhomotopic in $M$, then it bounds a smoothly and properly embedded disk in $M$.
\end{thm*}

See \cite[Corollary~3.2]{Hatcher-3folds}.

\begin{thm}\cite[Corollary~31.8]{Papakyriakopoulos1957}\label{lemma:finiteorder}
If $U$ is an open connected subset of $S^3$, then $\pi_1(U)$ has no element of finite order.
\end{thm}

In particular, if $L$ is a link in the interior of $T_1\mathbb{D}=\mathbb{D}\times S^1$, then $\pi_1(T_1\mathbb{D}\setminus L)$ has no non-trivial element of finite order. Indeed, $T_1\mathbb{D}\setminus L$ is homotopy equivalent to $\mathrm{int}(T_1\mathbb{D})\setminus L$, which is an open connected subset of $S^3$ once we embed $\mathbb{D}\times S^1$ in $S^3$.

In the solid torus $T_1 \mathbb{D}= \mathbb{D}\times S^1$ we consider the coordinates $(x,y) \in \mathbb{D}$ and $\theta \in S^1= \mathbb{R}/2\pi \mathbb{Z}$. 
The boundary $\mathcal{T}:=\partial(T_1 \mathbb{D})$ is a two-dimensional torus, and we denote by $\iota: \mathcal{T} \to T_1 \mathbb{D}$ its embedding in the solid torus.

\begin{lem} \label{lemma:injrot}
Let $\gamma\subset \D\setminus \partial \D$ be a flat knot with ${\rm rot}(\gamma) \neq 0$.
Then the map $\iota_*: \pi_1(\mathcal{T}) \to \pi_1(T_1 \mathbb{D}  \setminus \mathcal{L}_\gamma)$ induced by the embedding $\iota$ is injective.
\end{lem}
\begin{proof}
Write $V=T_1\D$, let $\alpha=\partial\D\times\{0\}$ be the meridian and let $\mathcal K=\{0\}\times S^1$ be the oriented core. Orient the meridional disk $\mathcal D_0=\D\times\{0\}$ so that $[\mathcal D_0]\cdot[\mathcal K]=1$, and give $\alpha$ the boundary orientation.

Since $[\gamma^+]=\mathrm{rot}(\gamma)[\mathcal K]$, the intersection pairing $H_2(V,\partial V)\times H_1(V)\to\mathbb Z$ gives $[\mathcal D_0]\cdot[\gamma^+]=\mathrm{rot}(\gamma)$.

Any map of a disk into $V$ with boundary $\alpha^m$ represents $m[\mathcal D_0]$ in $H_2(V,\partial V)$, since $H_2(V)=0$ and hence the boundary map is injective. Its intersection number with $\gamma^+$ is $m\,\mathrm{rot}(\gamma)$, which is nonzero for $m\ne0$. Thus no nonzero power of $\alpha$ is contractible in the complement.

Every element of $\pi_1(\mathcal T)$ outside $\langle\alpha\rangle$ already has nontrivial image in $\pi_1(V)$. This proves injectivity.
\end{proof}

\begin{lem} \label{lemma:injunknotted}
Let $\gamma\subset \D\setminus \partial \D$ be a flat knot with ${\rm rot}(\gamma)=0$.
Then the map $\iota_*: \pi_1(\mathcal{T}) \to \pi_1(T_1 \mathbb{D}  \setminus \mathcal{L}_\gamma)$ induced by the embedding $\iota$ is injective. The corresponding inclusion $\partial(PT_1\D)\hookrightarrow PT_1\D\setminus P\mathcal L_\gamma$ also induces an injection on fundamental groups.
\end{lem}

\begin{proof}
It suffices to prove that the meridian $\alpha=\partial\D\times\{0\}$ is noncontractible in $T_1\D\setminus\mathcal L_\gamma$. Otherwise $\Pi(\alpha)$ would be an embedded circle in $\partial(PT_1\D)$ contractible in $PT_1\D\setminus P\mathcal L_\gamma$. By Dehn's lemma \cite[Corollary~3.2]{Hatcher-3folds}, it would bound a properly embedded disk $\mathcal D_\alpha$ in this complement.
The solid torus $PT_1 \mathbb{D}$ inherits coordinates $(x,y,\theta) \in \mathbb{D} \times \mathbb{R}/ {\pi \mathbb{Z}}$ from  $T_1 \mathbb{D}$.%

Let $X$ be a vector field on  $PT_1 \mathbb{D}$ that
coincides with $\partial_\theta$ near $\Pi(\alpha)$,
 is everywhere transverse to $\mathcal{D}_\alpha$, and is everywhere tangent to $\partial (PT_1 \mathbb{D})$. 
 Denote by $\phi_X^t, t\in \R,$ the flow of $X$. 

Let $\epsilon>0$ be such that $\phi_X^t(x,y,0) = (x,y,t)$ for every $(x,y,0)\in \Pi(\alpha)$ and $t\in [-\epsilon,\epsilon]$. We may assume that $\phi^t_X(\mathcal{D}_\alpha)$ is disjoint from $P\mathcal{L}_\gamma$ for every $t \in [-\epsilon, \epsilon]$, and $F: [-\epsilon,\epsilon] \times \mathcal{D}_\alpha \to PT_1 \mathbb{D}$, defined by $F(t,p) = \phi^t_X(p)$, is an embedding onto its image.

Notice that $[-\epsilon,\epsilon] \times \mathcal{D}_\alpha$ is a closed $3$-dimensional ball with piecewise smooth boundary.  Let $A:= \partial \D \times [\epsilon,\pi-\epsilon]$, and let $\mathcal{S}:= A\cup \mathcal{D}^{\epsilon}_\alpha \cup \mathcal{D}^{-\epsilon}_\alpha,$
where $\mathcal{D}^{\pm \epsilon}_\alpha = \phi^{\pm \epsilon}_X(\mathcal{D}_\alpha)$. Notice that $\mathcal{S}$ is a piecewise smooth two-dimensional sphere.

We claim that the closure $B$ of $PT_1 \mathbb{D} \setminus F([-\epsilon,\epsilon] \times \mathcal{D}_\alpha)$ is a closed $3$-dimensional ball with piecewise smooth boundary. This can be proved by embedding the solid torus $PT_1 \mathbb{D}$ into $S^3$ and applying Alexander's theorem \cite[Theorem 1.1]{Hatcher-3folds} to $\mathcal S$ after rounding its corners. One of the $3$-dimensional balls bounded by $\mathcal{S}$ in $S^3$ is $B$. 

Since $B$ is simply connected, $\Pi^{-1}(B)$ consists of two disjoint closed balls $B_1$ and $B_2$, each mapped homeomorphically onto $B$.

As $P\mathcal L_\gamma\subset B$, each ball contains one component of $\mathcal L_\gamma$.

Up to renaming $B_i$, we can assume that $B_1$ contains $\gamma^-$ and $B_2$ contains $\gamma^+$. Using the notation in section \ref{section:examples}, let $B_1^j$ be the lift of $B_1$ to $\D \times \mathbb{R}$ containing $\gamma^-_j$, and  $B_2^j$ be the lift of $B_2$ to $\D \times \mathbb{R}$ containing $\gamma^+_j$. Clearly
$B_1^0 \cap B_1^j = \emptyset$ for every $j\neq 0$ and
$B_1^0 \cap B_2^j = \emptyset$ for every $j\in \Z$. 
Hence $\gamma^-_0$ lies in a ball disjoint from every $\gamma^-_j$ with $j\ne0$ and every $\gamma^+_j$ with $j\in\mathbb Z$. By Lemma \ref{lem:formulaslinking}, all the corresponding linking numbers $\mathrm{lk}^-_j(\gamma)$ and $\mathrm{lk}^+_j(\gamma)$ vanish.

This gives $\mathrm{sl}_+(\gamma)=\mathrm{sl}_-(\gamma)=0$, contradicting the proof of Theorem \ref{teom1}. Thus the meridian is noncontractible. By Theorem \ref{lemma:finiteorder} and the remark following it, the same holds for all its nonzero powers. Every other nontrivial boundary class is already nontrivial in the solid torus.

For the projectivized complement, the square of any element of the kernel lifts to the boundary of the double cover and is nullhomotopic in the covering complement. By the injectivity just proved, this lift is trivial in the boundary torus. The original element is therefore trivial since the boundary group is torsion free.
\end{proof}

\begin{lem} \label{lemma:nofillinggamma}
Let $\gamma\subset \dot {\mathrm{D}}:={\mathrm{D}}\setminus \partial \mathrm{D}$ be a flat knot with ${\rm rot}(\gamma)=0$, where $\mathrm{D}\hookrightarrow \mathbb{T}^2$ is a closed embedded disk. 
Then every disk in $T_1 \mathbb{T}^{2}$ that fills a cover of $\gamma^{\pm}$ has an interior intersection point with $\mathcal{L}_{\gamma}$.
\end{lem}

\begin{proof} It suffices to prove the lemma for  $\gamma^+$. Arguing by contradiction, we assume that there exist $k>0$ and a disk $\mathcal{D}\subset T_1\mathbb{T}^2$ such that $\mathcal{D}$ fills $(\gamma^+)^k$ and has no interior intersection point with $\mathcal{L}_\gamma$.  We denote by $\mathfrak{f}: \mathbb{D} \to T_1 \mathbb{T}^{2}$ a continuous map whose image is $\mathcal{D}$, satisfying the assumptions of Definition \ref{def:filling}. Projecting $\mathcal{D}$ to $PT_1 \mathbb{T}^{2}$, we obtain a disk $\mathcal{D}'$ which fills $(P\mathcal{L}_{\gamma})^k$ and has no interior intersection point with $P\mathcal{L}_{\gamma}$. We shall prove the existence of a disk $\mathcal{D}''\subset PT_1\dot{\mathrm{D}}$ that fills $(P\mathcal{L}_\gamma)^k$ and has no interior intersection point with $P\mathcal{L}_\gamma,$ contradicting Corollary \ref{corteom1}.

Let $\D_r\subset\mathbb C$ be the closed disk of radius $r$ centered at the origin. Choose $0<\epsilon<1$ so that the closed collar $E=\{z:1-\epsilon\leq |z|\leq 1\}$ satisfies $\mathfrak f(E)\subset T_1\dot{\mathrm D}$. The loop $\mathcal K=(\Pi\circ\mathfrak f)|_{\partial\D_{1-\epsilon}}$ lies in $PT_1\dot{\mathrm D}\setminus P\mathcal L_\gamma$ and extends to the map $\mathfrak r=(\Pi\circ\mathfrak f)|_{\D_{1-\epsilon}}$ into $PT_1\mathbb T^2\setminus P\mathcal L_\gamma$.

Let $\mathfrak{T}:= \partial(PT_1 \mathrm{D} )$. We denote by $\alpha$ a meridian of $\mathfrak{T}$, that is, $\alpha$ is embedded and non-contractible in $\mathfrak{T}$, but contractible in $PT_1 \mathrm{D}$. 
The kernel of $\pi_1(\mathfrak T)\to\pi_1(PT_1\mathbb T^2)$ is generated by $\alpha$. Indeed, the map factors through $\pi_1(PT_1\mathrm D)$, and the fiber generates an infinite cyclic subgroup of $\pi_1(PT_1\mathbb T^2)$.

After a small perturbation of $\mathfrak{r}$ in the interior of $\D_{1 -\epsilon}$ we can assume that $\mathfrak{r}$ is transverse to $\mathfrak{T}$ and still disjoint from $P\mathcal{L}_{\gamma}$. Hence, $\mathfrak{r}^{-1}(\mathfrak{T})$ is a closed one-dimensional manifold embedded in $\D_{1-\epsilon} \setminus \partial \D_{1-\epsilon}$, i.e. $\mathfrak{r}^{-1}(\mathfrak{T})$ is the union of finitely many embedded circles contained in the interior of $\D_{1-\epsilon}$. Assume that $\mathfrak{r}^{-1}(\mathfrak{T})\neq \emptyset,$ and let $\mathbf{C}_1,...,\mathbf{C}_{p_\mathfrak{r}}\subset \D_{1-\epsilon}$ be the circles that form $\mathfrak{r}^{-1}(\mathfrak{T})$. Clearly, $\mathfrak{r}|_{\mathbf{C}_i}$ is contractible in $P T_1 \mathbb{T}^2$ for every $i$. It follows that $\mathfrak{r}|_{\mathbf{C}_i}$ is freely homotopic in $\mathfrak T$ to $\alpha^m$ for some $m\in\mathbb Z$. For each $\mathbf{C}_i$, we let $\mathbf{B}_i$ be the component of $\mathbb{D}_{1-\epsilon}\setminus \mathbf{C}_i$ that is diffeomorphic to an open disk. Notice that some $\mathbf{C}_j$ may be contained in $\mathbf{B}_i$.

First, assume that $\mathfrak{r}|_{\mathbf{C}_i}$ is contractible in $\mathfrak{T}$. Let $\mathbf{C}_{j_i(1)},..., \mathbf{C}_{j_i(r_i)}\subset \D_{1-\epsilon} \setminus \partial \D_{1-\epsilon}$ be the embedded circles in $\mathfrak{r}^{-1}(\mathfrak{T})$  which are contained in $\mathbf{B}_i$. We claim that there exists a smooth map $\check{\mathfrak{r}} : \D_{1 -\epsilon} \to P T_1 \mathbb{T}^2 \setminus P\mathcal{L}_{\gamma}$ transverse to $\mathfrak{T}$, coinciding  with $\mathfrak{r}$ outside a small neighbourhood of the closure of $\mathbf{B}_i$, and so that $
\check{\mathfrak r}^{-1}(\mathfrak T)=\mathfrak r^{-1}(\mathfrak T)\setminus\bigl(\mathbf C_i\cup\bigcup_{l=1}^{r_i}\mathbf C_{j_i(l)}\bigr).
$
In particular, $\check{\mathfrak r}$ still extends $\mathcal K$ in $PT_1\mathbb T^2\setminus P\mathcal L_\gamma$.

To prove the claim, take a small tubular neighbourhood $\mathcal U\simeq[-1,1]\times\mathfrak T$ of $\mathfrak T$ in $PT_1\mathbb T^2\setminus P\mathcal L_\gamma$, disjoint from $\mathcal K$, such that $\mathfrak r$ is transverse to each $\{a\}\times\mathfrak T$ for $a\in[-1,1]$.
Hence $\mathfrak{r}^{-1}((-1,1)\times \mathfrak{T})$ is the union of disjoint open annuli $\mathbf{A}_1,\ldots  \mathbf{A}_{p_{\mathfrak{r}}}\subset \D_{1-\epsilon} \setminus \partial \D_{1-\epsilon}$ satisfying $\mathbf{C}_k \subset \mathbf{A}_k$ for every $1 \leq k \leq p_{\mathfrak{r}}$.

Let $\mathbf{C}_i(a)= \mathfrak{r}^{-1}(\{a\}\times \mathfrak{T}) \cap \mathbf{A}_i$. With this notation, $\mathbf{C}_i(0)=\mathbf{C}_i$. The embedded circles $(\mathbf{C}_i(a))_{a \in (-1,1)},$ foliate  $\mathbf{A}_i$.
Let $U_i^{\rm out}$ be the component of $\mathbf A_i\setminus\mathbf C_i$ outside $\mathbf B_i$. Choose $a_{\rm out}\in(-1,1)\setminus\{0\}$ with $\mathbf C_i(a_{\rm out})\subset U_i^{\rm out}$. This circle bounds a closed disk $\mathbf B_i^{\rm out}$ containing $\overline{\mathbf B_i}$ in its interior.

Since $\mathfrak{r}|_{\mathbf{C}_i}$ is contractible in $\mathfrak{T}$, the circle $\mathfrak{r}|_{\mathbf{C}_i(a_{\rm out})}$ is contractible in $\{a_{\rm out}\}\times \mathfrak{T}$. Therefore there exists a smooth map $\mathfrak{r}':\mathbf{B}^{\rm out}_i \to \{a_{\rm out}\}\times \mathfrak{T}$ such that $\mathfrak{r}'|_{\mathbf{C}_i(a_{\rm out})}= \mathfrak{r}|_{\mathbf{C}_i(a_{\rm out})}$. We define $\check{\mathfrak{r}}:\D_{1-\epsilon} \to PT_1\mathbb{T}^2$ to be the map that coincides with ${\mathfrak{r}}$ on $\D_{1-\epsilon}\setminus \mathbf{B}^{\rm out}_i$,
and coincides with ${\mathfrak{r}}'$ on $\mathbf{B}^{\rm out}_i$.

This continuous map is smooth away from $\mathbf C_i(a_{\rm out})$. We smooth it near this circle, keeping the image of that neighbourhood disjoint from $\mathfrak T$ and $P\mathcal L_\gamma$. The map agrees with $\mathfrak r$ near the remaining preimage circles and on the boundary, so it is transverse to $\mathfrak T$ and still extends $\mathcal K$. This proves the claim.

Applying the claim finitely many times gives an extension $\widehat{\mathfrak r}:\D_{1-\epsilon}\to PT_1\mathbb T^2\setminus P\mathcal L_\gamma$ of $\mathcal K$ transverse to $\mathfrak T$. Relabel the remaining circles and their disks so that $\widehat{\mathfrak r}^{-1}(\mathfrak T)=\bigcup_{i=1}^{p_\mathfrak r}\mathbf C_i$. For each $i$ the restriction to $\mathbf C_i$ is freely homotopic in $\mathfrak T$ to a nonzero power of $\alpha$.

Suppose that $p_{\mathfrak r}\geq1$. Choose an innermost circle $\mathbf C_{i_0}$, so that $\widehat{\mathfrak r}(\mathbf B_{i_0})$ misses $\mathfrak T$. Let $\alpha^l$, $l\ne0$, represent the free homotopy class of $\widehat{\mathfrak r}|_{\mathbf C_{i_0}}$ in $\mathfrak T$. There are two possibilities.

If $\widehat{\mathfrak{r}}(\mathbf{B}_{i_0}) \subset P T_1 \mathrm{D} \setminus P \mathcal{L}_\gamma$, then 
$\widehat{\mathfrak r}|_{\mathbf C_{i_0}}$ is contractible there. This contradicts the projectivized assertion of Lemma \ref{lemma:injunknotted}.

If $\widehat{\mathfrak{r}}(\mathbf{B}_{i_0}) \subset PT_1 \mathbb{T}^2 \setminus P T_1 \mathrm{D}$,
then $\widehat{\mathfrak r}|_{\mathbf C_{i_0}}$ is contractible in $PT_1(\mathbb T^2\setminus\dot{\mathrm D})$. Projecting to the punctured torus would make the $l$-th power of its boundary loop contractible. This is impossible since the boundary represents a nontrivial commutator in the free group of rank two.
 
Thus $\widehat{\mathfrak r}^{-1}(\mathfrak T)=\emptyset$. Since $\mathcal K$ lies over $\dot{\mathrm D}$, so does the entire image of $\widehat{\mathfrak r}$. Glue $\widehat{\mathfrak r}$ to $(\Pi\circ\mathfrak f)|_E$ along their common boundary loop and smooth near the seam in $PT_1\dot{\mathrm D}\setminus P\mathcal L_\gamma$. This preserves the original collar near $\partial\D$ and gives a disk filling $(P\mathcal L_\gamma)^k$ in $PT_1\dot{\mathrm D}$ with interior disjoint from $P\mathcal L_\gamma$. Since $\mathrm{rot}(\gamma)=0$, the projected knot is contractible in $PT_1\mathrm D$, contradicting Corollary \ref{corteom1}.
\end{proof}

The following lemma is the version of Lemma \ref{lemma:nofillinggamma} for the two-sphere. We prove it below, after Theorem \ref{intersection}.

\begin{lem}\label{lemma:nofillinGamma}
Let $\Gamma\subset S^2$ be a flat link satisfying the assumptions of Theorem \ref{theorem:sphere}.
Then every disk in $T_1 S^2$ that fills a cover of any component of $\mathcal{L}_{\Gamma}$ has an interior intersection point with $\mathcal{L}_{\Gamma}$.
\end{lem}

\begin{thm}\label{fund} Let $\gamma\subset \mathrm{D} \setminus \partial \mathrm{D}$ be a flat knot, where $\mathrm{D} \hookrightarrow \mathbb{T}^2$ is an embedded closed disk. Then the map 
$\iota_*:\pi_{1}(T_{1}(\mathbb{T}^{2}\setminus \dot{\mathrm{D}})) \to \pi_{1}(T_{1}\mathbb{T}^{2}\setminus \mathcal {L}_{\gamma})
$ induced by the inclusion $\iota: T_1(\mathbb{T}^2 \setminus \dot{\mathrm{D}}) \hookrightarrow T_1\mathbb{T}^2 \setminus \mathcal{L}_\gamma$ is injective.
\end{thm}

\begin{proof}
Let $\mathfrak T=\partial(T_1\mathrm D)=\partial(T_1(\mathbb T^2\setminus\dot{\mathrm D}))$. Using collars of $\mathfrak T$, we obtain the van Kampen pushout diagram
 $$ 
 \begin{tikzcd}
\pi_{1}(\mathfrak{T})\arrow{r}{i_{1}} \arrow[swap]{d}{i_{2}} & \pi_{1}(T_1 \mathrm{D}\setminus \mathcal{L}_{\gamma}) \arrow{d}{i_{3}} \\%
\pi_{1}(T_1(\mathbb{T}^{2}\setminus \dot{\mathrm{D}})) \arrow{r}{\iota_*}& \pi_{1}(T_{1}\mathbb{T}^{2}\setminus \mathcal {L}_{\gamma})
\end{tikzcd}
$$
Lemmas \ref{lemma:injrot} and \ref{lemma:injunknotted} imply that $i_1$ is injective. The map $i_2$ is injective since the exterior circle bundle is trivial and the boundary of the punctured torus has infinite order in its fundamental group. The normal form theorem for amalgamated products \cite[Theorem~4.3]{MKS-comb} now gives the injectivity of $\iota_*$.
\end{proof}

\begin{cor}\label{cor:fund-conjugacy}
Under the assumptions of Theorem \ref{fund}, let $P:=\mathbb{T}^2\setminus \dot{\mathrm{D}}$. Let $\alpha$ and $\beta$ be closed curves in $T_1P$, and assume that the projection of $\alpha$ to $P$ is not freely homotopic in $P$ to any loop contained in $\partial P$ (including a constant loop). Then the following assertions hold:
\begin{itemize}
    \item[(i)] If $\alpha$ and $\beta$ are freely homotopic in $T_1\mathbb{T}^2\setminus\mathcal{L}_\gamma$, then they are freely homotopic in $T_1P$.
    \item[(ii)] $\alpha$ is not freely homotopic in $T_1\mathbb{T}^2\setminus\mathcal{L}_\gamma$ to a loop contained in $T_1\mathrm{D}\setminus\mathcal{L}_\gamma$.
\end{itemize}
\end{cor}
\begin{proof}
Let $\mathfrak{T}:=\partial(T_1\mathrm{D})=\partial(T_1P)$. We first observe that the maps $\pi_1(\mathfrak{T})\to\pi_1(T_1\mathrm{D}\setminus\mathcal{L}_\gamma)$ and $\pi_1(\mathfrak{T})\to\pi_1(T_1P)$ induced by the inclusions are injective. For the first map this is the content of Lemmas \ref{lemma:injrot} and \ref{lemma:injunknotted}. For the second map, this follows from the facts that $T_1P$ is a trivial circle bundle over $P$ and that $\partial P$ has infinite order in $\pi_1(P)$, see the proof of Theorem \ref{fund}.

Let $\beta$ be a closed curve contained either in $T_1P$ or in $T_1\mathrm{D}\setminus\mathcal{L}_\gamma$, and assume that $\alpha$ and $\beta$ are freely homotopic in $T_1\mathbb{T}^2\setminus\mathcal{L}_\gamma$. We shall prove that $\beta$ is not contained in $T_1\mathrm{D}\setminus\mathcal{L}_\gamma$ and that $\alpha$ and $\beta$ are freely homotopic in $T_1P$. This proves both assertions of the corollary. Pushing $\alpha$ and $\beta$ slightly off $\mathfrak{T}$, we may assume that $\alpha$ is contained in $T_1(\mathbb{T}^2\setminus\mathrm{D})$ and that $\beta$ is contained either in $T_1(\mathbb{T}^2\setminus\mathrm{D})$ or in $T_1\dot{\mathrm{D}}\setminus\mathcal{L}_\gamma$.

We fix a homotopy $H:[0,1]\times S^1\to T_1\mathbb{T}^2\setminus\mathcal{L}_\gamma$ such that $H(0,t)=\alpha(t)$ and $H(1,t)=\beta(t)$. We can assume that $H$ is smooth and, by the transversality theorem, that it is transverse to $\mathfrak{T}$. The set $H^{-1}(\mathfrak{T})$ is disjoint from $\{0\}\times S^1$ and $\{1\}\times S^1$, and thus $H^{-1}(\mathfrak{T})$ is a closed $1$-dimensional manifold $\mathcal{C}$ embedded in the interior of $[0,1]\times S^1$. The manifold $\mathcal{C}$ is the union of a finite number of embedded circles. The circles in $\mathcal{C}$ can be either contractible in $[0,1]\times S^1$ or essential in $[0,1]\times S^1$. We write $\mathcal{C}=\mathcal{C}_{\rm cont}\cup\mathcal{C}_{\rm ess}$, where $\mathcal{C}_{\rm cont}$ is the set of contractible circles in $\mathcal{C}$ and $\mathcal{C}_{\rm ess}$ is the set of essential circles in $\mathcal{C}$.

\textit{Step 1: we remove the circles in $\mathcal{C}_{\rm cont}$.} Assume that $\mathcal{C}_{\rm cont}\neq\emptyset$, and let $\mathbf{C}\in\mathcal{C}_{\rm cont}$ be an innermost circle, that is, the closed disk $\mathbf{B}\subset(0,1)\times S^1$ bounded by $\mathbf{C}$ contains no other circle of $\mathcal{C}$. Then $H(\mathbf{B}\setminus\mathbf{C})$ is connected and disjoint from $\mathfrak{T}$. Hence $H(\mathbf{B})$ is contained either in $T_1\mathrm{D}\setminus\mathcal{L}_\gamma$ or in $T_1P$, and the loop $H|_{\mathbf{C}}\subset\mathfrak{T}$ is contractible in $T_1\mathrm{D}\setminus\mathcal{L}_\gamma$ or in $T_1P$, respectively. By the injectivity of the maps $\pi_1(\mathfrak{T})\to\pi_1(T_1\mathrm{D}\setminus\mathcal{L}_\gamma)$ and $\pi_1(\mathfrak{T})\to\pi_1(T_1P)$, the loop $H|_{\mathbf{C}}$ is contractible in $\mathfrak{T}$. We can now argue exactly as in the proof of the claim in the proof of Lemma \ref{lemma:nofillinggamma}: we replace $H$ on a closed disk slightly larger than $\mathbf{B}$ by a map into a parallel copy of $\mathfrak{T}$ contained in a small tubular neighbourhood of $\mathfrak{T}$ in $T_1\mathbb{T}^2\setminus\mathcal{L}_\gamma$, and smooth the resulting map. We obtain a smooth homotopy between $\alpha$ and $\beta$ in $T_1\mathbb{T}^2\setminus\mathcal{L}_\gamma$ which is transverse to $\mathfrak{T}$ and such that the preimage of $\mathfrak{T}$ is $\mathcal{C}\setminus\mathbf{C}$. Applying this procedure finitely many times, we obtain a homotopy $\widehat{H}:[0,1]\times S^1\to T_1\mathbb{T}^2\setminus\mathcal{L}_\gamma$ such that
\begin{itemize}
    \item $\widehat{H}(0,t)=\alpha(t)$ and $\widehat{H}(1,t)=\beta(t)$,
    \item $\widehat{H}$ is transverse to $\mathfrak{T}$,
    \item $\widehat{H}^{-1}(\mathfrak{T})=\mathcal{C}_{\rm ess}$.
\end{itemize}

\textit{Step 2: $\mathcal{C}_{\rm ess}=\emptyset$.} Arguing by contradiction, we assume that $\mathcal{C}_{\rm ess}\neq\emptyset$. Let $\mathfrak{S}$ be the connected component of $[0,1]\times S^1\setminus\mathcal{C}_{\rm ess}$ that contains $\{0\}\times S^1$. Since all circles in $\mathcal{C}_{\rm ess}$ are essential, the closure $\overline{\mathfrak{S}}$ of $\mathfrak{S}$ is a closed cylinder whose boundary consists of $\{0\}\times S^1$ and a circle $\mathbf{C}_0\in\mathcal{C}_{\rm ess}$. The set $\widehat{H}(\mathfrak{S})$ is connected, disjoint from $\mathfrak{T}$, and contains the curve $\alpha$, which lies in the connected component $T_1(\mathbb{T}^2\setminus\mathrm{D})$ of $T_1\mathbb{T}^2\setminus\mathfrak{T}$. Hence $\widehat{H}(\overline{\mathfrak{S}})\subset T_1P$. It follows that the restriction $\widehat{H}|_{\overline{\mathfrak{S}}}$ is a homotopy in $T_1P$ between $\alpha$ and the loop $\widehat{H}|_{\mathbf{C}_0}$, which is contained in $\mathfrak{T}=\partial(T_1P)$. Projecting this homotopy to $P$, we conclude that the projection of $\alpha$ is freely homotopic in $P$ to a loop contained in $\partial P$, contradicting our assumption on $\alpha$. Hence $\mathcal{C}_{\rm ess}=\emptyset$.

We have shown that $\widehat{H}^{-1}(\mathfrak{T})=\emptyset$. Thus $\widehat{H}([0,1]\times S^1)$ is connected, disjoint from $\mathfrak{T}$, and contains $\alpha$, and it follows that $\widehat{H}([0,1]\times S^1)\subset T_1(\mathbb{T}^2\setminus\mathrm{D})$. In particular, $\beta=\widehat{H}(1,\cdot)$ is not contained in $T_1\dot{\mathrm{D}}\setminus\mathcal{L}_\gamma$, and $\widehat{H}$ is a free homotopy between $\alpha$ and $\beta$ in $T_1P$.

We remark that the argument above only uses that the inclusion of the torus $\mathfrak{T}$ into each of the two pieces $T_1P$ and $T_1\mathrm{D}\setminus\mathcal{L}_\gamma$ induces an injective map on fundamental groups. It therefore applies verbatim if $\mathcal{L}_\gamma$ is replaced by one of its components, provided that the inclusion of $\mathfrak{T}$ into the complement of this component in $T_1\mathrm{D}$ is $\pi_1$-injective. This will be used in the proof of Proposition \ref{clas2}.
\end{proof}

The version of Theorem \ref{fund} for $S^2$ is as follows. The disks in its statement exist: choose disjoint regular neighborhoods of the three graphs, and for each graph fill the complementary regions not containing the other two graphs. The resulting disks (with smoothed boundaries chosen disjoint from the curves) are disjoint by the nonseparation assumption.

\begin{thm}\label{intersection}
Let $\gamma_1, \gamma_{2}, \gamma_3\subset S^2$ be mutually disjoint flat knots as in Theorem \ref{theorem:sphere}, and let  $\mathrm{D}_1,\mathrm{D}_2,\mathrm{D}_3\subset S^2$ be mutually disjoint embedded closed disks containing $\gamma_1,\gamma_2,\gamma_3$ in their interiors, respectively. Let $\dot{\mathrm{D}}_j:=\mathrm{D}_j \setminus \partial \mathrm{D}_j, \forall j.$
Then the map $\iota_*:\pi_{1}(T_{1}(S^{2}\setminus \cup_{j=1}^{3}\dot{\mathrm{D}}_j)) \to \pi_{1}(T_1S^{2}\setminus \cup_{i=1}^{3}\mathcal{L}_{\gamma_{i}})$ induced by the inclusion $\iota:T_{1}(S^{2}\setminus \cup_{j=1}^{3}\dot{\mathrm{D}}_j) \hookrightarrow T_1S^{2}\setminus \cup_{i=1}^{3}\mathcal{L}_{\gamma_{i}}$ is injective. 
\end{thm}

\begin{proof}[Proof of Theorem \ref{intersection}]
Let $P=S^2\setminus\bigcup_j\operatorname{int} \mathrm{D}_j$. Van Kampen gives the group of the complement as the iterated amalgam of $A=\pi_1(T_1P)$ and $B_j=\pi_1(T_1\mathrm{D}_j\setminus\mathcal L_{\gamma_j})$ along $C_j=\pi_1(\partial(T_1\mathrm{D}_j))$. The maps from $C_j$ to $B_j$ are injective by Lemmas \ref{lemma:injrot} and \ref{lemma:injunknotted}. The maps to $A$ are injective since $T_1P$ is a trivial circle bundle over the pair of pants and its boundary circles have infinite order in $\pi_1(P)$. The normal form theorem for amalgamated products proves the result and also the injectivity of each $B_j$.
\end{proof}

\begin{cor}\label{cor:intersection-conjugacy}
Under the assumptions of Theorem \ref{intersection}, let $P:=S^2\setminus\cup_{j=1}^3\dot{\mathrm{D}}_j$ and $\mathcal{L}_\Gamma:=\cup_{i=1}^3\mathcal{L}_{\gamma_i}$. Let $\alpha$ and $\beta$ be closed curves in $T_1P$, and assume that the projection of $\alpha$ to $P$ is not freely homotopic in $P$ to any loop contained in $\partial P$ (including a constant loop). Then the following assertions hold:
\begin{itemize}
    \item[(i)] If $\alpha$ and $\beta$ are freely homotopic in $T_1S^2\setminus\mathcal{L}_\Gamma$, then they are freely homotopic in $T_1P$.
    \item[(ii)] For every $j\in\{1,2,3\}$, $\alpha$ is not freely homotopic in $T_1S^2\setminus\mathcal{L}_\Gamma$ to a loop contained in $T_1\mathrm{D}_j\setminus\mathcal{L}_{\gamma_j}$.
\end{itemize}
\end{cor}
\begin{proof}
The proof is identical to the proof of Corollary \ref{cor:fund-conjugacy}, with the torus $\mathfrak{T}$ replaced by the union of the three tori $\mathfrak{T}_j:=\partial(T_1\mathrm{D}_j)$, $j=1,2,3$. For each $j$, the maps $\pi_1(\mathfrak{T}_j)\to\pi_1(T_1\mathrm{D}_j\setminus\mathcal{L}_{\gamma_j})$ and $\pi_1(\mathfrak{T}_j)\to\pi_1(T_1P)$ induced by the inclusions are injective. The first map is injective by Lemmas \ref{lemma:injrot} and \ref{lemma:injunknotted}, and the second one is injective since $T_1P$ is a trivial circle bundle over the pair of pants $P$ and each boundary circle of $P$ has infinite order in $\pi_1(P)$.

Let $H$ be a homotopy in $T_1S^2\setminus\mathcal{L}_\Gamma$ between $\alpha$ and $\beta$ which is transverse to $\cup_j\mathfrak{T}_j$, and let $\mathcal{C}=\mathcal{C}_{\rm cont}\cup\mathcal{C}_{\rm ess}$ be the preimage of $\cup_j\mathfrak{T}_j$ under $H$. If $\mathbf{C}\in\mathcal{C}_{\rm cont}$ is an innermost circle, then $H(\mathbf{C})$ is contained in one of the tori $\mathfrak{T}_j$, and the disk bounded by $\mathbf{C}$ is mapped into $T_1P$ or into $T_1\mathrm{D}_j\setminus\mathcal{L}_{\gamma_j}$. Hence $H|_{\mathbf{C}}$ is contractible in $\mathfrak{T}_j$, and $\mathbf{C}$ can be removed as in Step 1 of the proof of Corollary \ref{cor:fund-conjugacy}. If $\mathcal{C}_{\rm ess}\neq\emptyset$, the essential circle $\mathbf{C}_0$ closest to $\{0\}\times S^1$ is mapped into one of the tori $\mathfrak{T}_j$, and as in Step 2 we obtain a free homotopy in $P$ between the projection of $\alpha$ and a loop contained in $\partial P$, a contradiction. The rest of the argument is unchanged.
\end{proof}

\begin{proof}[Proof of Lemma \ref{lemma:nofillinGamma}]
Let $\gamma_1,\gamma_2,\gamma_3$ be the components of $\Gamma$, choose disks $\mathrm{D}_1,\mathrm{D}_2,\mathrm{D}_3$ as in Theorem \ref{intersection}, and let $P:=S^2\setminus\cup_{i=1}^3\dot{\mathrm{D}}_i$. Fix $j\in\{1,2,3\}$. We first observe that the map
$$
\pi_1(T_1\mathrm{D}_j\setminus\mathcal{L}_{\gamma_j})\to\pi_1(T_1S^2\setminus\mathcal{L}_\Gamma)
$$
induced by the inclusion is injective. Indeed, as in the proof of Theorem \ref{intersection}, the group $\pi_1(T_1S^2\setminus\mathcal{L}_\Gamma)$ is the iterated amalgamated product of $\pi_1(T_1P)$ and the groups $\pi_1(T_1\mathrm{D}_i\setminus\mathcal{L}_{\gamma_i})$, $i=1,2,3$, along the groups $\pi_1(\partial(T_1\mathrm{D}_i))$, and all the maps from $\pi_1(\partial(T_1\mathrm{D}_i))$ to the two adjacent factors are injective. By the normal form theorem \cite[Theorem~4.3]{MKS-comb}, each factor of an amalgamated product along injective maps injects into the amalgamated product, which gives the claim.

Now, arguing by contradiction, assume that there exist $k>0$ and a filling disk $\mathfrak{f}:\D\to T_1S^2$ for a cover $(\gamma_j^{\pm})^k$ of a component of $\mathcal{L}_{\gamma_j}$, such that $\mathfrak{f}(z)\notin\mathcal{L}_\Gamma$ for every $z\in\D\setminus\partial\D$. Choose $0<\epsilon<1$ such that the collar $E=\{z:1-\epsilon\leq|z|\leq1\}$ satisfies $\mathfrak{f}(E)\subset T_1\dot{\mathrm{D}}_j$. The loop $\mathcal{K}:=\mathfrak{f}|_{\partial\D_{1-\epsilon}}$ lies in $T_1\dot{\mathrm{D}}_j\setminus\mathcal{L}_{\gamma_j}$ and is contractible in $T_1S^2\setminus\mathcal{L}_\Gamma$, since $\mathfrak{f}|_{\D_{1-\epsilon}}$ is a contraction. By the injectivity just proved, $\mathcal{K}$ is contractible in $T_1\mathrm{D}_j\setminus\mathcal{L}_{\gamma_j}$, and hence, pushing along a collar of $\partial(T_1\mathrm{D}_j)$, in $T_1\dot{\mathrm{D}}_j\setminus\mathcal{L}_{\gamma_j}$. Gluing such a contraction to $\mathfrak{f}|_E$ along $\mathcal{K}$ and smoothing near the seam, keeping $\mathfrak{f}$ unchanged near $\partial\D$, we obtain a filling disk for $(\gamma_j^{\pm})^k$ in $T_1\mathrm{D}_j$ without interior intersection points with $\mathcal{L}_{\gamma_j}$. In particular, $(\gamma_j^{\pm})^k$ is contractible in $T_1\mathrm{D}_j$, and since $\pi_1(T_1\mathrm{D}_j)\cong\mathbb{Z}$ has no nontrivial elements of finite order, so is $\gamma_j^{\pm}$. Hence the first alternative of Theorem \ref{teom1} does not hold for $\gamma_j$, and the second one is contradicted by the filling disk just constructed.
\end{proof}

Let $\alpha:S^1\to\Sigma$ be a closed geodesic on a Riemannian surface $(\Sigma,g)$ with a continuous unit normal $N$ along $\alpha$. The Birkhoff annulus $A_\alpha$ is the compact immersed annulus in $T_1\Sigma$ obtained by taking, at each parameter value $t$, the semicircle of unit vectors $v$ at $\alpha(t)$ with $g(v,N(t))\geq0$.
Its boundary maps onto $\mathcal L_\alpha=\alpha^+\cup\alpha^-$.
Replacing $N$ by $-N$ gives the opposite Birkhoff annulus $A'_\alpha$. The images of the immersed annuli may overlap at a self-intersection of $\alpha$.

\begin{thm}\label{inter}
Let $\gamma\subset \Sigma$ be a prime closed geodesic on the closed orientable Riemannian surface $(\Sigma,g)$.
Let $\beta$ be a closed geodesic meeting $\gamma$ and not a cover of $\gamma$ in either orientation. Then both $\beta^+$ and $\beta^-$ are noncontractible in $T_1\Sigma\setminus\mathcal L_\gamma$.
If $\sigma$ is any closed geodesic disjoint from $\gamma$, neither lift of $\beta$ is freely homotopic in this complement to either lift of $\sigma$.
\end{thm}

\begin{proof}
Let $A^1_\gamma,A^2_\gamma$ be the Birkhoff annuli of $\gamma$. Write $\dot A^l_\gamma$ for the immersion restricted to the interior of its domain, $l=1,2$.
For a loop $\tau$ in $T_1\Sigma\setminus\mathcal L_\gamma$, let $\mathrm I(\tau,\dot A^l_\gamma)$ be its algebraic intersection number with $\dot A^l_\gamma$, computed after a transverse perturbation and counting each preimage in the annulus separately. %
This number depends only on the free homotopy class of $\tau$ in the complement, since a homotopy there misses the image of the boundary of the annulus. The geodesic vector field is transverse to each interior sheet, as its projection is transverse to the corresponding branch of $\gamma$. Orient each annulus so that these intersections are positive.
Consequently all intersections of an oriented geodesic lift with either annulus are positive.

By uniqueness for the geodesic equation, every intersection of $\beta$ with $\gamma$ is transverse. At such an intersection $\beta^+$ meets one of the open semicircles and $\beta^-$ meets the other. After relabelling, $\mathrm I(\beta^+,\dot A^1_\gamma)>0$ and $\mathrm I(\beta^-,\dot A^2_\gamma)>0$. Since a contractible loop has zero intersection numbers, both lifts are noncontractible in $T_1\Sigma\setminus\mathcal L_\gamma$.

If $\sigma$ is disjoint from $\gamma$, both intersection numbers vanish for each of $\sigma^\pm$. The claimed obstruction to free homotopy follows.
\end{proof}

\section{Special contact forms}\label{sec_special_contact_forms}

In both constructions below we close punctures by rotationally symmetric caps.
We first record the property of such caps that we use.
\begin{lem}[Non-trapping caps]\label{lem:nontrapping}
Let $\mathrm B=\{0\le s\le s_1\}$ be a closed disk with polar coordinates
$(\uptheta,s)$ and a smooth metric $ds\otimes ds+\mathrm F(s)\,d\uptheta\otimes d\uptheta$,
where $\mathrm F'>0$ on $(0,s_1)$. Then no closed geodesic is contained in
$\{s<s_1\}$. If moreover $\mathrm F'(s_1)>0$, no closed geodesic is contained in $\mathrm B$.
\end{lem}

\begin{proof}
Let $\beta$ be a closed geodesic contained in $\mathrm B$ and let $s(t)=s(\beta(t))$.
At a maximum $s(t_0)$ we have $s(t_0)>0$, since $\beta$ is nonconstant, and
$\dot s(t_0)=0$, so the velocity is tangent to a parallel and
$\dot\uptheta(t_0)\neq0$. The geodesic equations of the metric give
$\ddot s=\tfrac12\mathrm F'(s)\dot\uptheta^{\,2}$, hence \linebreak
$\ddot s(t_0)=\tfrac12\mathrm F'(s(t_0))\dot\uptheta(t_0)^2$. This is positive under
either hypothesis, contradicting the maximum.
\end{proof}

Let $\gamma\subset\mathbb T^2$ be a flat knot contained in the interior of an embedded disk.

After a small perturbation of the flat knot, inducing a transverse isotopy of the lift, we may assume that all self-intersections are double points. The surface $\mathbb{T}^{2}\setminus\gamma$ has $k\geq 1$ complementary open disks $\widehat{\mathrm{D}}_1,\ldots,\widehat{\mathrm{D}}_k$ and one component homeomorphic to the interior of a torus with one boundary component. Choose $p_j\in\widehat{\mathrm{D}}_j$ and let $S=\mathbb{T}^2\setminus\{p_1,\ldots,p_k\}$. We endow $S$ with a complete finite area hyperbolic metric $g_0$, which in the case of a nonsimple flat knot is chosen as described below.

We first consider a nonsimple flat knot. In this case $k\geq2$. Let $G:=\operatorname{im}\gamma$, and let $D\subset\mathbb{T}^2$ be a closed regular neighbourhood of the union of $G$ and its bounded faces $\widehat{\mathrm{D}}_1,\ldots,\widehat{\mathrm{D}}_k$. Thus $D$ is a closed disk containing $G$ in its interior, and the closure of $D\setminus(G\cup\widehat{\mathrm{D}}_1\cup\ldots\cup\widehat{\mathrm{D}}_k)$ is an annulus. Let $D^*:=D\setminus\{p_1,\ldots,p_k\}$ and $Q:=\mathbb{T}^2\setminus\dot{D}$, where $\dot{D}:=D\setminus\partial D$; the surface $Q$ is a torus with one boundary component. The surface $D^*$ deformation retracts onto $G$, as is seen by taking a regular neighborhood of $G$ and retracting the complementary annuli. The group $\pi_1(D^*)$ is free of rank $k$, and $\partial D$ is freely homotopic in $D^*$ to the product of loops around the $k$ punctures, so it has infinite order in $\pi_1(D^*)$. It also has infinite order in $\pi_1(Q)$, which is free of rank two, since it represents the commutator of two free generators.

We choose the metric $g_0$ so that $\partial D$ is a closed geodesic of $g_0$. Such a metric is obtained by gluing along $\partial D$ complete finite area hyperbolic metrics on $D^*$ and on $Q$ for which the boundary curve is a closed geodesic of the same length; these metrics exist since both surfaces have negative Euler characteristic.

The following lemma is the two-dimensional version of Corollary \ref{cor:fund-conjugacy}.

\begin{lem*}[Cut and paste on surfaces]
Let $\Sigma$ be a connected oriented surface without boundary and let $\delta\subset\Sigma$ be a simple closed curve which separates $\Sigma$. Let $\Sigma_1$ and $\Sigma_2$ be the closures of the two connected components of $\Sigma\setminus\delta$, and assume that $\delta$ has infinite order in $\pi_1(\Sigma_1)$ and in $\pi_1(\Sigma_2)$. Then the following assertions hold:
\begin{itemize}
    \item[(i)] A closed curve in $\Sigma_1$ which is contractible in $\Sigma$ is contractible in $\Sigma_1$.
    \item[(ii)] Let $\alpha$ and $\beta$ be closed curves in $\Sigma_1$, and assume that $\alpha$ is not freely homotopic in $\Sigma_1$ to any loop contained in $\delta$ (including a constant loop). If $\alpha$ and $\beta$ are freely homotopic in $\Sigma$, then they are freely homotopic in $\Sigma_1$.
\end{itemize}
\end{lem*}

\begin{proof}
Every loop contained in $\delta$ is freely homotopic in $\delta$ to $\delta^j$ for some $j\in\mathbb{Z}$. By assumption, such a loop is contractible in $\Sigma_1$ or in $\Sigma_2$ only if $j=0$, that is, only if it is contractible in $\delta$. With this observation, the proof of (ii) is identical to the proof of Corollary \ref{cor:fund-conjugacy}-(i), with the torus $\mathfrak{T}$ replaced by the curve $\delta$, the manifold $T_1\mathbb{T}^2\setminus\mathcal{L}_\gamma$ replaced by $\Sigma$, and the pieces $T_1P$ and $T_1\mathrm{D}\setminus\mathcal{L}_\gamma$ replaced by $\Sigma_1$ and $\Sigma_2$, respectively. To prove (i), let $u:\mathbb{D}\to\Sigma$ be a contraction of a closed curve in $\Sigma_1$, which we may assume to be disjoint from $\delta$. We may also assume that $u$ is smooth and transverse to $\delta$. All the circles in $u^{-1}(\delta)$ are contractible in $\mathbb{D}$, and they can be removed one by one, starting with an innermost one, as in Step 1 of the proof of Corollary \ref{cor:fund-conjugacy}. The resulting contraction is disjoint from $\delta$, and thus its image is contained in $\Sigma_1$.
\end{proof}

We apply the lemma to $\Sigma=S$, $\delta=\partial D$, $\Sigma_1=D^*$ and $\Sigma_2=Q$. By (i), the map $\pi_1(D^*)\to\pi_1(S)$ induced by the inclusion is injective.
We regard $G$ as a graph whose vertices are the double points of $\gamma$.
Recall that every free homotopy class of loops in $G$ contains a cyclically reduced closed edge path, which is unique up to cyclic permutation. Since $\gamma$ traverses each edge of $G$ exactly once, its cyclic edge path is cyclically reduced and is not a cyclic permutation of a power $u^m$, $m\geq 2$, of a shorter path. Hence the class of $\gamma$ in $\pi_1(D^*)\cong\pi_1(G)$ is nontrivial and not a proper power. Moreover, at each double point $\gamma$ goes straight, whereas the boundary walk of a face of $G$ turns. The loops
around the punctures and the curve $\partial D$ are freely homotopic in $D^*$ to these boundary walks, which are cyclically reduced, as are their nonzero powers. Thus the cyclic edge path of $\gamma$, which never turns, cannot be a cyclic permutation of such a power.
In particular, $\gamma$ is not freely homotopic in $D^*$ to any loop contained in $\partial D$ (including a constant loop). By (ii), $\gamma$ is not freely homotopic in $S$ to a power of a loop around a puncture, nor to a power of $\partial D$. Hence $\gamma$ is nonperipheral in $S$.

Furthermore, $\gamma$ has the minimal number of self-intersections in its free homotopy class in $S$. Otherwise, by the criterion of Hass and Scott(Theorem 4.2 in \cite{HassScott1985}), $\gamma$
would have a singular monogon or bigon, that is, a loop contractible in $S$ formed either by one subarc of $\gamma$ joining a double point to itself, or by two subarcs of $\gamma$ joining the same two double points. Such a loop is a closed edge path in $G$ which does not backtrack: along each subarc it goes straight at every double point, and at the middle corner of a bigon it arrives along one branch of $\gamma$ and leaves along the other. A nonempty
closed edge path in $G$ without backtracking is nontrivial in
$\pi_1(G)\cong\pi_1(D^*)$, and hence, by the injectivity of
$\pi_1(D^*)\to\pi_1(S)$, not contractible in $S$.

Apply the curve shortening flow of $g_0$ to $\gamma$, and let $\gamma_t$ denote the solution of the curve shortening flow starting at $\gamma_0=\gamma$. Let $K\subset S$ be the compact core of $(S,g_0)$, i.e.\ the complement of disjoint open cusp neighbourhoods. A closed curve contained in a cusp neighbourhood is freely homotopic to a power of the loop around the puncture, so the evolving curves $\gamma_t$, which are nonperipheral, always meet $K$. Since their length is bounded by the initial length $L$, they stay in the compact $L/2$-neighbourhood of $K$, which
we may assume to contain $\partial D$. We may apply the compact-surface results of Grayson and Angenent by extending the metric to a closed surface outside a neighborhood of this subset, see \cite{grayson1989shortening,Angenent2005CurveSA}.

Since $\partial D$ is a closed geodesic, it is a stationary solution of the curve shortening flow. By the intersection principle, the evolving curves remain disjoint from $\partial D$, that is, they stay in $D^*$. Also by the intersection principle, a self-tangency would strictly decrease the number of crossings, contrary to minimality.
Thus the double points of the evolving curves persist and move continuously along the flow for as long as it exists. At each double point, the evolving curve splits into two loops based there. These loops remain noncontractible in $S$: they vary by homotopy, and
initially each is a nonempty reduced closed edge path in $G$, hence
nontrivial in $\pi_1(G)\cong\pi_1(D^*)\hookrightarrow\pi_1(S)$.
By \cite[Section~3.3]{Angenent2005CurveSA}, a singularity of the flow at a finite time can only occur if either the whole curve or one of these loops becomes contained in arbitrarily small disks, and hence is contractible in $S$. Since neither is contractible, the flow exists for all time. By \cite[Lemma~3.1]{Angenent2005CurveSA}, every sequence of times tending to infinity has a subsequence along which the curves converge, up to parametrization, to a geodesic. All such limits represent the original free homotopy class $[\gamma]$ in $S$, so uniqueness of the hyperbolic representative of $[\gamma]$ gives convergence to a single geodesic $\gamma_\infty$, which is contained in $D^*$. It is not contained in $\partial D$, since $\gamma$ is not freely homotopic in $S$ to a power of $\partial D$. Since $\gamma_\infty$ lies on one side of the geodesic $\partial D$, at a point of contact it would be tangent to $\partial D$ and hence coincide with it. Thus $\gamma_\infty$ is contained in $D^*\setminus\partial D$. Finally, we claim that $\gamma_\infty$ is simply covered. Otherwise, we would have $\gamma_\infty=\sigma^m$ for some closed geodesic $\sigma\subset D^*$ and some $m\geq2$. But then, $\gamma$ and $\sigma^m$ would be freely homotopic in $S$, and by assertion (ii) of the lemma above they would be freely homotopic in $D^*$. This contradicts the fact that the class of $\gamma$ in $\pi_1(D^*)$ is not a proper power. In particular, it follows that $\gamma_\infty$ has no self-tangencies.

Moreover, the disk faces retain their punctures throughout this deformation by the curve shortening flow, including at the limit. Indeed, up to a first multiple point of order at least three the graph varies by isotopy in $S$. Just before such a point, three of its branches would bound a small triangle in a disk avoiding all punctures. Even if other branches crossed that triangle, it would contain an unpunctured disk face, a contradiction. The limit $\gamma_\infty$ has no multiple points of order at least three
either: since $\gamma_\infty$ has no self-tangencies and the curves $\gamma_t$ converge to it in $C^1$, such a point would produce, for large $t$, a small triangle without punctures formed by three branches of $\gamma_t$, which is excluded as above.
Hence $\gamma_\infty$ is a flat knot. Being a flat knot is a $C^1$-open
condition, so for large $t$ we can join $\gamma_t$ to $\gamma_\infty$ by a short homotopy through flat knots. Altogether, $\gamma$ is deformed to $\gamma_\infty$ through flat knots, and the lifts of this deformation form a transverse isotopy from $\mathcal L_\gamma$ to $\mathcal L_{\gamma_\infty}$.
By the discussion in the introduction, we may therefore replace $\gamma$ by $\gamma_\infty$, and we henceforth write $\gamma$ for $\gamma_\infty$.

Let $\zeta:=\partial D$ and $\mathrm{D}_\zeta:=D$. By the choice of $g_0$, the curve $\zeta$ is a simple closed geodesic. Since the curve shortening deformation takes place in $D^*$, the new curve $\gamma$ lies in the interior of $\mathrm{D}_\zeta$. In particular, $\gamma$ is disjoint from $\zeta$, and all its bounded faces are contained in $\mathrm{D}_\zeta$. We choose the cusp neighborhoods below inside the corresponding faces and disjoint from $\zeta$.

We now modify $g_0$ near the punctures to obtain a metric $g_\gamma$ on
$\mathbb{T}^2$ which has $\gamma$ as a closed geodesic.
Since $g_0$ is a hyperbolic metric, we can choose $\mathrm{R}>1$ sufficiently large and small embedded closed disks ${\mathrm{D}}_j \subset \widehat{\mathrm{D}}_j$ containing the points $p_j$ in their interiors so that in suitable polar coordinates $(\mathrm{\theta}_j, \mathrm{r}_j) \in \R / 2\pi \Z \times [\mathrm{R},+\infty)$ on $\mathrm{D}_j \setminus \{p_j\}$, we have $g_0= \mathrm{r}_j^{-2}( d\mathrm{\theta}_j \otimes d \mathrm{\theta}_j + d\mathrm{r}_j \otimes d \mathrm{r}_j).$
Consider the circle $\mathcal{C}_j:=\{\mathrm{r}_j=\mathrm{R}\}$. 

For each $j$, consider coordinates $(\widetilde{\mathrm{\theta}}_j, \widetilde{\mathrm{r}}_j)$ on the upper half-plane $\R\times (0,\infty)$  and endow it with the Riemannian metric 
$\widetilde{g}_{0,j}=\widetilde{\mathrm{r}}_j^{-2} (d\widetilde{\mathrm{\theta}}_j  \otimes d\widetilde{\mathrm{\theta}}_j  + d\widetilde{\mathrm{r}}_j \otimes d \widetilde{\mathrm{r}}_j).$
We can choose a covering map  $\mathfrak{P}_j:(\R\times (0,\infty),\widetilde{g}_{0,j} ) \to (S,g_0)$ satisfying $\R  \times \{\mathrm{R}\} \subset \mathfrak{P}_j^{-1}(\mathcal{C}_j )$ and so that $\R \times [\mathrm{R},+\infty)$ is a connected component of $\mathfrak{P}_j^{-1} (\mathrm{D}_j \setminus \{p_j\}).$
It follows that the covering maps  $\mathfrak{P}_j|_{\R \times [\mathrm{R},+\infty)} : \R \times [\mathrm{R},+\infty) \to \mathrm{D}_j \setminus \{p_j\}$ satisfy 
$
{\mathrm{\theta}}_j = \widetilde{\mathrm{\theta}}_j \mod 2\pi$ and ${\mathrm{r}}_j = \widetilde{\mathrm{r}}_j
$.
It is thus clear that $\R  \times \{\mathrm{R}\} $ is the only connected component of $\mathfrak{P}_j^{-1}(\mathcal{C}_j) $  that intersects $\R \times [\mathrm{R},+\infty)$. We let $\mathcal{W}_j$ be the connected component of $\mathfrak{P}_j^{-1} (\widehat{\mathrm{D}}_j \setminus \{p_j\})$ containing $\R \times [\mathrm{R},+\infty)$. Since the puncture loop has infinite order in $\pi_1(S)$, $\mathcal{W}_j$ is the universal cover of $(\widehat{\mathrm{D}}_j \setminus \{p_j\}, g_0)$.

Let $\mathfrak{s}\subset \widehat{\mathrm{D}}_j \setminus \{p_j\}$ be an arc with endpoints in $\mathcal{C}_j$. It is clear that $\mathfrak{s}$ can be deformed among arcs in $\widehat{\mathrm{D}}_j \setminus \{p_j\}$ with fixed endpoints, to an arc in $\mathrm{D}_j \setminus \{p_j\}$ and with endpoints in $\mathcal{C}_j$. This follows from the fact that $\mathrm{D}_j \setminus \{p_j\}$ is an essential annulus in $\widehat{\mathrm{D}}_j \setminus \{p_j\}$ and $\mathcal{C}_j \subset \mathrm{D}_j \setminus \{p_j\}$. In this way  
 $\R  \times \{\mathrm{R}\} $ is the only connected component of $\mathfrak{P}_j^{-1}(\mathcal{C}_j) $ which intersects $\mathcal{W}_j$.

\begin{lem} \label{lem:arcshorocycle}
Let $\sigma$ be a geodesic arc in $(S,g_0)$ with both endpoints in $\mathcal{C}_j$. Then either $\sigma$ intersects $\gamma$ or $\sigma$ is contained in $\mathrm{D}_j \setminus \{p_j\}$.
\end{lem}

\begin{proof}
Assume that $\sigma$ does not intersect $\gamma$. Then  $\sigma$ is a geodesic arc with endpoints in $\mathcal{C}_j$ and completely contained in $\widehat{\mathrm{D}}_j \setminus \{p_j\}$. Since $\R  \times \{\mathrm{R}\} $ is the only connected component of $\mathfrak{P}_j^{-1}(\mathcal{C}_j)$ intersecting $\mathcal{W}_j$,  any lift $\widetilde \sigma$ of  $\sigma$ contained in $\mathcal{W}_j$ is a geodesic arc in the hyperbolic upper half-plane with endpoints in $\R  \times \{\mathrm{R}\}$.  Since a nonconstant geodesic segment with both endpoints on this horocycle is part of a semicircle orthogonal to the horizontal axis, $\widetilde{\sigma}$ is completely contained in $\R \times [\mathrm{R},+\infty)$, and thus $\sigma$ is contained in $\mathrm{D}_j \setminus \{p_j\}$, as desired.
\end{proof}

For each $j$, let $\mathrm{Cusp}_j :=\{\mathrm{r}_j > \mathrm{R}+1\} \subset \mathrm{D}_j \setminus \{p_j\}$, and let $\check{S}:= S \setminus \cup_{j=1}^k \mathrm{Cusp}_j$ equipped with the metric $g_0$. %

Let $\mathrm{B}_j:=\R / 2\pi \Z \times (0, 1] $ be the punctured closed disk with polar coordinates $( \uptheta_j, \mathrm{s}_j)$. Its boundary $\partial \mathrm{B}_j$ is given by $\mathrm{s}_j =1$, and its center (puncture) corresponds to $\mathrm{s}_j = 0 $. We endow $\mathrm{B}_j$ with the Riemannian metric $g'_j= d\mathrm{s}_j \otimes d\mathrm{s}_j + \mathrm{F}_j(\mathrm{s}_j) d\uptheta_j \otimes d\uptheta_j,$
where $\mathrm{F}_j:(0,1]\to(0,+\infty)$ is smooth with $\mathrm{F}_j'>0$. Put $u=1-\log(1+\mathrm R^{-1})$ and choose $0<\delta<\min\{u,1/(\mathrm R+1)\}$. We take $\mathrm F_j(t)=t^2$ on $(0,\delta]$ and $\mathrm F_j(t)=e^{-2(\log\mathrm R+1-t)}$ on $[u,1]$. Such a smooth increasing interpolation exists since $\delta^2<(\mathrm R+1)^{-2}$, the prescribed value at $u$.

We glue  $\mathrm{B}_j$ to the surface $\check{S}$. Let 
$\check{\mathrm{A}}_j  := \{\mathrm{R} \leq \mathrm{r}_j \leq  \mathrm{R}+1\}\subset \check S,$ and let
$
\mathrm{A}_j := \{\mathrm{s}_j \in [1 - \log(1+ \mathrm{R}^{-1}), 1]\} \subset \mathrm{B}_j$.  
Notice that ${g}'_j$ has constant curvature $-1$ on $\mathrm{A}_j$.

The gluing maps are the diffeomorphisms 
$\uppsi_j : \mathrm{A}_j \to  \check{\mathrm{A}}_j$ given by 
$\mathrm{\theta}_j := \uptheta_j$
and 
$\mathrm{r_j} := e^{\log R + 1 - \mathrm{s}_j }.$
We obtain the surface  
$
\check{S} \cup (\cup_{j=1}^k\mathrm{B}_j) / (\uppsi_j(\mathrm{A}_j)  \sim \check{\mathrm{A}}_j)
$
by identifying $\mathrm{A}_j$ with $ \check{\mathrm{A}}_j$ via $\uppsi_j$. Adding the puncture $0_j$ to each $B_j$, we obtain a two-torus, denoted by $\mathbb{T}^2$. Near $0_j$ we have $g'_j=d\mathrm{s}_j^2+\mathrm{s}_j^2\,d\uptheta_j^2$, since
$\mathrm{F}_j(t)=t^2$ on $(0,\delta]$. This is the Euclidean metric in polar coordinates, so $g'_j$ extends smoothly over $0_j$, where we use the smooth structure given by $x=\mathrm{s}_j\cos\uptheta_j$, $y=\mathrm{s}_j\sin\uptheta_j$.
A direct computation gives $\uppsi_j^* g_0={g}'_j$, and we thus obtain a Riemannian metric $g_\gamma$ on $\mathbb{T}^2$, which has $\gamma$ as a closed geodesic. Abusing the notation, we denote the closed disk $\mathrm{B}_j\cup \{0_j\}$ by $\mathrm{D}_j$, and we see it as a subset of $\mathbb{T}^2$ equipped with the rotational invariant Riemannian metric $g_j'$.
Let $\mathrm{D}_{\gamma}:=\overline{\bigcup^k_{j=1}\widehat{\mathrm{D}}_j}$. This set contains $\gamma$. Indeed, the winding number of $\gamma$ around a point of $D\setminus\gamma$ vanishes on the face of $\gamma$ which is not a disk and changes by $\pm1$ across each edge of $G$, so every edge borders a bounded face. This completes the construction of $g_\gamma$ in case the flat knot $\gamma$ is non-simple.

Lastly, we remark that since the caps $\mathrm B_j$ lie in bounded faces of $\gamma$, hence inside
$\mathrm D_\zeta$, the metric $g_\gamma$ coincides with the hyperbolic metric $g_0$
on $\mathcal S:=\mathbb T^2\setminus\operatorname{int}\mathrm D_\zeta$, a compact torus
with one geodesic boundary component~$\zeta$.

\medskip

\noindent\textbf{The case of a simple flat knot.}
Assume now that $\gamma$ is simple. Then $\gamma$ bounds an embedded disk, and the
construction above does not apply: $S=\mathbb T^2\setminus\{p_1\}$, and $\gamma$
is peripheral in $S$, so it has no geodesic representative for $g_0$. Instead, we
replace the cusp of $(S,g_0)$ by a rotationally symmetric cap whose boundary
parallel is a closed geodesic.

Fix a complete finite area hyperbolic metric $g_0$ on $S$ and a cusp neighbourhood
of $p_1$ with coordinates $(\uptheta,\mathrm r)\in\R/2\pi\Z\times[\mathrm R,+\infty)$ in
which $g_0=\mathrm r^{-2}(d\uptheta\otimes d\uptheta+d\mathrm r\otimes d\mathrm r)$.
Choose $c>0$ with $c^{-1}>\mathrm R$. In the coordinate $t$ defined by
$\mathrm r=c^{-1}e^{1-t}$, the cusp metric reads
\[
 g_0=dt\otimes dt+c^2e^{2(t-1)}\,d\uptheta\otimes d\uptheta ,
\]
where $t$ increases away from the puncture and the horocycle $\{t=1\}$ has length
$2\pi c$.

\emph{The profile.} Fix $s_0>0$ and small constants $\delta,\eta>0$. Choose a smooth function $\chi:[-\delta,1]\to[0,1]$ with
\begin{itemize}
    \item $\chi(t)=t^2$ for $|t|\le\delta$,
    \item  $\chi'\ge0$ on $[0,1]$,
    \item  $0<\chi \leq 1$ on $(0,1]$,
    \item and $\chi=1$ on $[1-\eta,1]$. 
\end{itemize}

Then choose a smooth function $\varphi:[0,s_0+1]\to[0,+\infty)$ such that

\begin{itemize}
  \item[(i)] $\varphi=1$ on $[0,\delta]$;
  \item[(ii)] $\varphi(s_0+t)=c\,e^{t-1}\chi(t)$ for $t\in[-\delta,1]$;
  \item[(iii)] $\varphi>0$ on $[0,s_0+1]\setminus\{s_0\}$;
  \item[(iv)] $\int_0^{s_0+1}\varphi(s)\,ds=c$.
\end{itemize}
Such a function $\varphi$ indeed exists. The pieces prescribed in (i) and (ii) have total integral
at most $\delta+c\delta^3+c(1-e^{-1})$, which is smaller than $c$ if $\delta$ is
small. On the remaining interval $[\delta,s_0-\delta]$, a positive function with
the prescribed boundary behaviour can have any positive integral. Put then
\[
 f(s):=\int_0^s\varphi(u)\,du ,\qquad 0\le s\le s_0+1 .
\]
Then $f$ has the following properties.
\begin{itemize}
  \item[(a)] $f(s)=s$ near $s=0$, by (i).
  \item[(b)] $f(s_0+t)=c\,e^{t-1}$ for $t\in[1-\eta,1]$. Indeed, by (iv) and (ii),
        $f(s_0+t)=c-\int_t^1 c\,e^{u-1}\,du=c\,e^{t-1}$ there.
  \item[(c)] $f'>0$ on $(0,s_0)$ and $f'(s_0)=0$, by (ii) and (iii).
  \item[(d)] $f''>0$ on $(s_0,s_0+1]$, since $f''(s_0+t)=c\,e^{t-1}(\chi+\chi')(t)$.
\end{itemize}

\emph{The metric.} Let $\mathrm B$ be the closed disk with polar coordinates
$(\uptheta,s)\in\R/2\pi\Z\times[0,s_0+1]$ and the metric
$ds\otimes ds+f(s)^2\,d\uptheta\otimes d\uptheta$, which is smooth at the center
by (a). Remove from $S$ the part $\{\mathrm r>c^{-1}e^{\eta}\}$ of the cusp, and glue
$\mathrm B$ to the rest by identifying the annulus $\{s_0+1-\eta\le s\le s_0+1\}$
with the annulus $\{c^{-1}\le\mathrm r\le c^{-1}e^{\eta}\}$ via
$\mathrm r=c^{-1}e^{1-(s-s_0)}$, keeping $\uptheta$ fixed. By (b) the two metrics
agree on the overlap, so we obtain a smooth metric $g_\gamma$ on $\mathbb T^2$.

\emph{Properties.} By (c), the parallel $\{s=s_0\}$ is a closed geodesic of
$g_\gamma$: its geodesic curvature is $f'(s_0)/f(s_0)=0$. It bounds a disk, so it
is isotopic to $\gamma$ through simple closed curves. This isotopy lifts to a
transverse isotopy of $\mathcal L_\gamma$, so we may assume that $\gamma$ is this
parallel. We set $\zeta:=\gamma$, so that
$\mathrm D_\gamma=\mathrm D_\zeta=\{s\le s_0\}$. By (c) and
Lemma \ref{lem:nontrapping}, applied with $\mathrm F=f^2$, no closed geodesic of
$g_\gamma$ is contained in the open cap $\{s<s_0\}$. Finally, the curvature
$K=-f''/f$ vanishes along $\gamma$ and, by (d), is strictly negative on
$\{s>s_0\}$, where it continues into the hyperbolic region. Hence
$\mathcal{S}:=\mathbb T^2\setminus\{s<s_0\}$ is a compact torus with one geodesic boundary
component, with nonpositive curvature and strictly negative curvature in its
interior. This is the property of the exterior surface used in
Section \ref{sec:proofsofmainresults}.

\begin{prop}\label{interTorus}
Let $\beta:\R / \Z \to \mathbb{T}^2$ be a closed geodesic of $g_\gamma$. Then either $\beta\cap \gamma\neq \emptyset$  or $\beta \subset \mathbb{T}^2 \setminus \mathrm{D}_\gamma$. 
\end{prop}

\begin{proof}

Suppose that $\beta$ is disjoint from $\gamma$ and meets $\mathrm D_\gamma$. By connectedness it lies in some disk face~$\widehat{\mathrm D}_j$.

If $\gamma$ is simple, then $\widehat{\mathrm D}_1$ is the open cap $\{s<s_0\}$, and the first assertion of Lemma \ref{lem:nontrapping}, applied with $\mathrm F=f^2$, gives a
contradiction. We now assume that $\gamma$ is not simple, and consider three cases.

\textbf{Case 1.} 
$\beta\subset\mathrm D_j$. Since $\mathrm F_j'>0$ on $(0,1]$, this
contradicts the second assertion of Lemma \ref{lem:nontrapping}.

\textbf{Case 2.} $\beta$ meets both $\partial\mathrm D_j$ and $\widehat{\mathrm D}_j\setminus\mathrm D_j$. There is then a segment of $\beta$ whose endpoints lie on $\mathcal C_j$ and whose interior lies in $\widehat{\mathrm D}_j\setminus\mathrm D_j$. This is a geodesic segment of $(S,g_0)$ disjoint from $\gamma$, contrary to Lemma \ref{lem:arcshorocycle}.

\textbf{Case 3.} $\beta\subset\widehat{\mathrm D}_j\setminus\mathrm D_j$. Then $\beta$ is a closed geodesic of $(S,g_0)$ in a punctured disk face. Its class is trivial or a power of the puncture loop. The corresponding deck transformation is therefore the identity or parabolic, whereas a nonconstant closed geodesic requires a hyperbolic deck transformation. This rules out the last case.
\end{proof}

The Hilbert form of $g_\gamma$ restricts to a contact form $\lambda_\gamma$ on $T_1\mathbb{T}^2$, which we view as a contact form on $(T_1\mathbb T^2,\xi_{\rm geo})$.
 
\subsection*{\texorpdfstring{Special contact forms on $(T_1S^2,\xi_{\rm geo})$.}{Special contact forms on the unit tangent bundle of the sphere}}
Let $\gamma_{1},\gamma_{2},\gamma_{3}\subset S^2$ be mutually disjoint flat knots in $S^2$ as in Theorem \ref{theorem:sphere}. Let $\Gamma:=\{\gamma_{1},\gamma_{2},\gamma_{3}\}$.
After a small perturbation we can assume only double self-intersections. The complement of the three graphs consists of bounded disk faces and one component homeomorphic to the interior of a pair of pants. Choose one point $p_j$ in each disk face and let $S=S^2\setminus\{p_j\}$. There are at least three punctures. Each disk face is a bounded face of exactly one of the components, that is, a face of this component which does not contain the other two components.

For each nonsimple component $\gamma_i$, let $D_i$ be a closed regular neighbourhood of the union of $\gamma_i$ and its bounded faces, chosen so small that it is disjoint from the other two components. Then $D_i$ is a closed disk containing $\gamma_i$ in its interior. Let $D_i^*:=D_i\cap S$, that is, $D_i$ with the punctures in the
bounded faces of $\gamma_i$ removed. The disks $D_i$ are mutually disjoint. Indeed, by the nonseparation assumption each component lies in the unbounded face of each other component, so the union of a component with its bounded faces is disjoint from
the union of any other component with its bounded faces.

The boundary curve $\partial D_i$ has infinite order in the fundamental groups of both $D_i^*$ and the closure of $S\setminus D_i$. Both surfaces are disks with at least two punctures. For $D_i^*$, a nonsimple flat knot on $S^2$ with $n\ge1$ double points has $n+2$ faces, exactly one of which contains the other two components, so $\gamma_i$ has at least two bounded faces. For the closure of $S\setminus D_i$, each of the other two components has at least one bounded face. In particular, both surfaces have negative Euler characteristic.

Let $P\subset S$ be the surface obtained by removing from $S$ the interiors of the disks $D_i$ of the nonsimple components. It is a sphere with three ends: one boundary circle $\partial D_i$ for each nonsimple component, and one puncture for each simple component, namely the puncture in its unique bounded face. We choose a complete finite area hyperbolic metric $g_0$ on $S$ for which every $\partial D_i$ is a closed geodesic. Such a metric is obtained by gluing complete finite area hyperbolic metrics with geodesic boundary on the surfaces $D_i^*$ and $P$, with matching boundary lengths. These exist since $\chi(D_i^*)<0$ and $\chi(P)=-1$.

\emph{Nonsimple components.} The arguments in the case of the two-torus apply to each
nonsimple component $\gamma_i$, with $D^*$ replaced by $D_i^*$ and $Q$ replaced by the
closure of $S\setminus D_i$. Thus $\gamma_i$ is nonperipheral in $S$ and has the
minimal number of self-intersections in its free homotopy class. Under the curve
shortening flow of $g_0$ it stays in $D_i^*$, retains its punctured faces, and
converges to a simply covered closed geodesic contained in $D_i^*\setminus\partial D_i$.
As in the torus case, we replace $\gamma_i$ by this geodesic, which changes
$\mathcal L_{\gamma_i}$ by a transverse isotopy. Since the disks $D_i$ are mutually
disjoint and contain no other component, the resulting geodesics are mutually disjoint
and disjoint from the simple components. We set $\zeta_i:=\partial D_i$ and
$\mathrm D_{\zeta_i}:=D_i$. By the choice of $g_0$, $\zeta_i$ is a simple closed
geodesic, disjoint from the graphs, and $\mathrm D_{\zeta_i}$ contains $\gamma_i$ and
its bounded faces.

\emph{Closing the cusps.} We now modify $g_0$ in small, mutually disjoint cusp
neighbourhoods of the punctures. Those lying in bounded faces of a nonsimple component
are chosen inside the corresponding faces of the geodesic $\gamma_i$, hence disjoint
from $\gamma_i$ and from $\zeta_i$. For a simple component $\gamma_i$, the puncture in
its bounded face is an end of $P$. We replace its cusp by the cap constructed above for
simple flat knots on $\mathbb{T}^2$, and isotope $\gamma_i$ within its bounded face to the geodesic
parallel $\{s=s_0\}$ of this cap. We set $\zeta_i:=\gamma_i$ and
$\mathrm D_{\zeta_i}:=\{s\le s_0\}$. All remaining punctures lie in bounded faces of
nonsimple components, and we close them by the caps $\mathrm B_j$ as in the torus case.
We denote the resulting metric on $S^2$ by $g_\Gamma$.

Let $\mathrm D_\Gamma$ be the union of the three components and the closures of their
bounded faces. For a simple component $\gamma_i$ this part is the cap
$\mathrm D_{\zeta_i}=\{s\le s_0\}$. For a nonsimple component it is contained in the
interior of $\mathrm D_{\zeta_i}$, and it need not have smooth boundary.

Let $\mathcal S':=S^2\setminus\bigcup_{i=1}^3\operatorname{int}\mathrm D_{\zeta_i}$.
It is a compact pair of pants whose boundary consists of the closed geodesics
$\zeta_1,\zeta_2,\zeta_3$. Its curvature is nonpositive, and strictly negative in its
interior. Indeed, the caps $\mathrm B_j$ lie in bounded faces of nonsimple components,
hence inside the removed disks. Outside the removed disks, $g_\Gamma$ is hyperbolic,
except in the exterior collars $\{s_0<s\le s_0+1\}$ of the caps of simple components,
where $K<0$, and on the parallels $\zeta_i=\{s=s_0\}$ themselves, where $K=0$.

Proposition \ref{interSphere} below is proved exactly as Proposition \ref{interTorus}:
for the bounded face of a simple component one uses
Lemma \ref{lem:nontrapping}-(i), and for the bounded faces of a nonsimple component
the three cases of that proof.

\begin{prop}\label{interSphere}
Let $\beta:\R / \Z \to S^2$ be a closed geodesic of $g_\Gamma$.  Then either $\beta\cap \cup_{i=1}^3 \gamma_i\neq \emptyset$, or $\beta \subset S^2 \setminus \mathrm{D}_\Gamma$.
\end{prop}

As before, the Hilbert form on $TS^2$ associated with $g_\Gamma$ restricts to a contact form $\lambda_\Gamma$ on $T_1S^2$. We also write $\lambda_{g_\Gamma}=\lambda_\Gamma$ and view $\lambda_\Gamma$ as a contact form on $(T_1S^2,\xi_{\rm geo}).$

\section{Proof of main theorems} \label{sec:proofsofmainresults}

Let $\lambda_\gamma$ be the contact form on $(T_1\mathbb{T}^2,\xi_{\rm geo})$, also denoted by $\lambda_{g_\gamma}$, whose Reeb flow coincides with the geodesic flow of $g_{\gamma}$, see section \ref{sec_special_contact_forms}. We keep the assumption that $\gamma\subset\mathbb T^2$ is a contractible closed geodesic contained in an embedded disk. Our goal is to show that the cylindrical contact homology in the complement of $\mathcal{L}_{\gamma}$ has exponential homotopical growth. %

Let $\widehat{\mathrm{D}}_j, j=1,\ldots,k,$ be the disk-like components of $\mathbb{T}^2 \setminus \gamma$, and let  $\mathrm{D}_\gamma := \overline{\cup_{j=1}^k \widehat{\mathrm{D}}_j}.$
By the construction in Section \ref{sec_special_contact_forms}, there is a simple closed exterior geodesic $\zeta$ bounding a closed disk $\mathrm{D}_\zeta$ containing $\gamma$ and all its bounded faces. If $\gamma$ is simple, $\zeta=\gamma$; otherwise $\zeta$ is disjoint from $\mathrm{D}_\gamma$. Recall that  $\mathcal S=\mathbb{T}^2\setminus\operatorname{int}\mathrm{D}_\zeta$ is a compact torus with geodesic boundary, with strictly negative curvature in its interior (hyperbolic in the nonsimple case). In the nonsimple case the region $\mathrm{D}_\zeta\setminus\mathrm{D}_\gamma$ is an annulus with its inner boundary removed; we do not need $\mathrm{D}_\gamma$ itself to be a topological disk.

\begin{lem} \label{lem:geodcontainedDzeta}
    Let $\beta \subset \mathbb{T}^2$ be a closed geodesic of $g_\gamma$. Then either $\beta \cap \gamma \neq \emptyset$ or $\beta \subset \mathbb{T}^2 \setminus (\mathrm{D}_\zeta \setminus \partial \mathrm{D}_\zeta)$. 
\end{lem}
\begin{proof}
If $\gamma$ is embedded, then the lemma immediately follows from Proposition \ref{interTorus} since, in this case, $\zeta = \gamma$ and $\mathrm{D}_\zeta=\mathrm{D}_\gamma$.
We thus assume that $\gamma$ is not embedded. In this case, $\mathrm{D}_{\zeta} \setminus \mathrm{D}_{\gamma}\neq \emptyset$ is an annulus with its inner boundary removed. 

Suppose that $\beta \cap \gamma = \emptyset$.  We know from Proposition \ref{interTorus} that $\beta\subset  \mathbb{T}^{2}\setminus \mathrm{D}_\gamma$.
If $\beta$ is a cover of $\zeta$ (in either orientation), then $\beta\subset\zeta=\partial\mathrm{D}_\zeta$ and the assertion holds. We may thus assume that $\beta$ is not a cover of $\zeta$.
We have to show that $\beta$ does not intersect $\mathrm{D}_\zeta$. 
It is then enough to rule out the following two cases.

\textbf{Case 1.} $\beta\subset\mathrm D_\zeta\setminus\mathrm D_\gamma$. This annulus lies isometrically in the complete hyperbolic surface $(S,g_0)$. The geodesic $\beta$ is noncontractible in $S$ and hence in the annulus. Thus it is freely homotopic to $\zeta^n$ for some $n\ne0$. Uniqueness of the geodesic in this class in $(S,g_0)$ implies that $\beta$ is a cover of $\zeta$, contrary to our assumption.

\textbf{Case 2.} $\beta$ meets both the exterior and the interior of $\mathrm D_\zeta$. A segment $\beta'$ of $\beta$ has endpoints on $\zeta$ and interior in $\mathrm D_\zeta\setminus\mathrm D_\gamma$. In the annulus it is homotopic relative to its endpoints to a path in $\zeta$. Lifting the homotopy to the hyperbolic plane covering $(S,g_0)$, the endpoints of the lifted segment lie on a single lift of $\zeta$. Uniqueness of the geodesic segment between these endpoints forces the whole segment to lie on that lift, a contradiction.
\end{proof}

We use the following elementary facts for the exterior surfaces $\mathcal S$ and $\mathcal S'$ constructed in Section \ref{sec_special_contact_forms}. A free homotopy class of loops in a surface $\Sigma$ with boundary is called \emph{peripheral} if it contains a loop in $\partial\Sigma$ (including a constant loop), and \emph{nonperipheral} otherwise. The following lemma is classical, but we provide a proof for completeness.

\begin{lem}\label{lem:exteriorgeodesics}
Let $\Sigma$ be a compact connected oriented surface with nonempty boundary, endowed with a smooth Riemannian metric such that every boundary component is a closed geodesic and the Gaussian curvature $K$ is negative in the interior of $\Sigma$. Then the following hold:
\begin{itemize}
    \item[(i)] Every nontrivial free homotopy class $\rho$ of oriented loops in $\Sigma$ contains a unique (up to reparametrization) closed geodesic $c_\rho\subset\Sigma$ which minimizes length among all loops in $\Sigma$ in the class $\rho$. In particular, if $\rho=\rho_0^m$ with $m\geq1$, then $c_\rho$ is the $m$-fold cover of $c_{\rho_0}$.
    \item[(ii)] If $\rho$ is nonperipheral, then $c_\rho$ is contained in the interior of $\Sigma$.
    \item[(iii)] If $c_\rho$ is contained in the interior of $\Sigma$, then its unit speed lift to $T_1\Sigma$ is a nondegenerate periodic orbit of the geodesic flow.
\end{itemize}
\end{lem}

\begin{proof}
First, since $K<0$ in the interior of $\Sigma$ and is continuous, it follows that $K\leq0$ on $\Sigma$. We consider $D\Sigma$, the double of $\Sigma$
along $\partial\Sigma$, endowed with the metric which coincides with the given
one on each of the copies, and we let $F:D\Sigma\to\Sigma$ be the folding map, which is the identity on the first copy of $\Sigma$ and the obvious identification with $\Sigma$ on the second copy. Since every component of $\partial\Sigma$ is a geodesic, written in Fermi coordinates $(s,\theta)$
near $\partial\Sigma$ the metric is of the form $ds\otimes ds+G(s,\theta)\,d\theta\otimes d\theta$
with $\partial_sG(0,\cdot)=0$. Using this fact, a direct computation shows that the doubled metric is of class $C^2$ along $\partial \Sigma$, and thus in the whole of $D\Sigma$. Its curvature is thus nonpositive on $D\Sigma$, strictly negative outside
$\partial\Sigma$, and each component of $\partial\Sigma$ is a closed geodesic of $D\Sigma$.
Lastly, the fact that $F$ is a retraction implies that the map $\pi_1(\Sigma)\to\pi_1(D\Sigma)$ is injective.

(i) It is a classical fact that every nontrivial free homotopy class of $D\Sigma$ contains a closed geodesic
minimizing length in the class \cite[Chapter~12]{doCarmo1992}. Non-positivity of $K$ on $D\Sigma$ and strict negativity outside of $\partial \Sigma$ imply that every geodesic is unique in its free homotopy class up to
orientation preserving reparametrization: one proof of this can be obtained by taking the lifts of two such geodesics in the
universal cover, which are invariant under the same deck transformation, and observing that these lifts would bound a
flat strip, see \cite{GromollWolf1971,LawsonYau1972},
\cite[Chapter~II.2]{BridsonHaefliger1999}. This is impossible since $K<0$
outside $\partial\Sigma$ unless the strip is a degenerate one consisting of a single geodesic. Now, given a nontrivial class
$\rho$ in $\Sigma$, let $c$ be this geodesic in the corresponding class in $D\Sigma$. We claim that the loop $F\circ c$ lies in $\rho$: indeed if $H$ is a homotopy from $c$ to a curve $\sigma$ contained in $\Sigma$ and representing $\rho$, then $F\circ H$ is a homotopy from  $F\circ c$ to $F\circ \sigma=\sigma \in \rho$. It is clear that  $F\circ c$  has the same length as $c$: 
 it is thus also minimizing, and hence a closed geodesic. By uniqueness of the closed geodesic in its free homotopy class in $D\Sigma$ we conclude that
$F\circ c=c$. Thus, $c_\rho:=c$ is contained in $\Sigma$. 
Since any closed geodesic of
$\Sigma$ in the class $\rho$ is a closed geodesic of $D\Sigma$ in the class of
$c$, uniqueness in $D\Sigma$ implies that it must coincide with $c_\rho$. Lastly, the statement about covers follows directly from the uniqueness of $c_\rho$.

(ii) If $c_\rho$ meets $\partial\Sigma$, it is tangent to $\partial\Sigma$ there,
and hence a cover of a boundary component. This forces $\rho$ to be peripheral.

(iii) Since $K<0$ along $c_\rho$, the linearized return map of the geodesic
flow along its lift is hyperbolic, see e.g.\ \cite{Hasselblat-Katok}.
\end{proof}

By Section \ref{sec_special_contact_forms}, Lemma \ref{lem:exteriorgeodesics} applies to $\Sigma=\mathcal S$ and, below, to $\Sigma=\mathcal S'$.

Let $\Lambda(\mathcal S)$ denote the set of free homotopy classes of oriented loops in $\mathcal S$, and let $\Lambda_{0}(\mathcal S)$ be the subset of nontrivial classes which are not proper powers. Recall that a class nonperipheral if it is not freely homotopic to a loop in the boundary.
Fix an orientation of $\zeta$, and let  $[\zeta] \in \Lambda_{0}(\mathcal S)$ be the free homotopy class of any small push-off of $\zeta$ completely contained in $\mathcal S$. %
For every nonperipheral $\rho\in\Lambda_0(\mathcal S)$ let $c_\rho\subset\mathcal S$ be the unique closed geodesic of $g_\gamma$ in class $\rho$ given by Lemma \ref{lem:exteriorgeodesics}. By Lemma \ref{lem:exteriorgeodesics}-(ii), $c_\rho$ is contained in the interior of $\mathcal S$, and in particular it is disjoint from $\gamma$.

The geodesic $c_{\rho}$ lifts to a
Reeb orbit $\gamma_{\rho}$ in $T_{1}\mathbb{T}^{2}\setminus \mathcal{L}_{\gamma}$, and we obtain a map 
\begin{equation}\label{eq:homotoplift}
\eta: \Lambda_{0}(\mathcal S)\setminus\{[\zeta],[\zeta^{-1}]\}\to \Lambda (T_{1}\mathbb{T}^{2}\setminus \mathcal{L}_{\gamma})    
\end{equation} given by $\eta(\rho) := [\gamma_\rho].$

\begin{prop}\label{clas1}
For every nonperipheral $\rho\in\Lambda_0(\mathcal S)$, the Reeb orbit $\gamma_\rho$ is the unique Reeb orbit of $\lambda_\gamma$ in the class $\eta(\rho)$. Moreover, $\lambda_\gamma$ is hypertight in the complement of $\mathcal L_\gamma$.
\end{prop}

\begin{proof}
Let $\gamma'_{\rho}$ be a Reeb orbit in $[\gamma_\rho]$, and denote its projected closed geodesic by $c'_{\rho}$. If $c'_{\rho}$ intersects $\gamma$, Theorem \ref{inter} gives a contradiction, since $c_\rho$ is disjoint from $\gamma$. By Proposition \ref{interTorus} and Lemma \ref{lem:geodcontainedDzeta}, it follows that $c'_{\rho}$ is contained in $\mathcal S$.

If $\gamma\neq\zeta$, Corollary \ref{cor:fund-conjugacy}-(i) applied to $\mathrm{D}_\zeta$ implies that $\gamma'_{\rho}$ and $\gamma_\rho$ are freely homotopic in $T_1\mathcal S$, since $\rho$ is nontrivial and nonperipheral. If $\gamma=\zeta$, choose a closed disk $D$ slightly larger than $\mathrm{D}_\zeta$, disjoint from $c_\rho$ and $c'_{\rho}$; these curves are disjoint from $\zeta=\gamma$. Apply the same corollary to $D$, and use the obvious collar homotopy equivalence. Hence $c'_{\rho}$ and $c_\rho$ are freely homotopic in $\mathcal S$. By uniqueness of the geodesic representative (as an oriented parametrized orbit, with its covering multiplicity), the two Reeb orbits coincide.

It remains to show that $\lambda_\gamma$ is hypertight in the complement of $\mathcal{L}_{\gamma}$, see  Definition \ref{hyper}. The first condition is that any disk in $T_1 \mathbb{T}^2$ filling a (possibly simple) cover of a component of $\mathcal{L}_\gamma$ must have an interior intersection point with $\mathcal{L}_\gamma$. This follows from Lemma \ref{lemma:nofillinggamma} if ${\rm rot}(\gamma)=0$. If $\mathrm{rot}(\gamma)\neq0,$ then there is nothing to be proved since the components of $\mathcal{L}_\gamma$ are non-contractible.

The second condition in Definition \ref{hyper} is that every Reeb orbit of $\lambda_\gamma$ in  $T_{1}\mathbb{T}^{2}\setminus \mathcal{L}_{\gamma}$ is non-contractible in $T_{1}\mathbb{T}^{2}\setminus \mathcal{L}_{\gamma}$. Arguing by contradiction, we 
assume that there exists a contractible Reeb orbit $\omega$ on $T_{1}\mathbb{T}^{2}\setminus \mathcal{L}_{\gamma}$.
We denote by $c_\omega$ the closed geodesic of $g_\gamma$, which is the projection of $\omega$ to $\mathbb{T}^2$.
By Proposition \ref{interTorus} and Lemma \ref{lem:geodcontainedDzeta}, either $c_\omega \cap \gamma\neq \emptyset$ or $c_\omega \subset \mathcal S$. Theorem \ref{inter} implies that $c_\omega \cap \gamma = \emptyset$, ruling out the first possibility.  Hence,  $c_\omega \subset \mathcal S$. 
In this case, the nonpositive curvature of $g_\gamma$ restricted to $\mathcal S$ implies that $c_\omega$ is non-contractible in $\mathcal S$. Let $D:=\mathrm D_\zeta$ if $\gamma\neq\zeta$, and let $D$ be a slightly enlarged closed disk containing $\mathrm D_\zeta$ in its interior and disjoint from $c_\omega$ if $\gamma=\zeta$. Then $\gamma$ is contained in the interior of $D$, and $c_\omega$ is contained in $P:=\mathbb T^2\setminus\dot D$, where $\dot D:=D\setminus\partial D$. Since $P\subset\mathcal S$, the loop $c_\omega$ is non-contractible in $P$. As $c_\omega$ is the image of $\omega$ under the bundle projection $T_1P\to P$, the loop $\omega$ is non-contractible in $T_1P$. By Theorem \ref{fund}, applied to the disk $D$, the inclusion $T_1P\hookrightarrow T_1\mathbb T^2\setminus\mathcal L_\gamma$ is injective on fundamental groups, so $\omega$ is non-contractible in $T_1\mathbb T^2\setminus\mathcal L_\gamma$, a contradiction.
\end{proof}

\begin{prop}\label{clas2}
Let $\rho\in\Lambda_0(\mathcal S)$ and assume that $\rho\neq[\zeta^n]$ for all $n\neq0$. Then $(\lambda_{g_\gamma},\mathcal L_\gamma,\eta(\rho))$ satisfies the PLC condition of Definition \ref{plc}.
\end{prop}

\begin{proof}
Let $c_\rho$ be the closed geodesic of $g_\gamma$ in class $\rho$, and let $\alpha_\rho$ be its lift to $T_1\mathbb{T}^2$. By Proposition \ref{clas1}, $\alpha_\rho$ is the unique Reeb orbit in $\eta(\rho)$, so both conditions in Definition \ref{plc} only concern $\alpha_\rho$. It is simply covered since $\rho$ is primitive, and it is nondegenerate by the strict negativity of the curvature along $c_\rho$. This establishes the second condition in Definition \ref{plc}.

We now check the first condition in Definition \ref{plc}. Let $n\geq1$, and let $I:[0,1]\times S^1\to T_1\mathbb{T}^2$ be a homotopy with $I(0,\cdot)=\alpha_\rho$, $I(1,\cdot)=(\gamma^+)^n$ and $I([0,1)\times S^1)\subset T_1\mathbb{T}^2\setminus\mathcal{L}_\gamma$. Then $I$ does not intersect $\gamma^-$, so it is a free homotopy between $\alpha_\rho$ and $(\gamma^+)^n$ in $T_1\mathbb{T}^2\setminus\gamma^-$. We thus show the stronger statement: for every $n\geq1$, $\alpha_\rho$ is not freely homotopic to $(\gamma^+)^n$ in $T_1\mathbb{T}^2\setminus\gamma^-$. The proof that $\alpha_\rho$ is not freely homotopic to $(\gamma^-)^n$ in $T_1\mathbb{T}^2\setminus\gamma^+$ is identical, interchanging the roles of $\gamma^+$ and $\gamma^-$; see the end of the proof.

As before, let $D\subset\mathbb{T}^2$ be an embedded closed disk whose interior contains $\gamma$ and which is disjoint from $c_\rho$: if $\gamma\neq\zeta$ we take $D=\mathrm{D}_\zeta$, otherwise $D$ is the closure of a suitable small neighbourhood of $\mathrm{D}_\zeta$. Let $\xi:=\partial D$ and $P_D:=\mathbb{T}^2\setminus\dot{D}$, where $\dot{D}:=D\setminus\partial D$. The curve $\xi$ is freely homotopic to $\zeta$ in $\mathcal{S}$, and we orient $\xi$ accordingly. Since $\rho$ is nontrivial and $\rho\neq[\zeta^k]$ for all $k\neq0$, the geodesic $c_\rho$ is not freely homotopic in $P_D$ to any loop contained in $\xi=\partial P_D$ (including a constant loop).

Lifting $D$ to $\mathbb{R}^2$, we identify $T_1D$ with $D\times S^1$ as in Section \ref{section:examples}, and we use the covering map $\uppi:D\times\mathbb{R}\to T_1D$ and the notation introduced there. Let $\mathcal{T}:=\partial(T_1D)=\partial(T_1P_D)$. We denote by $\mu:=\partial D\times\{0\}$ the meridian of the solid torus $T_1D$ and by $\nu:=\{q\}\times S^1$, $q\in\partial D$, a fiber contained in $\mathcal{T}$. Every loop in $\mathcal{T}$ is freely homotopic in $\mathcal{T}$ to $\mu^a\nu^b$ for unique integers $a,b$. In what follows, we use the following facts:
\begin{itemize}
    \item[(a)] The map $\pi_1(\mathcal{T})\to\pi_1(T_1P_D)$ induced by the inclusion is injective, see the proof of Corollary~\ref{cor:fund-conjugacy}.
    \item[(b)] If a loop in $\mathcal{T}$ which is freely homotopic in $\mathcal{T}$ to $\mu^a\nu^b$ is contractible in $T_1\mathbb{T}^2$, then $b=0$. Indeed, $\mu$ is contractible in $T_1D$, while $\nu$ has infinite order in $\pi_1(T_1\mathbb{T}^2)$.
    \item[(c)] $\pi_1(T_1D)\cong\mathbb{Z}$ is generated by $\nu$, the loop $\mu$ is contractible in $T_1D$, and $(\gamma^+)^n$ is freely homotopic in $T_1D$ to $\nu^{n\,{\rm rot}(\gamma)}$, see the discussion in the beginning of Section \ref{sec:flatknots}.
\end{itemize}
We consider two cases.

\medskip
\noindent\textbf{Case 1:} $\mu$ is non-contractible in $T_1D\setminus\gamma^-$. In this case the map $\pi_1(\mathcal{T})\to\pi_1(T_1D\setminus\gamma^-)$ is injective. Indeed, the kernel of $\pi_1(\mathcal{T})\to\pi_1(T_1D)$ is generated by $\mu$, so any element of the kernel of $\pi_1(\mathcal{T})\to\pi_1(T_1D\setminus\gamma^-)$ is of the form $\mu^a$. If $\mu^a$ were contractible in $T_1D\setminus\gamma^-$ for some $a\neq0$, then $\mu$ would represent a non-trivial element of finite order in $\pi_1(T_1D\setminus\gamma^-)$, contradicting Theorem \ref{lemma:finiteorder} and the remark following it. Together with (a), we conclude that the torus $\mathcal{T}$ is $\pi_1$-injective in both pieces $T_1P_D$ and $T_1D\setminus\gamma^-$ of $T_1\mathbb{T}^2\setminus\gamma^-$. By the remark at the end of the proof of Corollary \ref{cor:fund-conjugacy}, assertion (ii) of Corollary \ref{cor:fund-conjugacy} holds with $\mathcal{L}_\gamma$ replaced by $\gamma^-$. Applying it to $\alpha=\alpha_\rho$, we conclude that $\alpha_\rho$ is not freely homotopic in $T_1\mathbb{T}^2\setminus\gamma^-$ to the loop $(\gamma^+)^n$, which is contained in $T_1D\setminus\gamma^-$.

Notice that Case 1 always occurs if ${\rm rot}(\gamma)\neq0$: as in the proof of Lemma \ref{lemma:injrot}, any disk in $T_1D$ whose boundary is $\mu$ has algebraic intersection number $\pm{\rm rot}(\gamma)\neq0$ with $\gamma^-$, and thus $\mu$ is non-contractible in $T_1D\setminus\gamma^-$.

\medskip
\noindent\textbf{Case 2:} $\mu$ is contractible in $T_1D\setminus\gamma^-$. By the observation above, ${\rm rot}(\gamma)=0$.

We first claim that no positive cover of $\gamma^+$ is contractible in $T_1D\setminus\gamma^-$. By Dehn's Lemma, applied to the complement in $T_1D$ of a small open tubular neighbourhood of $\gamma^-$, the meridian $\mu$ bounds a properly embedded disk $\mathcal{D}_\mu\subset T_1D$ disjoint from $\gamma^-$. As in the proof of Lemma \ref{lemma:injunknotted}, the closure $B$ of the complement in $T_1D$ of a thin product neighbourhood of $\mathcal{D}_\mu$ disjoint from $\gamma^-$ is a closed $3$-dimensional ball containing $\gamma^-$. Since $B$ is simply connected, $\uppi^{-1}(B)$ is the disjoint union of closed balls, each of which is mapped homeomorphically onto $B$ by $\uppi$. In particular, each of these balls contains exactly one of the curves $\gamma^-_j$, $j\in\mathbb{Z}$. Hence, for every $j\neq0$, the curves $\gamma^-_0$ and $\gamma^-_j$ are contained in disjoint closed balls. This implies that $\mathrm{lk}(\gamma^-_0,\gamma^-_j)=0$ for every $j\neq0$, and thus, by Lemma \ref{lem:formulaslinking}-(ii), $\mathrm{sl}_-(\gamma)=0$. The proof of Theorem \ref{teom1} shows that at least one of $\mathrm{sl}_+(\gamma)$ and $\mathrm{sl}_-(\gamma)$ is non-zero. Therefore $\mathrm{sl}_+(\gamma)\neq0$, and there exists $i\in\mathbb{Z}$ such that $\mathrm{lk}^+_i(\gamma)\neq0$. Now assume that $(\gamma^+)^k$ is contractible in $T_1D\setminus\gamma^-$ for some $k\geq1$. Lifting a contraction to $D\times\mathbb{R}$, we conclude that $(\gamma^+_i)^k$ is contractible in $D\times\mathbb{R}\setminus\uppi^{-1}(\gamma^-)$, and in particular in the complement of $\gamma^-_0$. Since the linking number is invariant under homotopies of pairs of disjoint loops, it follows from Lemma \ref{lem:formulaslinking}-(i) that
$$
0=\mathrm{lk}\big(\gamma^-_0,(\gamma^+_i)^k\big)=k\,\mathrm{lk}(\gamma^-_0,\gamma^+_i)=k\,\mathrm{lk}^+_i(\gamma)\neq0,
$$
a contradiction. The claim is proved.

Arguing by contradiction, we assume that $\alpha_\rho$ is freely homotopic to $(\gamma^+)^n$ in $T_1\mathbb{T}^2\setminus\gamma^-$. We fix a homotopy $H:[0,1]\times S^1\to T_1\mathbb{T}^2\setminus\gamma^-$ such that $H(0,t)=(\gamma^+)^n(t)$ and $H(1,t)=\alpha_\rho(t)$. We can assume that $H$ is smooth and, by the transversality theorem, that it is transverse to $\mathcal{T}$. As in the proof of Corollary \ref{cor:fund-conjugacy}, $H^{-1}(\mathcal{T})$ is a closed $1$-dimensional manifold $\mathcal{C}=\mathcal{C}_{\rm cont}\cup\mathcal{C}_{\rm ess}$ embedded in the interior of $[0,1]\times S^1$, where $\mathcal{C}_{\rm cont}$ and $\mathcal{C}_{\rm ess}$ are the sets of contractible and essential circles in $\mathcal{C}$, respectively. We have $\mathcal{C}_{\rm ess}\neq\emptyset$. Indeed, otherwise the complement in $[0,1]\times S^1$ of the union of the closed disks bounded by the circles in $\mathcal{C}$ would be a connected set containing $\{0\}\times S^1$ and $\{1\}\times S^1$, whose image under $H$ is disjoint from $\mathcal{T}$. This is impossible, since $H$ maps $\{0\}\times S^1$ into $T_1\dot{D}$ and $\{1\}\times S^1$ into $T_1(\mathbb{T}^2\setminus D)$, which are different connected components of $T_1\mathbb{T}^2\setminus\mathcal{T}$.

Notice that in Case 2 we cannot remove all the circles in $\mathcal{C}_{\rm cont}$, since $\mathcal{T}$ is not $\pi_1$-injective in $T_1D\setminus\gamma^-$. Instead, we work near the end $\{0\}\times S^1$ of the cylinder. Let $\mathbf{C}_0\in\mathcal{C}_{\rm ess}$ be the essential circle closest to $\{0\}\times S^1$, and let $\mathfrak{A}\subset[0,1]\times S^1$ be the closed cylinder bounded by $\{0\}\times S^1$ and $\mathbf{C}_0$. The interior of $\mathfrak{A}$ contains no circle of $\mathcal{C}_{\rm ess}$. Let $\mathbf{E}_1,\ldots,\mathbf{E}_r\subset\mathfrak{A}$ be the closed disks bounded by the outermost circles of $\mathcal{C}_{\rm cont}$ contained in $\mathfrak{A}$, that is, by those circles of $\mathcal{C}_{\rm cont}\cap\mathfrak{A}$ which are not contained in a disk bounded by another circle of $\mathcal{C}$. The disks $\mathbf{E}_1,\ldots,\mathbf{E}_r$ are mutually disjoint. For each $l$, the loop $H|_{\partial\mathbf{E}_l}$ is contained in $\mathcal{T}$ and is contractible in $T_1\mathbb{T}^2\setminus\gamma^-$, since it bounds the disk $H(\mathbf{E}_l)$. By (b), $H|_{\partial\mathbf{E}_l}$ is freely homotopic in $\mathcal{T}$ to $\mu^{a_l}$ for some $a_l\in\mathbb{Z}$. Since $\mu$ is contractible in $T_1D\setminus\gamma^-$, the loop $H|_{\partial\mathbf{E}_l}$ is contractible in $T_1D\setminus\gamma^-$. We define $H':\mathfrak{A}\to T_1\mathbb{T}^2\setminus\gamma^-$ to be the map that coincides with $H$ on $\mathfrak{A}\setminus\cup_{l=1}^r\mathbf{E}_l$, and whose restriction to each $\mathbf{E}_l$ is a continuous extension of $H|_{\partial\mathbf{E}_l}$ with image in $T_1D\setminus\gamma^-$.

We claim that $H'(\mathfrak{A})\subset T_1D\setminus\gamma^-$. Indeed, the set $\mathfrak{A}':=\mathfrak{A}\setminus(\cup_{l=1}^r\dot{\mathbf{E}}_l\cup\mathbf{C}_0)$, where $\dot{\mathbf{E}}_l$ denotes the interior of $\mathbf{E}_l$, is connected and contains $\{0\}\times S^1$. Every point of $\mathfrak{A}'$ which is mapped by $H$ into $\mathcal{T}$ lies on one of the circles $\partial\mathbf{E}_l$. Hence $H(\mathfrak{A}'\setminus\cup_l\partial\mathbf{E}_l)$ is a connected subset of $T_1\mathbb{T}^2\setminus\mathcal{T}$ which contains $(\gamma^+)^n\subset T_1\dot{D}$, and it is thus contained in $T_1\dot{D}\setminus\gamma^-$. By continuity, $H'(\mathfrak{A}\setminus\cup_l\dot{\mathbf{E}}_l)\subset T_1D\setminus\gamma^-$, and by construction $H'(\mathbf{E}_l)\subset T_1D\setminus\gamma^-$ for every $l$. The claim is proved.

It follows that $H'$ is a homotopy in $T_1D\setminus\gamma^-$ between $(\gamma^+)^n$ and the loop $H|_{\mathbf{C}_0}$, which is contained in $\mathcal{T}$ and is freely homotopic in $\mathcal{T}$ to $\mu^a\nu^b$ for some integers $a,b$. By (c), the loop $(\gamma^+)^n$ is contractible in $T_1D$, since ${\rm rot}(\gamma)=0$, and thus $b=0$. Since $\mu$ is contractible in $T_1D\setminus\gamma^-$, we conclude that $(\gamma^+)^n$ is contractible in $T_1D\setminus\gamma^-$. This contradicts the claim proved above. This contradiction shows that $\alpha_\rho$ is not freely homotopic to $(\gamma^+)^n$ in $T_1\mathbb{T}^2\setminus\gamma^-$ also in Case 2.

We have thus shown that $\alpha_\rho$ is not freely homotopic to any positive cover of $\gamma^+$ in $T_1\mathbb{T}^2\setminus\gamma^-$. The proof that $\alpha_\rho$ is not freely homotopic to any positive cover of $\gamma^-$ in $T_1\mathbb{T}^2\setminus\gamma^+$ is identical, interchanging the roles of $\gamma^+$ and $\gamma^-$. The only difference is in Case 2, where $\gamma^+$ is now contained in a ball, which gives $\mathrm{lk}(\gamma^+_0,\gamma^+_j)=0$ for every $j\neq0$. By Lemma \ref{lem:formulaslinking}-(ii) this implies $\mathrm{sl}_-(\gamma)=0$, and thus $\mathrm{sl}_+(\gamma)\neq0$. By Lemma \ref{lem:formulaslinking}-(i), there exists $i$ such that $\mathrm{lk}(\gamma^+_0,\gamma^-_{i+1})=\mathrm{lk}^+_i(\gamma)\neq0$, and we argue as before with $\gamma^-_{i+1}$ in place of $\gamma^+_i$. This concludes the proof of the proposition.
\end{proof}

We now state the analogue of Propositions \ref{clas1} and \ref{clas2} for $(S^2,g_{\Gamma})$.
By Section \ref{sec_special_contact_forms}, the exterior surface
$\mathcal S'=S^2\setminus\bigcup_{i=1}^3\operatorname{int}\mathrm D_{\zeta_i}$
is a compact pair of pants with geodesic boundary and strictly negative
curvature in its interior, so Lemma \ref{lem:exteriorgeodesics} applies to it.
Denote by $\Lambda_0(\mathcal S')$ the set of nontrivial free homotopy classes
of oriented loops in $\mathcal S'$ that are not proper powers.
For every nonperipheral $\rho\in\Lambda_0(\mathcal S')$, let $c_\rho$ be the
unique closed geodesic in the class $\rho$ given by
Lemma \ref{lem:exteriorgeodesics}-(i). By Lemma \ref{lem:exteriorgeodesics}-(ii),
$c_\rho$ is contained in the interior of $\mathcal S'$, and in particular it is
disjoint from $\gamma_1,\gamma_2,\gamma_3$. Its lift $\gamma_\rho$ is therefore
a Reeb orbit of $\lambda_{g_\Gamma}$ in $T_1S^2\setminus\mathcal L_\Gamma$, and
we let $\eta_{S^2}(\rho)$ be its free homotopy class in
$T_1S^2\setminus\mathcal L_\Gamma$.

\begin{prop}\label{clas1sp}
For each nonperipheral $\rho\in\Lambda_0(\mathcal S')$, the class $\eta_{S^2}(\rho)$ contains exactly one Reeb orbit of $\lambda_{g_\Gamma}$, namely $\gamma_\rho$. Moreover, $\lambda_{g_\Gamma}$ is hypertight in the complement of $\mathcal L_\Gamma$ and $(\lambda_{g_\Gamma},\mathcal L_\Gamma,\eta_{S^2}(\rho))$ satisfies the PLC condition.
\end{prop}
\begin{proof}
The proof follows those of Propositions \ref{clas1} and \ref{clas2}:  we therefore
only indicate the necessary changes. For $j\in\{1,2,3\}$ we let
$D_j:=\mathrm D_{\zeta_j}$ if $\gamma_j$ is nonsimple. If $\gamma_j$ is simple,
we let $D_j$ be a closed disk slightly larger than $\mathrm D_{\zeta_j}$, which is still disjoint from the two other disks and so
that $\gamma_j=\zeta_j$ lies in the interior of $D_j$. Let
$P:=S^2\setminus\cup_j\dot D_j$. Notice that $P$ is obtained from $\mathcal S'$
by removing thin collars of the boundary
components corresponding to simple components, so the inclusion
$P\hookrightarrow\mathcal S'$ is a homotopy equivalence: it follows that nonperipheral classes
of $\mathcal S'$ remain nonperipheral in $P$, and, choosing the collars thin
enough, we can assume that a given finite set of closed curves in $\mathcal S'$
disjoint from the simple components of $\Gamma$ lies in $P$. The disks $D_1,D_2,D_3$ satisfy the assumptions of
Theorem \ref{intersection}.

\textit{Step 1: closed geodesics disjoint from $\Gamma$ lie in $\mathcal S'$.}
Let $\beta$ be a closed geodesic of $g_\Gamma$ disjoint from
$\gamma_1,\gamma_2,\gamma_3$. By Proposition \ref{interSphere}, $\beta$ is
disjoint from $\mathrm D_\Gamma$. If $\gamma_i$ is simple, then
$\mathrm D_{\zeta_i}$ is the closure of the bounded face of $\gamma_i$, so $\beta$ does not meet the interior of
$\mathrm D_{\zeta_i}$. If $\gamma_i$ is nonsimple, the region between
$\gamma_i$ and $\zeta_i$ is an annulus on which $g_\Gamma$ coincides with the
hyperbolic metric $g_0$, and arguing as in the two cases in the proof of
Lemma \ref{lem:geodcontainedDzeta} we obtain that $\beta$ is either a cover of
$\zeta_i$ or it does not meet the interior of $\mathrm D_{\zeta_i}$. Since this holds for every $i\in\{1,2,3\}$, we conclude that
$\beta\subset\mathcal S'$.

\textit{Step 2: uniqueness.} Let $\gamma'$ be a Reeb orbit in the class
$\eta_{S^2}(\rho)$, and let $c'$ be its projection to $S^2$. The geodesic $c'$
is not a cover of any $\gamma_i$, since $\gamma' \not\subset \mathcal L_\Gamma$. We claim that $c'$ does not intersect any of the $\gamma_i$: indeed, if $c'$ intersected some $\gamma_i$, then Theorem \ref{inter}, applied
to $\gamma_i$, $\beta=c'$ and $\sigma=c_\rho$, would imply that $\gamma'$ and
$\gamma_\rho$ are not freely homotopic in $T_1S^2\setminus\mathcal L_{\gamma_i}$,
and therefore not freely homotopic in $T_1S^2\setminus\mathcal L_\Gamma$, contradicting $\gamma' \in \eta_{S^2}(\rho)$. It follows that $c'$ is disjoint from
$\Gamma$, and by Step 1 it lies in $\mathcal S'$. As explained above, we can choose $P$ such that  $c'$ and
$c_\rho$ are contained in $P$. Corollary \ref{cor:intersection-conjugacy}-(i) then implies that
$\gamma'$ and $\gamma_\rho$ are freely homotopic in $T_1P$. Projecting this
homotopy to $P$, we conclude that $c'$ and $c_\rho$ are freely homotopic as oriented
loops in $\mathcal S'$: Lemma \ref{lem:exteriorgeodesics}-(i) then implies that
$c'=c_\rho$. Thus, $\gamma'=\gamma_\rho$ is the unique Reeb orbit in $\eta_{S^2}(\rho)$.

\textit{Step 3: hypertightness.} The first condition in Definition \ref{hyper}
follows from Lemma \ref{lemma:nofillinGamma}. For the second condition, let $\omega$ be a Reeb
orbit in $T_1S^2\setminus\mathcal L_\Gamma$ and denote by $c_\omega$  its
projection. If $c_\omega$ meets some $\gamma_i$, then $\omega$ is
noncontractible in $T_1S^2\setminus\mathcal L_{\gamma_i}$ by
Theorem \ref{inter}, and therefore also in $T_1S^2\setminus\mathcal L_\Gamma$. If $c_\omega$ does not intersect any of the $\gamma_i$, then
by Step 1, $c_\omega$ lies in $\mathcal S'$, and we may again assume that it lies in $P$. Arguing as in the proof of Proposition \ref{clas1}, one shows that $c_\omega$ is noncontractible
in $\mathcal S'$ and thus also noncontractible in $P$: hence $\omega$ is noncontractible in
$T_1P$. Invoking Theorem \ref{intersection}, we conclude $\omega$ is noncontractible in
$T_1S^2\setminus\mathcal L_\Gamma$. This establishes the second condition in Definition \ref{hyper}.

\textit{Step 4: the PLC condition.} By Step 2, $\gamma_\rho$ is the only Reeb
orbit in $\eta_{S^2}(\rho)$. It is simply covered since $\rho$ is primitive,
and nondegenerate by Lemma \ref{lem:exteriorgeodesics}-(ii) and (iii). Assume
that there is a homotopy $I:[0,1]\times S^1\to T_1S^2$ from $\gamma_\rho$ to a
cover $x^k$ of a component $x$ of $\mathcal L_{\gamma_j}$ with
$I([0,1)\times S^1)\subset T_1S^2\setminus\mathcal L_\Gamma$. Let $U$ be a
tubular neighbourhood of $x$ contained in $T_1\dot D_j$ and disjoint from
$\mathcal L_\Gamma\setminus x$. For $s<1$ close to $1$, the loop $I(s,\cdot)$
lies in $U\setminus x\subset T_1D_j\setminus\mathcal L_{\gamma_j}$, and it is
freely homotopic to $\gamma_\rho$ in $T_1S^2\setminus\mathcal L_\Gamma$, the homotopy being given by the restriction $I|_{[0,s]\times S^1}$: this
contradicts Corollary \ref{cor:intersection-conjugacy}-(ii). Thus, $(\lambda_{g_\Gamma},\mathcal L_\Gamma,\eta_{S^2}(\rho))$ satisfies the PLC condition.

\end{proof}

The following result is a corollary of Proposition \ref{clas1}, Proposition \ref{clas2} and Proposition \ref{clas1sp}.
\begin{cor}\label{nonvan}
For each nonperipheral $\rho\in \Lambda_{0}(\mathcal S)$, the cylindrical
contact homology $CH^{\eta(\rho)}_{\mathcal{L}_\gamma}(\lambda_{g_\gamma})$ is
well-defined and isomorphic to $\mathbb Z_2$. Similarly, for each
nonperipheral $\rho\in \Lambda_{0}(\mathcal S')$, the cylindrical contact
homology $CH^{\eta_{S^2}(\rho)}_{\mathcal{L}_\Gamma}(\lambda_{g_\Gamma})$ is
well-defined and isomorphic to $\mathbb Z_2$.
\end{cor}

\begin{proof}
By Proposition \ref{clas1}, $\lambda_{g_\gamma}$ is hypertight in the complement
of $\mathcal L_\gamma$, and by Proposition \ref{clas2} the triple
$(\lambda_{g_\gamma},\mathcal L_\gamma,\eta(\rho))$ satisfies the PLC condition.
Hence the homology
$CH^{\eta(\rho)}_{\mathcal L_\gamma}(\lambda_{g_\gamma})$ is well-defined, see
\cite[Section~4]{Momin} and \cite[Section~7.1]{alves_reeb}.
By Proposition \ref{clas1}, the class $\eta(\rho)$ contains exactly one Reeb
orbit of $\lambda_{g_\gamma}$, namely $\gamma_\rho$, which is nondegenerate, so
Lemma \ref{chap:contactnon} gives
$CH^{\eta(\rho)}_{\mathcal L_\gamma}(\lambda_{g_\gamma})\neq 0$. In fact, the
chain complex $CC^{\eta(\rho)}_{\mathcal L_\gamma}(\lambda_{g_\gamma})$ has the
single generator $\gamma_\rho$, so
$CH^{\eta(\rho)}_{\mathcal L_\gamma}(\lambda_{g_\gamma})\cong\mathbb Z_2$. For $\mathcal S'$ the same argument applies, with Propositions \ref{clas1} and \ref{clas2} replaced by Proposition \ref{clas1sp}.
\end{proof}

Given $T>0,$ denote by $\Lambda_{0}^{T}(\mathcal S)$ the subset of $\Lambda_{0}(\mathcal S)$ of free homotopy classes that
contain a closed geodesic of length strictly less than $T$ and are not of the form $\zeta^{n}$ for some $n\in \mathbb{Z}$. Similarly, we denote by $\Lambda_{0}^{T}(\mathcal S')$ the subset of
$\Lambda_{0}(\mathcal S')$ of nonperipheral free homotopy classes that contain
a closed geodesic of length strictly less than $T$.

We will also need the following result which is a corollary of Proposition \ref{clas1} and Proposition \ref{clas1sp}.
\begin{cor}\label{injective}
The maps $\eta$ and $\eta_{S^2}$ are injective on the nonperipheral classes
of $\Lambda_{0}(\mathcal S)$ and $\Lambda_{0}(\mathcal S')$, respectively. In
particular, they are injective on $\Lambda_{0}^{T}(\mathcal S)$ and
$\Lambda_{0}^{T}(\mathcal S')$.
\end{cor}
\begin{proof}
If $\eta(\rho)=\eta(\rho')$, this class contains the Reeb orbits $\gamma_\rho$
and $\gamma_{\rho'}$, which coincide by Proposition \ref{clas1}. Hence
$c_\rho=c_{\rho'}$ and $\rho=\rho'$. The same argument, using
Proposition \ref{clas1sp}, applies to $\eta_{S^2}$.
\end{proof}

In order to establish exponential homotopical growth of the cylindrical
contact homology in the complements of $\mathcal{L}_{\gamma}$ and
$\mathcal{L}_{\Gamma}$, we first recall the following classical result, which
says that the sets $\Lambda_{0}^{T}(\mathcal S)$ and
$\Lambda_{0}^{T}(\mathcal S')$ grow exponentially as $T\to +\infty$.

\begin{lem} \label{lem:geodesicgrowth}
Let $\Sigma\in\{\mathcal S,\mathcal S'\}$. Then
$$
\limsup_{T\to +\infty} \frac{\log\#\Lambda_{0}^{T}(\Sigma)}{T} > 0.
$$
\end{lem}

\begin{proof}
Let $\Sigma\in\{\mathcal S,\mathcal S'\}$, and let $\Lambda^{T}(\Sigma)$ be
the set of nontrivial free homotopy classes of loops in $\Sigma$ containing a
closed geodesic of length $<T$. Choose a base point $p\in\Sigma$ and free
generators $\upalpha_1,\upalpha_2$ of $\pi_1(\Sigma,p)$. Free homotopy classes
of loops in $\Sigma$ correspond to conjugacy classes in $\pi_1(\Sigma,p)$. Let
$\mathrm{Conj}^j(\Sigma)$ be the set of nontrivial conjugacy classes
containing an element of word length at most $j$ with respect to
$\{\upalpha_1,\upalpha_2\}$. Since $\pi_1(\Sigma,p)$ is a free group of rank
two, it is well known that
$$
\mathrm a:=\limsup_{j\to +\infty}
\frac{\log\#\mathrm{Conj}^j(\Sigma)}{j}>0,
$$
see for example \cite{Coornaert}. Represent $\upalpha_i$ by loops
$\upsigma_i$ based at $p$, and let $\mathrm M$ be the maximum of their
lengths. Every class in $\mathrm{Conj}^j(\Sigma)$ contains a loop of length at
most $j\mathrm M$, and hence, by Lemma \ref{lem:exteriorgeodesics}-(i), a
closed geodesic of length at most $j\mathrm M$. Thus
$\mathrm{Conj}^j(\Sigma)\subset\Lambda^{j\mathrm M+1}(\Sigma)$, and
$$
\limsup_{T\to +\infty} \frac{\log\#\Lambda^{T}(\Sigma)}{T}
\geq\frac{\mathrm a}{\mathrm M}>0.
$$
The set of primitive classes in $\Lambda^{T}(\Sigma)$ has the same
exponential growth rate, see Sections 5 and 6 of \cite{Alves-Cylindrical}.
Since $\Lambda_0^{T}(\Sigma)$ is obtained from this set by discarding the
classes of the boundary curves of $\Sigma$, of which there are at most six,
the lemma follows.
\end{proof}

We are now ready to prove the exponential homotopical growth of cylindrical contact homology of $\lambda_{g_\gamma}$ in the complement of $\mathcal{L}_{\gamma}$. 

\begin{thm}\label{TorusMian}
The cylindrical contact homology
$CH_{\mathcal{L}_{\gamma}}(\lambda_{g_\gamma})$ has exponential homotopical growth.
\end{thm}
\begin{proof}
Given $T>0,$ recall that $\Lambda_{0}^{T}(\mathcal S)$ denotes the subset of $\Lambda_{0}(\mathcal S)$ of free homotopy classes that
contain a closed geodesic of length strictly less than $T$ and are nonperipheral. The length of any geodesic $c$ equals the action of the Reeb orbit $\alpha$ obtained by lifting $c$ to the unit tangent bundle. Combining this with Proposition \ref{clas1} and Corollary
\ref{nonvan}, we obtain that the set $\Omega^{T}_{\mathcal{L}_\gamma}(\lambda_{g_\gamma})$ defined in Section \ref{section:homgrowthCH} contains the image $\eta(\Lambda_{0}^{T}(\mathcal S))$ of the map $\eta$ defined in \eqref{eq:homotoplift}. To establish the exponential homotopical growth of $CH_{\mathcal{L}_\gamma}(\lambda_{g_\gamma})$, we  must show that $\#\Omega^{T}_{\mathcal{L}_\gamma}(\lambda_{g_\gamma})$ grows exponentially with respect to $T$. Our discussion so far implies that
\begin{equation}\label{eq222}
\#\Omega^{T}_{\mathcal{L}_\gamma}(\lambda_{g_\gamma}) \geq \#(\eta(\Lambda^{ T}_{0}
(\mathcal S))). 
\end{equation}

By Corollary \ref{injective},  the transformation $\eta$ is an injection when restricted to $\Lambda^{ T}_{0}(\mathcal S)$. Hence,
\begin{equation} \label{eq:finishing1}
    \#\Omega^{T}_{\mathcal{L}_\gamma}(\lambda_{g_\gamma})\geq \#\Lambda^{ T}_{0}(\mathcal S). 
\end{equation}
By Lemma \ref{lem:geodesicgrowth} we know that 
\begin{equation} \label{eq:finishing2}
\limsup_{T\to +\infty} \frac{\log(\#\Lambda_{0}^{T}(\mathcal S))}{T} > 0.
\end{equation}
Combining \eqref{eq:finishing1} and \eqref{eq:finishing2}, we obtain 
$$\limsup_{T\to +\infty} \frac{\log( \#\Omega^{T}_{\mathcal{L}_\gamma}(\lambda_{g_\gamma}) )}{T} \geq \limsup_{T\to +\infty} \frac{\log(\#\Lambda_{0}^{T}(\mathcal S))}{T} > 0,$$
which proves the desired exponential growth.
\end{proof}

\begin{thm}\label{thm:forcingweak}
   If $\gamma$ is a flat knot on $\mathbb{T}^{2}$ such that $\gamma$ lies inside of an embedded disk in $\mathbb{T}^{2}$, then $\mathcal{L}_{\gamma}$ forces topological entropy in $(T_1 \mathbb{T}^2,\xi_{\rm geo})$.
\end{thm}
\begin{proof}
   By Theorem \ref{TorusMian} and Proposition \ref{clas1}, $CH_{\mathcal{L}_{\gamma}}(\lambda_{g_\gamma})$ satisfies all assumptions of Theorem \ref{chap:growth-entropy}, which concludes the proof of Theorem \ref{thm:forcingweak}. The zero-entropy hypothesis in Theorem \ref{chap:growth-entropy} holds for the standard flat metric on the torus (and the round metric on the sphere). 
\end{proof}

We are ready to prove Theorem \ref{theorem:torus}.

\begin{proof}[Proof of Theorem \ref{theorem:torus}]
By transverse isotopy extension, after pulling back the contact form by a contactomorphism we may assume that $\mathcal L_\gamma$ itself consists of Reeb orbits. If $\gamma$ lies in an embedded disk, Theorem \ref{thm:forcingweak} applies. Otherwise lift $\gamma$ to a closed curve in $\mathbb R^2$, using its contractibility. The lift lies in the interior of a Euclidean disk which projects injectively to $\tilde{\mathbb T}^2=\mathbb R^2/N\mathbb Z^2$ for $N$ larger than its diameter. Its projection $\tilde\gamma$ is a flat knot in an embedded disk. By Theorem \ref{thm:forcingweak}, $\mathcal L_{\tilde\gamma}$ forces topological entropy on $(T_1\tilde{\mathbb T}^2,\xi_{\rm geo})$.
    
    Let $\mathrm{p}: \tilde{\mathbb{T}}^{2} \to {\mathbb{T}}^{2}$ be the covering map, and $\mathrm{P}:T_1\tilde{\mathbb{T}}^{2} \to T_1{\mathbb{T}}^{2}$ be the associated finite covering of $T_1{\mathbb{T}}^{2}$. We use the lifted auxiliary metric upstairs. If $\lambda$ is a contact form in $(T_1{\mathbb{T}}^{2},\xi_{\rm geo})$ for which $\mathcal{L}_{\gamma}$ is a link of Reeb orbits, then $\mathrm{P}^*\lambda$ is a contact form on $(T_1\tilde{\mathbb{T}}^{2},\xi_{\rm geo})$ for which $\mathcal{L}_{\tilde{\gamma}}$ is a link of Reeb orbits.  Since $\mathcal{L}_{\tilde\gamma}$ forces topological entropy, the Reeb flow $\phi^t_{\mathrm{P}^*\lambda}$ of $\mathrm{P}^*\lambda$ has positive $h_{\rm top}$. 
    By construction, the projection $\mathrm{P}$ is a finite-to-one surjective semiconjugacy between the Reeb flows $\phi^t_{\mathrm{P}^*\lambda}$ and $\phi^t_{\lambda}$. Finite-to-one surjective semiconjugacies preserve $h_{\rm top}$ (see \cite{Hasselblatt-Katok-little} Section 8.2), so that $h_{\rm top}(\phi^t_{\lambda})=h_{\rm top}(\phi^t_{\mathrm{P}^*\lambda})>0$. 
    
    We have thus established that for any contact form $\lambda$ in $(T_1{\mathbb{T}}^{2},\xi_{\rm geo})$ for which $\mathcal{L}_{\gamma}$ is a link of Reeb orbits $h_{\rm top}(\phi^t_{\lambda}) >0$, establishing the theorem.
\end{proof}

The following result together with Theorem \ref{chap:growth-entropy} implies Theorem \ref{theorem:sphere}.

\begin{thm}\label{spheremain}
The cylindrical contact homology $CH_{\mathcal{L}_{\Gamma}}(\lambda_{g_\Gamma})$ has exponential homotopical growth.
\end{thm}
\begin{proof}

The proof of Theorem \ref{TorusMian} applies verbatim, with $\mathcal S$,
$\eta$, $\lambda_{g_\gamma}$ and $\mathcal L_\gamma$ replaced by
$\mathcal S'$, $\eta_{S^2}$, $\lambda_{g_\Gamma}$ and $\mathcal L_\Gamma$,
using Proposition \ref{clas1sp} in place of Proposition \ref{clas1},
Corollaries \ref{nonvan} and \ref{injective}, and
Lemma \ref{lem:geodesicgrowth} for $\Sigma=\mathcal S'$.
\end{proof}

\bibliographystyle{plain}
\bibliography{References}
\end{document}